\pdfoutput=1
\documentclass[11pt,a4paper,reqno]{amsart}
\usepackage{iftex}
\ifPDFTeX
  \usepackage[utf8]{inputenc}
  \usepackage[T1]{fontenc}
  \usepackage{lmodern}
\else
  \usepackage{fontspec}
\fi
\usepackage[english]{babel}
\usepackage[a4paper,margin=1.0in]{geometry}
\usepackage{amssymb,mathrsfs,mathtools,booktabs,array}
\usepackage{microtype,enumitem,cite,xurl,xcolor,needspace,placeins,caption,tikz}
\usetikzlibrary{arrows.meta,decorations.markings,positioning}
\usepackage[unicode,colorlinks=true,linkcolor=black,citecolor=black,urlcolor=blue!40!black,bookmarksnumbered]{hyperref}
\hypersetup{
  pdftitle={Hyperbolic horseshoes in the planar elliptic restricted three-body problem for all positive primary masses and eccentricities 0 < e < 1},
  pdfauthor={Xijun Hu; Li Wu},
  pdfsubject={Parabolic scattering, hyperbolic periodic chains, and symbolic dynamics},
  pdflang={en}
}
\allowdisplaybreaks[1]
\setlist{itemsep=3pt,topsep=5pt}
\numberwithin{equation}{section}

\theoremstyle{plain}
\newtheorem{theorem}{Theorem}[section]
\newtheorem{proposition}[theorem]{Proposition}
\newtheorem{lemma}[theorem]{Lemma}
\newtheorem{corollary}[theorem]{Corollary}
\theoremstyle{remark}
\newtheorem{remark}[theorem]{Remark}

\newcommand{\ii}{\mathrm{i}}
\newcommand{\ee}{\mathrm{e}}
\newcommand{\dd}{\,\mathrm{d}}
\newcommand{\dif}{\mathrm{d}}
\newcommand{\pa}{\partial}
\newcommand{\R}{\mathbb{R}}
\newcommand{\C}{\mathbb{C}}
\newcommand{\T}{\mathbb{T}}
\newcommand{\Z}{\mathbb{Z}}
\newcommand{\av}[1]{\left\langle #1\right\rangle}
\newcommand{\abs}[1]{\left|#1\right|}
\newcommand{\norm}[1]{\left\|#1\right\|}
\newcommand{\eps}{\varepsilon}
\newcommand{\om}{\Omega}
\newcommand{\HH}{\mathcal{H}}

\newcommand{\A}{\mathcal{A}}

\newcommand{\W}{\mathcal{W}}
\newcommand{\paperdoi}[1]{\href{https://doi.org/#1}{\nolinkurl{https://doi.org/#1}}}
\newcommand{\paperarx}[1]{\href{https://arxiv.org/abs/#1}{\nolinkurl{arXiv:#1}}}

\newcommand{\strobe}{\mathcal P}
\newcommand{\shiftspace}{\{0,1\}^{\mathbb Z}}
\newcommand{\gen}{\mathcal K}
\newcommand{\scaleerr}{\mathcal E_G}
\newcommand{\meanW}{\mathcal I}
\title[Hyperbolic horseshoes in the planar elliptic R3BP]{Hyperbolic horseshoes in the planar elliptic restricted three-body problem for all positive primary masses and eccentricities $0<e<1$}
\author{Xijun Hu}
\address{School of Mathematics, Shandong University, Jinan 250100, P. R. China}
\email{xjhu@sdu.edu.cn}
\thanks{Xijun Hu was partially supported by the National Natural Science
Foundation of China (Grant No.~12521001) and the Taishan Scholars Climbing
Program of Shandong Province (Grant No.~TSPD20240802).}
\author{Li Wu}
\address{School of Mathematics, Shandong University, Jinan 250100, P. R. China}
\email{vvvli@sdu.edu.cn}
\thanks{Li Wu was partially supported by the National Natural Science
Foundation of China (Grant No.~12171281).}
\date{15 December 2026}

\begin{document}

\begin{abstract}
For every pair of positive primary masses (including equal masses) and every eccentricity $0<e<1$, an iterate of the four-dimensional time-period map of the planar elliptic restricted three-body problem admits a compact uniformly hyperbolic invariant set, with two-dimensional stable and unstable bundles, on which it is topologically conjugate to the full two-sided shift on two symbols; in particular, the time-period map has positive topological entropy on a compact collision-free invariant set. By the same construction, we obtain complete collision-free orbits that remain beyond any prescribed distance from the barycenter and have independently prescribed bounded or oscillatory behavior in the past and future, including orbits that oscillate in both time directions. The proof determines the exponentially small first Fourier harmonic of the energy difference between incoming and outgoing parabolic half-orbits in the original physical phase. Because the leading contributions of the two primaries can cancel, we identify angular-momentum intervals on which two simple phase zeros persist throughout a full turn and use the associated critical values of the action to select a hyperbolic periodic scattering chain. Matching finite flights with two equal-duration orderings of the waiting integers yields the compact horseshoe on the phase-zero section, while allowing unbounded waiting integers produces a countable shift on a periapsis section and the prescribed oscillatory motions.
\end{abstract}

\maketitle

\setcounter{tocdepth}{1}
\tableofcontents

\section{Horseshoes and oscillatory motions}\label{sec:intro}
For every pair of positive primary masses and every fixed eccentricity $0<e<1$, we construct complete collision-free orbits of the planar elliptic restricted three-body problem that stay beyond any prescribed distance from the binary while oscillating in both time directions, returning infinitely often to a bounded region after arbitrarily long excursions. When the motion is observed once per revolution of the primaries, the same construction produces a compact uniformly hyperbolic horseshoe for an appropriate iterate of the four-dimensional time-period map.

The two conclusions reflect two ways of measuring time. A return map to periapsis counts each excursion as a single step regardless of its duration, whereas the time-period map records how many revolutions of the binary have elapsed. Once the endpoint phases of each flight are lifted, we prescribe a waiting integer governing the duration between consecutive periapses. Arranging the same waiting integers in two different orders produces blocks of equal total duration on the phase-zero section and gives the horseshoe. Allowing the waiting integers to be unbounded in either time direction produces oscillatory motion in that direction.

Both results rest on a periodic chain of parabolic passages. We compare incoming and outgoing parabolic half-orbits at periapsis by continuing them into complex time, where the difference of their action one-forms recovers an energy difference in the original physical phase. Its first Fourier harmonic is exponentially small, and the leading contributions from the two primaries can cancel. To obtain a saddle in the angular dynamics, we select a single angular-momentum interval on which cancellation is excluded over an entire turn, and then choose between the two resulting phase roots at successive passages by comparing the corresponding critical values of the action.

\paragraph{Companion papers.}
The complex-time splitting and parabolic scattering framework developed here also underlies three companion papers covering all positive primary masses and all eccentricities $0<e<1$: in the planar problem, we establish unbounded angular momentum growth, recurrence, and positive metric entropy in~\cite{PlanarGrowth}; in the spatial problem, we construct six-dimensional noncoplanar hyperbolic horseshoes via a four-focus splitting formula~\cite{SpatialHorseshoes} and prove that the magnitude of the angular momentum diverges along a single noncoplanar orbit~\cite{SpatialGrowth}.
\subsection{The time-period map and its horseshoes}\label{subsec:model}

For the Hamiltonian formulation of the three-body problem and the standard conventions for inertial coordinates and Keplerian motion, we refer to~\cite{Wintner,MH}.

Consider a massless particle moving in the orbital plane of two gravitating primaries that describe Keplerian ellipses of eccentricity $0<e<1$ about their center of mass. By Kepler's third law, taking the total mass, the relative semimajor axis, and the reciprocal of the mean motion as units of mass, length, and time sets the gravitational constant equal to $1$. Relabeling the primaries and rotating the major axis by $\pi$ if necessary, we write the normalized masses as
\[
  m_1=1-\mu,\qquad m_2=\mu,\qquad 0<\mu\le\tfrac12,
\]
where $a_1=-\mu$, $a_2=1-\mu$, $b=\sqrt{1-e^2}$, and $\T=\R/(2\pi\Z)$. Placing the origin at the barycenter in an inertial frame and choosing time zero at periapsis of the primaries, we denote their relative position vector by $q$, which satisfies $\ddot q=-q/|q|^3$ and is given in terms of the eccentric anomaly $E$ by
\[
  q=(\cos E-e,\; b\sin E),\qquad s=\ell(E)=E-e\sin E.
\]
The positions of the primaries are then $a_1 q$ and $a_2 q$. Throughout the paper, $s$ denotes both the initial phase of the primaries on a section and physical time along a trajectory, taken modulo $2\pi$ inside $2\pi$-periodic expressions. For a particle with position $X=(X_1,X_2)$ and velocity $\dot X$, the equation of motion, the Hamiltonian, and the Poincaré--Cartan one-form on extended phase space are
\begin{equation}\label{eq:newton}
  \ddot X=\nabla_X\Phi,\qquad \Phi(X,s)=\sum_{j=1}^2\frac{m_j}{|X-a_j q(s)|},\qquad
  H=\tfrac12\dot X\cdot\dot X-\Phi,\qquad \lambda=\dot X\cdot\dd X-H\dd s.
\end{equation}
When extending the system to the complex domain, we evaluate all inner products and squared distances in the bilinear sense and continue the square roots analytically from positive real distances. Adjoining the phase variable $s\in\T$ with $\dot s=1$ produces an autonomous vector field whose local flow on the collision-free domain we denote by $\phi^t$. Since the forcing has period $2\pi$ in $s$, the map $\phi^{2\pi}$ preserves the phase-zero section wherever it is defined, and its restriction there is the four-dimensional time-period map. On the compact invariant set constructed below, the flow is defined for all real times.

Write $\strobe=\phi^{2\pi}|_{\{s=0\}}$ and let $\sigma_{\rm sh}$ be the left shift on $\shiftspace$. Following~\cite{Smale}, we call a compact uniformly hyperbolic invariant set a horseshoe when the indicated map restricted to it is topologically conjugate to a full two-sided shift on finitely many symbols (local maximality is not required).

\begin{theorem}[A horseshoe for an iterate of the time-period map]\label{thm:main}
For every $0<\mu\le1/2$ and every $0<e<1$, there are arbitrarily large integers $n\ge3$ for which the following holds. For some $N_0=N_0(\mu,e,n)$ and every integer $N\ge N_0$, put $M=nN+1$. Then there is a compact set $K$ in the phase-zero section such that
\begin{equation}\label{eq:horseshoe}
 \strobe^M(K)=K,\qquad (K,\strobe^M|_K)\ \cong\ (\shiftspace,\sigma_{\rm sh}).
\end{equation}
The set $K$ is uniformly hyperbolic for $\strobe^M$ with $\dim E^s=\dim E^u=2$, and all complete trajectories through $K$ lie in a compact collision-free subset of extended phase space.
\end{theorem}

\begin{corollary}[Entropy on the invariant union]\label{cor:entropy}
For each choice in Theorem~\ref{thm:main}, the compact collision-free set
$\widehat K=\bigcup_{j=0}^{M-1}\strobe^j K$ is invariant in both directions under $\strobe$, and
\begin{equation}\label{eq:main_entropy}
 h_{\rm top}(\strobe|_{\widehat K})= \frac{\log 2}{nN+1}>0.
\end{equation}
\end{corollary}
\begin{proof}
Each image $\strobe^j K$ is invariant under $\strobe^M$ and carries a conjugate copy of $\strobe^M|_K$. Because the separated-set counts on a finite union of invariant compact sets lie between the maximum and the sum of the counts on the individual pieces, the topological entropy on the union equals the maximum of the individual entropies. The power formula for topological entropy on a compact metric space~\cite{AKM,Bowen} therefore yields $M h_{\rm top}(\strobe|_{\widehat K})=\log 2$.
\end{proof}

Corollary~\ref{cor:entropy} provides a positive lower bound for the supremum of the topological entropies of $\strobe$ over compact collision-free invariant sets. Here $n$ is the length of a selected periodic scattering chain from Proposition~\ref{prop:chain}, with $N_0$ as well as the scales, neighborhoods, and hyperbolicity constants depending on that chain and the fixed parameters $(\mu,e)$. Changing back to unnormalized physical units conjugates the corresponding time-period maps. Distributing an arbitrary surplus of $q\ge 1$ waiting periods across the $n$ flights of the same chain yields, for every integer $M\ge nN+1$, a compact uniformly hyperbolic horseshoe for $\strobe^M$ on $L_q=\binom{M-nN+n-1}{n-1}$ symbols and at least $L_q$ distinct hyperbolic periodic orbits of minimal $\strobe$-period $M$ (Proposition~\ref{prop:periods}).

\subsection{Prescribing the past and future of an orbit}\label{subsec:osc}

The compact horseshoe of Theorem~\ref{thm:main} contains only bounded motions. To construct oscillatory orbits, we retain the same scattering chain while allowing the times between successive periapses to grow arbitrarily large, and we therefore record each return to periapsis irrespective of its duration.

Write $\rho=|X|$. We call an end of a complete orbit \emph{oscillatory} if
\[
 \liminf_{s\to\pm\infty}\rho(s)<\infty,\qquad
 \limsup_{s\to\pm\infty}\rho(s)=\infty
\]
with the same sign in both limits, and \emph{bounded} if the distance stays bounded in that time direction.

\begin{theorem}[Bounded or oscillatory motion at each end]\label{thm:osc}
Fix $0<\mu\le 1/2$, $0<e<1$, and $D_0>0$. There exist uncountably many distinct complete collision-free orbits satisfying $\rho(s)>D_0$ for every $s\in\R$ that are oscillatory in both time directions. More generally, the past and future ends can be prescribed independently to be bounded or oscillatory.
\end{theorem}

An excursion begins at a local minimum of $\rho$ and ends at the next. Denote by $\mathcal R$ the first-return map to the four-dimensional periapsis section $\dot\rho=0$, $\ddot\rho>0$ in extended phase space, which includes the phase of the primaries. Given a countable alphabet $\mathcal A$ endowed with the discrete topology, we equip $\mathcal A^{\Z}$ with the product topology and denote the left shift on $\mathcal A^{\Z}$ by $\sigma$.

\begin{theorem}[A countable shift at periapsis]\label{thm:count}
Under the hypotheses of Theorem~\ref{thm:osc}, one can choose a periodic scattering chain of arbitrarily large length $n$ as in Proposition~\ref{prop:chain} and an integer $N_0$ with the following properties. Set $\mathcal A=\{N_0,N_0+1,\ldots\}$. There exist pairwise disjoint, relatively compact, noncompact subsets $X_i$ ($i\in\Z/n\Z$) of the periapsis section on whose union $\mathcal R$ is topologically conjugate to
\[
 (i,\mathbf k)\longmapsto(i+1,\sigma\mathbf k)
 \quad\text{on }(\Z/n\Z)\times\mathcal A^\Z .
\]
The first-return map to $X_0$ is $\mathcal R^n$, which is conjugate to the full two-sided shift on $\mathcal A^n$. All corresponding orbits are complete and stay at distance greater than $D_0$ from the barycenter, with their periapsis radii lying in a fixed compact interval. On the $j$th excursion, the flight time and maximum radius satisfy
\begin{equation}\label{eq:excursion}
 T_j=2\pi k_j+s_{j+1}-s_j,\qquad
 \rho_{\max,j}=2k_j^{2/3}+O_{\rm chain}(1),
\end{equation}
where $s_j$ is the real phase representative in the chart of the $j$th passage, and the $O_{\rm chain}(1)$ bound is uniform over all waiting sequences for the chosen chain.
\end{theorem}

Although the waiting integers in Theorem~\ref{thm:count} have no common upper bound, one still obtains uniform exponential estimates for the derivative when time is measured by the number of returns.

\begin{theorem}[Uniform estimates per periapsis return]\label{thm:dichotomy}
On $\bigcup_i X_i$, the derivative of $\mathcal R$ admits a continuous invariant splitting $E^s\oplus E^u$ into two-dimensional subbundles with uniformly bounded projections, and there exist constants $C,\gamma>0$, independent of the waiting sequence, such that
\[
 \|D\mathcal R^m|_{E^s}\|+\|D\mathcal R^{-m}|_{E^u}\|
 \le C\ee^{-\gamma m},\qquad m\ge0 .
\]
\end{theorem}

The exponential estimates of Theorem~\ref{thm:dichotomy} are measured by the number of returns rather than by physical time, because the flight durations in \eqref{eq:excursion} are unbounded over the allowed waiting sequences. To recover the fixed iterate of Theorem~\ref{thm:main}, we restrict the waiting integers to two blocks of equal total duration on the phase-zero section.

\subsection{Relation to earlier work}\label{subsec:history}

\paragraph{Oscillation for an elliptic binary.}
In the terminology of Chazy~\cite{Chazy}, an oscillatory trajectory leaves every bounded region while returning infinitely often to a bounded one. Sitnikov's example~\cite{Sit} and Moser's return map~\cite{Moser} connected arbitrarily long excursions to symbolic dynamics, and Mart\'inez and Pinyol~\cite{MP} studied parabolic orbits of the elliptic restricted problem. The closest comparison for Theorem~\ref{thm:osc} is the result of Guardia, Seara, Mart\'in, and Sabbagh~\cite[Theorem~1.1]{GSMS}, who obtain forward oscillation for each fixed mass ratio (including equal masses) at sufficiently small positive eccentricities. Immediately after their theorem, they explain why their argument leaves open oscillation in both time directions along a single orbit and discuss the extension to arbitrary eccentricity. In Theorem~\ref{thm:osc}, a single orbit can oscillate in both directions for every fixed $0<e<1$, and the lower bound on its distance from the barycenter may be prescribed before constructing it.

\paragraph{Angular motion at infinity.}
In the elliptic restricted problem, angular momentum drift has been studied by Xia~\cite{Xia93} and by Delshams, Kaloshin, de la Rosa, and Seara~\cite[Theorem~1]{DKRS}. For fixed unequal masses, Guardia, Paradela, and Seara~\cite[Theorem~1.1]{GPS} construct motion between prescribed angular momentum levels when the eccentricity is sufficiently small for those levels, whereas Guardia and Paradela~\cite[Theorem~E]{GP} construct a weakly invariant normally hyperbolic lamination containing an orbit whose projection onto an annulus is dense, again for unequal masses and small eccentricity. In Theorem~\ref{thm:main}, we use a saddle in the angular variables to obtain uniform hyperbolicity in all four directions at a fixed phase, and in Theorem~\ref{thm:count} the periapsis angular momenta remain in a bounded band even when the excursions reach arbitrarily large distances.

\paragraph{The role of the Jacobi integral.}
In the planar circular restricted problem, the Jacobi integral allows reduction to a two-dimensional return map. In this setting, McGehee~\cite{McG} treated invariant manifolds at degenerate fixed points, Llibre and Sim\'o~\cite{LS,LSH} studied oscillatory and homoclinic orbits, and Xia~\cite{Xia92} investigated transverse homoclinic points by the Melnikov method. For every mass ratio, Guardia, Mart\'in, and Seara~\cite[Theorems~1.1 and~1.2]{GMS} obtain oscillatory motions, including two-sided oscillation, on levels of sufficiently large Jacobi constant. For a specified Sun--Jupiter mass ratio and energy, Capi\'nski et al.~\cite[Theorem~1]{CGMSZ} realize all combinations of the four past and future motion types considered there, with trajectories that cross the orbit of Jupiter. Our orbits remain in the distant region, and the return is taken in the periodically forced system.

\paragraph{Entropy and related questions in the circular problem.}
In the circular problem, Arioli~\cite{Arioli} used symbolic dynamics to estimate topological entropy, while near the Lagrange necks Liu and Salom\~ao obtain positive entropy under noncoincidence assumptions on stable and unstable manifolds, both for masses near equality~\cite[Theorem~1.13]{LiuS1} and in two energy regimes at small mass ratio~\cite[Theorems~1.2 and~1.3]{LiuS2}. Corollary~\ref{cor:entropy} instead uses two blocks of equal duration in the distant region of the elliptic problem.

\paragraph{Other geometries.}
In the elliptic isosceles restricted problem, where equal primaries move on a line and the particle moves in the perpendicular plane, Guardia et al.~\cite[Theorems~1.1 and~1.2]{GPSV} construct a countable shift and realize all pairs of past and future motion types considered there for large values of a conserved angular momentum component. By a variational method, Paradela and Terracini~\cite{PT} obtain oscillation for almost every value of that component. For the planar three-body problem with three positive masses, see~\cite{Rob,Xia94} on homoclinic orbits and oscillation and~\cite{Moe} on symbolic dynamics; for $m_0\ne m_1$, Guardia et al.~\cite[Theorem~1.4]{GMPS} obtain a circle extension of a countable shift and hyperbolicity after reduction by first integrals. In our setting, both time variables at the endpoints of a long excursion enter the derivative of the physical return map, and we retain both in Proposition~\ref{prop:edge}.

\subsection{The two complex foci and the first harmonic}\label{subsec:coords_first}

Both constructions begin with a matching problem for a single parabolic passage. We bring an incoming and an outgoing parabolic half-orbit to periapsis at the same phase of the binary with matching angular data, while allowing their radii to differ. Because equality of the two energies forces equality of the radii on the local branch used below, matching reduces to finding zeros of a scalar function of the phase, whose leading harmonic is given by Theorem~\ref{thm:first}.

\paragraph{The two halves at periapsis.}
Introduce polar coordinates $\rho=|X|$ and $\theta=\arg X$, together with the physical angular momentum $P=\rho^2\dot\theta$. Given a length scale $R>0$, set $\om=R^{3/2}$ and define the scaled variables
\[
  \rho=Rr,\qquad s=s_0+\om\tau,\qquad j=P/\sqrt{R},\qquad p_r=r',\qquad W=R\Phi-1/r.
\]
Here dots denote derivatives with respect to physical time $s$, while primes denote derivatives with respect to slow time $\tau$ or to a single explicitly indicated scalar variable. In these scaled coordinates, \eqref{eq:newton} takes the form
\begin{equation}\label{eq:rad}
  \begin{split}
    \HH&=RH=\tfrac12 p_r^2+\frac{j^2}{2r^2}-\frac1r-W,\qquad
    B_{\mathrm{K}}(r,j)=-\frac1{r^2}+\frac{j^2}{r^3},\\
    r'&=p_r,\qquad p_r'=B_{\mathrm{K}}(r,j)+W_r,\qquad j'=W_\theta,\qquad \theta'=\frac{j}{r^2}.
  \end{split}
\end{equation}
At a parabolic end we impose the asymptotic conditions $r\to\infty$, $p_r\to 0$, $\theta\to\theta_\pm$, and $P\to P_\pm$, where the plus sign refers to the future and the minus sign to the past, together with the requirement that the radial displacement from the corresponding Keplerian reference parabola defined below remain uniformly bounded along the half-line. A real periapsis is characterized by $p_r=0$ and $p_r'>0$.

On the mixed periapsis section we prescribe the incoming asymptotic angle $\theta_-=\alpha-\pi$ and the outgoing physical angular momentum $P_+=J$. The outgoing and incoming parabolic half-orbits share the angle $\theta$, scaled angular momentum $j$, radial velocity $p_r$, and phase $s$ at the section, while their initial radii $r_\pm$ are determined separately. Writing $H_\pm$ for their physical energies at that section, we define the normalized energy difference and its Fourier coefficients with respect to the original physical phase $s$ by
\begin{equation}\label{eq:hdef}
  h=\frac{H_--H_+}{J},\qquad \widehat{h}_n=\av{h(s)\ee^{-\ii ns}}_s,
\end{equation}
where $\av{\cdot}_s$ denotes the normalized average over $s\in\T$, namely $\frac{1}{2\pi}\int_0^{2\pi}(\cdot)\dd s$. We take the local branches of Proposition~\ref{prop:nonlinear} in family~\textup{(I)} at $w=0$, with $P/J$ close to one and both physical radii close to $J^2/2$ in relative terms. Each real half-orbit escapes directly in its respective time direction (Proposition~\ref{prop:direct_escape}).

\paragraph{The projected endpoints.}
To analyze the complex neighborhood of the foci, we fix a direction $\alpha$ and introduce rotated complex configuration and velocity coordinates
\[
  Y=\ee^{-\ii\alpha}(X_1+\ii X_2),\quad Z=\ee^{\ii\alpha}(X_1-\ii X_2),\quad
  U=\dot Y,\quad V=\dot Z,
\]
together with the corresponding components of the primary positions,
\[
  Q_j=a_j\ee^{-\ii\alpha}q_+,\qquad \widetilde{Q}_j=a_j\ee^{\ii\alpha}q_-,\qquad q_\pm=q_1\pm\ii q_2.
\]
The Newtonian potential then reads $\Phi=\sum_{j=1}^2 m_j(Y-Q_j)^{-1/2}(Z-\widetilde{Q}_j)^{-1/2}$, where the product of the square roots is analytically continued from positive real distances. In these coordinates \eqref{eq:newton} becomes
\begin{align}
  \ddot Y&=-\sum_{j=1}^2 m_j(Y-Q_j)^{-1/2}(Z-\widetilde{Q}_j)^{-3/2},\qquad
  \ddot Z=-\sum_{j=1}^2 m_j(Y-Q_j)^{-3/2}(Z-\widetilde{Q}_j)^{-1/2},\label{eq:YZ}\\
  P&=\frac{ZU-YV}{2\ii},\qquad H=\frac{UV}{2}-\Phi,\qquad
  \lambda=\frac{V\dd Y+U\dd Z}{2}-H\dd s.\nonumber
\end{align}
In the physical elliptic problem, $\dot P=\pa_\theta\Phi$ and $\dot H=-\pa_s\Phi$ do not vanish in general, where the time derivative $\pa_s\Phi$ is taken at fixed particle position. Whenever the eccentric anomaly $E$ of the primaries is used as the independent variable, we multiply the right-hand side of the first-order system by $\ell'(E)=1-e\cos E$, avoiding any division by $\ell'(E)$ at the complex critical points where $\ell'(E)=0$.

For $0<e<1$, let $\eta>0$ be the unique solution of $\cosh\eta=1/e$, so that $\sinh\eta=b/e$. Given a real reference direction $\alpha_0\in\T$ and a complex direction $\alpha$, we introduce the focal parameters
\[
  c_j=-a_j e\,\ee^{-\ii\alpha},\qquad y_j=2c_j,\qquad L=\max_{j=1,2}\Re y_j(\alpha_0),
\]
\[
  \varphi(x)=1-\cos x,\qquad \ell_*=\pi+\ii(\eta+b),\qquad A_j=\frac{m_j}{\sqrt{c_j}},
\]
taking $\alpha_0=\alpha$ for pointwise real estimates. We use the principal square root in $A_j$, with the same one-sided convention as for $S_j$ below. On any disk centered at $\alpha_0$, we keep $L=L(\alpha_0)$ fixed, including at real points of the disk.

Each primary has two projected endpoints, but only one of them contributes at leading order. Indeed, writing $Q_j$ as a function of the eccentric anomaly, we find
\[
 Q_j(x+\ii\eta)=c_j(1-\cos x),\qquad
 \ell'(x+\ii\eta)=1-\cos x+\ii b\sin x .
\]
The two endpoints are $0$ and $y_j$. Since the weight of physical time vanishes at $x=0$ and equals $2$ at $x=\pi$, only $y_j$ contributes at leading order, so the two foci $y_1,y_2$ in the first harmonic come from different primaries.

The effect of this weight is also visible in a scalar average. For large $|Y|$, shifting the contour by $\ii\eta$ avoids all singularities, and the odd part of the weight integrates to zero; this yields
\[
 \frac1{2\pi}\int_0^{2\pi}\frac{\ell'(E)}{Y-Q_j(E)}\,\dd E
  =\left\langle\frac{\varphi(x)}{Y-c_j\varphi(x)}\right\rangle_x
  =\frac{1}{c_j}\left(\frac{Y}{\sqrt{Y(Y-2c_j)}}-1\right),
\]
where the last identity follows from the substitution $\tan(x/2)$, with the square root chosen asymptotic to $Y-c_j$ at infinity. In the analytic continuation of this exterior germ, the factor $Y$ removes the inverse square-root singularity at zero and leaves a square-root branch, whereas the original real-contour integral is regular near zero because $|Q_j(E)|=|a_j|(1-e\cos E)>0$ for real $\alpha,E$. Although this average explains the endpoint weights, the coefficient of the physical energy difference is determined by the stationary-phase calculation in Section~\ref{subsec:sum} together with the changes of section that follow.

The primitive associated with the averaged drift in the outer region is defined by
\begin{equation}\label{eq:Sdef}
  S(Y)=\frac{\sqrt{2}}{3}\sum_{j=1}^2 m_j\av{\varphi(x)\bigl(Y-c_j\varphi(x)\bigr)^{3/2}}_x,\qquad S_j:=S(y_j).
\end{equation}
In the right half-plane $\Re Y>\max\bigl(0,\max_j\Re y_j\bigr)$, the averaged primitive $S(Y)$ is defined and analytically continued using the principal branch of the power. The endpoint value $S_j$ is defined directly by substituting $Y=y_j$ into the integral in \eqref{eq:Sdef}. Whenever $y_j$ lies outside the closure of this half-plane, the notation does not prescribe or rely upon analytic continuation of the true complex half-orbits or of the associated integrals along an arbitrary path to $y_j$, whose domains of analyticity are strictly those established in Sections~\ref{sec:green}--\ref{sec:bvp_match}. Observe that in $y_j-c_k\varphi(x)=c_j\bigl(2-(a_k/a_j)\varphi(x)\bigr)$ the parenthetical factor is always nonnegative, so every base is a nonnegative real multiple of $c_j$. If $c_j$ lies on the negative real axis, boundary values are taken consistently from one side, affecting only an exponentially subdominant focus without altering the asymptotic conclusions.

The next theorem gives the leading asymptotic behavior of the first Fourier harmonic, retaining both foci on an absolute error scale so that cancellation between the two leading terms is permitted.

\begin{theorem}[First harmonic on the mixed section]\label{thm:first}
Fix $0<e<1$ and $0<\mu\le 1/2$. On the mixed periapsis section at real phase, as $J\to\infty$,
\begin{align}
  \ii J^2\ee^{J^3/3-JL}\widehat{h}_1
  &=2\ee^{-\ii\ell_*}\sum_{j=1}^2 A_j\ee^{J(y_j-L)-S_j}+o(1),\label{eq:r1}\\
  \norm{h-2\Re(\widehat{h}_1\ee^{\ii s})}_\infty
  &\le C J^{-4}\abs{\widehat{h}_1}+C J^{-2}\ee^{-2J^3/3+4J}.\label{eq:r2}
\end{align}
Here \eqref{eq:r1} holds uniformly over real centers $\alpha_0\in\T$ and complex disks $|\alpha-\alpha_0|\le 1/J$, with $L=L(\alpha_0)$ held fixed, while \eqref{eq:r2} holds uniformly for all real directions $\alpha\in\T$. For any fixed $M>0$, throughout the transition region $J|\cos\alpha_0|\le M$ the derivative with respect to $\alpha$ at $\alpha=\alpha_0$ of the $o(1)$ error in \eqref{eq:r1}, with $L=L(\alpha_0)$ held fixed, is $o(J)$. In particular, for all sufficiently large $J$ and all real $\alpha\in\T$,
\begin{equation}\label{eq:joint_lower}
  \abs{\widehat{h}_1}+J^{-1}\abs{\pa_\alpha\widehat{h}_1}\ \ge\ c J^{-2}\ee^{-J^3/3+JL}.
\end{equation}
\end{theorem}

\subsection{Structure of the proof and order of limits}\label{subsec:structure}

Proposition~\ref{prop:chain} forms the bridge between the splitting asymptotics and the dynamics by supplying a periodic scattering chain whose angular return map has a saddle. In the subsequent construction, the phases defining this chain and the waiting integers used to realize it play distinct roles.

\paragraph{From the complex singularities to two real phases.}
Sections~\ref{sec:green}--\ref{sec:propagate} prove Theorem~\ref{thm:first}. On a radial momentum section, closedness of the endpoint one-form allows us to diagonalize the transport equation, while a second section in complex configuration space resolves the singularities associated with both foci. Two first-order cancellations in the action difference allow us to pass from one section to the other with an absolute error small enough to withstand the subsequent exponential amplification across the complex strip. On selected momentum bands, the splitting then has exactly two simple phase zeros.

\paragraph{Why the two foci matter.}
Near a direction perpendicular to the major axis, the two leading exponentials in \eqref{eq:r1} can have comparable moduli: for equal masses a sequence of opposite relative phases cancels the leading sum identically at $\alpha=\pi/2$ (Remark~\ref{rem:equal_mass}), and for any fixed mass ratio $0<\mu\le 1/2$ shifting the direction by $O(1/J)$ already compensates the amplitude ratio and produces exact zeros of $\widehat{h}_1$ (Section~\ref{subsec:mixed}). While the joint lower bound \eqref{eq:joint_lower} ensures that the value and the angular derivative cannot be small simultaneously, closing a periodic chain requires a lower bound on the value itself at every direction along a full circuit. Proposition~\ref{prop:cut} supplies a single momentum interval on which this holds across both transition arcs.

\paragraph{Selecting a saddle.}
Section~\ref{sec:chain} provides a rule for choosing between the two phase zeros along a periodic chain. We first solve the phase-averaged problem with a constant momentum increment, reducing the remaining scalar equation to finding a critical point of a periodic action. Before the branch choices are incorporated, the oscillation of this action is exponentially small in the chain length $n$, whereas the difference between the two critical values varies on a larger scale. Because its normalized mass concentrates near a proper subset of the angle circle, a fixed nonzero Fourier coefficient persists along a subsequence. Rounding a cosine at this frequency selects a sequence of the two phase branches with a nondegenerate maximum, at which we compute the sign of the trace.

\paragraph{The two-symbol horseshoe.}
In Section~\ref{sec:finite}, we differentiate finite flights with respect to both endpoint phases, and Section~\ref{sec:coding} uses the hyperbolic scattering chain to invert a linearized matching operator on bounded two-sided sequences. For each block of $n$ flights, we choose the first two waiting integers to be either $(N,N+1)$ or $(N+1,N)$ and all remaining ones to be $N$. Although the individual flight times include differences of lifted phase representatives, shifting the block endpoints along the flow to the phase-zero section cancels these differences identically, after which a symplectic argument yields uniform hyperbolicity in all four dimensions.

\paragraph{The countable shift and oscillation.}
Section~\ref{sec:count} takes the supremum of the single-flight errors over the entire tail of large waiting integers to obtain a contraction independent of the largest waiting integer. Section~\ref{sec:radius} then recovers the physical excursion heights. In Section~\ref{sec:dichotomy}, a bounded operator on sequences of endpoint variations gives exponential decay away from a single prescribed jump, even though the derivatives of individual return maps need not be uniformly bounded.

\begin{table}[htbp]
\centering\small
\caption{The data kept fixed at the different sections. A phase derivative in the third row need not agree with one in the first row.}
\label{tab:sections}
\begin{tabular}{@{}p{.25\linewidth}p{.30\linewidth}p{.38\linewidth}@{}}
\toprule
Section & Fixed data & Quantity to be recovered\\
\midrule
Mixed periapsis & Incoming angle $\alpha-\pi$, outgoing momentum $J$ & The density $h(s)\,\dif s$ and two simple phase zeros on selected bands\\[3pt]
Complex configuration & Common $Y,Z,U$ on the two graphs & The velocity jump and the coefficient of the pulled-back one-form\\[3pt]
Finite flight & Initial $(x,P)$ and independent lifts $s,S$ at fixed $k$ & The final angular data and both endpoint energies, with all first derivatives\\[3pt]
Phase zero & A block of $n$ flights & The number of periods $\sum k_j$ after shifting the two ends\\
\bottomrule
\end{tabular}
\end{table}
\FloatBarrier
\paragraph{Constants and limits.}
Throughout the paper we fix $0<\mu\le1/2$ and $0<e<1$; positive constants depend on these parameters and on the specified analyticity margins. We write $X\asymp Y$ when $|X|$ and $|Y|$ bound each other up to positive constants.
In the complex strip matching of Sections~\ref{sec:graphs_sum}--\ref{sec:propagate}, we first fix $(\mu,e)$ together with the closed function-space ball and its norm bound, next choose the inner distance parameter $D$ sufficiently large, and then let $J\to\infty$ at fixed $D$. Throughout those sections, $o_J(1)$ denotes a quantity tending to zero as $J\to\infty$ at fixed $D$ (possibly depending on $D$), whereas the implied constants multiplying $\ee^{-D}$ or $\ee^{-2D}$ in big-$O$ bounds are independent of $D$ once $D$ is sufficiently large. Only after isolating the first harmonic do we take $\limsup_{J\to\infty}$ at fixed $D$ and finally let $D\to\infty$.
In the construction of the horseshoe we first choose a sufficiently long hyperbolic chain and, with this finite chain fixed, increase the waiting integers. The inverse bounds for the two-sided problem therefore need only be uniform over the symbolic sequence and over all sufficiently large waiting integers for that chain.

\section{Parabolic half-orbits and their wave maps}\label{sec:green}

We require two descriptions of the incoming and outgoing parabolic half-orbits: prescribing the radial momentum produces the energy difference in Theorem~\ref{thm:first}, whereas prescribing the configuration enables us to approach each complex focus. In this section we construct both families together, identify the real direct-escape branches, and prove that the endpoint one-form is closed; its zero-mean consequence provides the starting point for the Fourier analysis.

\subsection{Radial inverses for two boundary conditions}\label{subsec:linear_inv}

The degeneracy of parabolic infinity precludes a direct application of the hyperbolic stable manifold theorem. For stable sets of parabolic fixed points see~\cite{BFstable}, for their parametrization see~\cite{BFLM}, and for whiskered parabolic tori in celestial mechanics see~\cite{BFM}. Boscaggin et al.~\cite{BDFT} construct half-orbits with prescribed asymptotics for homogeneous potentials with lower-order time-dependent perturbations. Because our matching argument requires prescribing either the radial velocity or the radius on a moving complex section, we construct the corresponding weighted radial inverses directly.

Set the scale $R=J^2/2$ and $\om=R^{3/2}$, and define the complex Barker variable $u$ together with the Keplerian reference parabola by
\[
  \sqrt{2}\bigl(u+\tfrac13 u^3\bigr)=w+\tau,\qquad
  r_0=1+u^2,\qquad \theta_0=\alpha+2\arctan u,\qquad j_0=\sqrt{2},
\]
where $w\in\C$ shifts the initial slow time and $\tau\in\R$ runs along either half-line. Then $\ee^{\ii(\theta_0-\alpha)}=(1+\ii u)/(1-\ii u)$, and the reference radial velocity is $g=r_0'=\sqrt{2}\,u/r_0$. A second homogeneous solution of the linearized radial operator $\pa_\tau^2-\pa_r B_{\mathrm{K}}(r_0,j_0)$ is given by
\[
  z=\frac{1-3u^2-u^4-\tfrac15 u^6}{1+u^2}.
\]
Using $u'=1/(\sqrt{2}\,r_0)$, one checks directly that $g'=(1-u^2)/r_0^3$ and $(z/g)'=-1/g^2$, so the Wronskian satisfies $zg'-z'g=1$. Throughout this section, $g(0),z(0),g'(0),z'(0)$ denote the values at $\tau=0$, that is, at Barker slow time $w$.

\begin{lemma}[Two radial inverses on parabolic half-lines]\label{lem:inverse}
We consider two families of initial data. The plus sign refers to the outgoing half-line $\tau\ge 0$ and the minus sign to the incoming half-line $\tau\le 0$.
\begin{enumerate}
\item[\textup{(I)}] \emph{Radial momentum section.} Take $u(0)=\ii b_0$ with real $b_0$ satisfying $|b_0|\le 1-2/J$, set $w=\ii v$, and let $\eps=1-|b_0|$.
\item[\textup{(II)}] \emph{Configuration section.} For the half-line $\sigma\tau\ge0$ with $\sigma\in\{-1,1\}$, take $Z=2J^2+JB_0$, where $B_0$ ranges over a fixed bounded complex set and $Y$ lies in a sufficiently small fixed complex neighborhood of
  \[
    \bigl([0,20]+\sigma 40\ii\bigr)\ \cup\ \bigl(20+\sigma\ii[0,40]\bigr).
  \]
  Choose the branch of $1+u(0)^2=\sqrt{YZ}/R$ satisfying $u(0)=\ii\bigl(1-\sqrt{2Y}/J+O(J^{-2})\bigr)$, and set $\eps=1-\Im u(0)$.
\end{enumerate}
Put $d=\Re u$, $q_0=\min(1,\eps+|d|)$, and $L_d=1+d^2$, and impose the boundary condition $v_r'(0)=0$ in family~\textup{(I)} and $v_r(0)=0$ in family~\textup{(II)}. To cancel the common pole, introduce the homogeneous solution
\[
  Z_{\mathrm{hom}}=z-\nu g,\qquad
  \nu=\begin{cases}
    z'(0)/g'(0), & \text{family \textup{(I)}},\\
    z(0)/g(0), & \text{family \textup{(II)}}.
  \end{cases}
\]
Let $f_{\mathrm{rad}}$ be continuous and satisfy $M:=\sup q_0^3 L_d^3|f_{\mathrm{rad}}|<\infty$. Under the prescribed initial condition, the linear radial equation $v_r''-\pa_r B_{\mathrm{K}}(r_0,j_0)v_r=f_{\mathrm{rad}}$ admits a unique bounded solution, given by
\begin{equation}\label{eq:greenformula}
  v_r=\A f_{\mathrm{rad}}
  :=g\int_0^\tau Z_{\mathrm{hom}}f_{\mathrm{rad}}\dd\tau'
  +Z_{\mathrm{hom}}\int_\tau^{\pm\infty} g f_{\mathrm{rad}}\dd\tau'.
\end{equation}
This solution obeys the weighted bounds
\begin{equation}\label{eq:greenbound}
  |v_r|\le C M q_0,\qquad
  |v_r'|\le C M\begin{cases}
    q_0^{-1},   & |d|\le 1,\\
    L_d^{-3/2}, & |d|\ge 1.
  \end{cases}
\end{equation}
\end{lemma}

\begin{proof}
Decompose $u=d+\ii b_1$ into its real and imaginary parts. Taking the imaginary part of Barker's equation and differentiating its real part yields
\[
  b_1\bigl(1+d^2-\tfrac13 b_1^2\bigr)=\frac{\Im w}{\sqrt{2}},\qquad
  \frac{\dif\tau}{\dif d}=\frac{\sqrt{2}\,|r_0|^2}{\Re r_0}.
\]
In family~(I) the initial point satisfies $d=0$ and $|b_1(0)|=1-\eps$. Taking absolute values in the imaginary-part relation and subtracting both sides from $2/3$ produces
\[
  \tfrac13(1-|b_1|)^2(2+|b_1|)=\tfrac13\eps^2(3-\eps)+|b_1|d^2,
\]
so that the small root satisfies $1-|b_1|\asymp q_0$.

In family~(II) we have $d_0:=\Re u(0)=O(J^{-1})$ and $\eps\asymp J^{-1}$. Suppose first that $|d|$ increases monotonically along the half-line, so that $d$ moves outward with the sign of $d_0$. Because $\dif b_1/\dif d=-2b_1 d/(1+d^2-b_1^2)$, the root $b_1\in(0,1)$ decreases as $|d|$ grows, even when $\Im w/\sqrt{2}$ lies slightly above the critical height $2/3$, without crossing $d=0$. Subtracting the initial imaginary-part identity from the current one gives
\[
  \tfrac13(1-b_1)^2(2+b_1)+\bigl(b_1(0)-b_1\bigr)d_0^2
  =\tfrac13\eps^2(3-\eps)+b_1(d^2-d_0^2).
\]
When $|d|\le 2|d_0|$, monotonicity gives $1-b_1\ge\eps$, while $d_0=O(J^{-1})$ and $\eps\asymp J^{-1}$ imply $\eps+|d|\asymp\eps$. Discarding the nonnegative second term on the left yields $(1-b_1)^2\le C(\eps^2+d^2)$ and hence $1-b_1\asymp q_0$. When $|d|\ge 2|d_0|$ and $b_1\ge 1/2$, we have $b_1 d^2-b_1(0)d_0^2\ge\tfrac12 d^2-\tfrac14 d^2=\tfrac14 d^2$, which again implies $1-b_1\asymp q_0$. When $b_1<1/2$, we have $1-b_1>1/2\ge\tfrac12 q_0$, and the identity forces $|d|$ to remain bounded away from zero, so $q_0\asymp 1$ and $1-b_1\asymp q_0$. Finally, a half-line that first crosses $d=0$ must start with $Y$ near $20$. Substituting $u(0)$ into the imaginary-part equation gives $2/3-\Im w/\sqrt{2}=2\Re Y/J^2+O(J^{-3})>0$, allowing us to apply the family~(I) identity using the root at the crossing.

Combining both cases, we have $1-|b_1|\asymp q_0$ along the entire half-line. From $r_0=(1+d^2-b_1^2)+2\ii d b_1$ it follows that $\Re r_0\asymp |r_0|\asymp q_0 L_d$ and $\dif\tau/\dif d\asymp q_0 L_d$, so the inverse Barker branch continues smoothly along the half-line and approaches the corresponding real direction at infinity. In family~(I), for real directions both complex configuration components have modulus at least $J^2\eps^2/2\ge 2$. In family~(II), the smaller modulus $R|1+\ii u|^2$ is at least $|Y|-O(J^{-1})$ when there is no crossing. At a crossing, $1-b_1$ is minimal and satisfies $(1-b_1)^2(2+b_1)/3=2\Re Y/J^2+O(J^{-3})$, so the smaller modulus is at least $\Re Y-O(J^{-1})\ge19$ after shrinking the neighborhood of the vertical segment.

We now bound the homogeneous solutions. The rational expressions immediately give $|g|\le C q_0^{-1}L_d^{-1/2}$ and $|g'|\le C q_0^{-3}L_d^{-2}$, while the multiplier $\nu$ remains uniformly bounded. Write $d_0=\Re u(0)$, so that $d_0=0$ in family~(I) and $|d_0|\le C\eps$ in family~(II). Whenever $q_0$ is sufficiently small, $|g|\asymp q_0^{-1}$. When the initial value of $q_0$ is sufficiently small, $Z_{\mathrm{hom}}(0)$ equals $1/g'(0)=O(\eps^3)$ in family~(I) and $0$ in family~(II), so $|Z_{\mathrm{hom}}(0)/g(0)|\le C\eps^4$. At $w=0$ the rational formulas apply directly, without division by $g(0)$. Integrating $(Z_{\mathrm{hom}}/g)'=-1/g^2$ over the region of small $q_0$ yields
\[
  \abs{\frac{Z_{\mathrm{hom}}}{g}}
  \le C\eps^4+C\int_{\min(d_0,d)}^{\max(d_0,d)}\min(1,\eps+|s|)^3\dd s
  \le C q_0^4.
\]
Combined with the rational bounds away from the pole, this yields $|Z_{\mathrm{hom}}|\le C q_0^3 L_d^2$ on the entire half-line. For small $q_0$, the Wronskian relation $Z_{\mathrm{hom}}'=(g'Z_{\mathrm{hom}}-1)/g$ bounds $|Z_{\mathrm{hom}}'|$, while on the remainder of $|d|\le 1$ (including at $g=0$) the rational formulas directly give $|Z_{\mathrm{hom}}'|\le C q_0$. On $|d|\ge 1$ they give $|Z_{\mathrm{hom}}'|\le C L_d^{1/2}$.

Now estimate the two integrals in \eqref{eq:greenformula}, taking oriented integrals along the negative half-line. On $|d|\le 1$ the moduli of the integrands are bounded by $C M q_0\,|\dif d'|$ and $C M q_0^{-3}\,|\dif d'|$, so the integrals have moduli $O(M q_0^2)$ and $O(M q_0^{-2})$, respectively, while on $|d|\ge 1$ the corresponding bounds are $O(M(1+|d|))$ and $O(M L_d^{-2})$. Multiplying by $g,Z_{\mathrm{hom}}$ and by $g',Z_{\mathrm{hom}}'$ yields \eqref{eq:greenbound}. Differentiating \eqref{eq:greenformula} once cancels the boundary terms, and differentiating a second time recovers $v_r''-\pa_r B_{\mathrm{K}}v_r=f_{\mathrm{rad}}$ by the Wronskian identity $Z_{\mathrm{hom}}g'-Z_{\mathrm{hom}}'g=1$. Since the difference of any two bounded solutions is a linear combination of $g$ and $Z_{\mathrm{hom}}$, boundedness at infinity eliminates the growing solution $Z_{\mathrm{hom}}$, while the initial condition $v_r'(0)=0$ (where $g'(0)\ne 0$) or $v_r(0)=0$ (where $g(0)\ne 0$) forces the coefficient of $g$ to vanish; hence the solution is unique.
\end{proof}

\subsection{Construction of the half-orbits}\label{subsec:nonlinear_inv}

Because $0<e<1$ implies $\ell'(E)=1-e\cos E\ge 1-e>0$ on $\R$, the inverse eccentric anomaly admits a holomorphic lift $E(s)$ on a neighborhood of the real axis satisfying $E(s+2\pi)=E(s)+2\pi$. By periodicity there is a uniform narrow strip on which $q_\pm$ remain bounded, and on the real axis $|a_j q|\le (1-\mu)(1+e)<2$. For both families in Lemma~\ref{lem:inverse}, we work in the relative neighborhood $|r-r_0|\le c q_0 L_d$, $|\theta-\theta_0|\le c$ and on sufficiently narrow fixed complex strips in angle and phase (noting that in family~(II) the initial angle discrepancy $\theta(0)-\theta_0(0)=O(J^{-1})$ stays well inside $|\theta-\theta_0|\le c$). In this domain the ratios $Q_j/Y$ and $\widetilde{Q}_j/Z$ have moduli bounded by a fixed constant $\lambda_0<1$ and are $O(J^{-2}q_0^{-2}L_d^{-1})$. Expanding both square roots in the Newtonian potential by the binomial series, using the barycentric identity $\sum_{j=1}^2 m_j a_j=0$ to cancel the dipole term, and applying Cauchy's estimates on slightly smaller relative radial and angular disks yields the weighted potential bounds
\begin{equation}\label{eq:Wbound}
  |W|+|W_\theta|\le C J^{-4}q_0^{-5}L_d^{-3},\qquad
  |W_r|\le C J^{-4}q_0^{-6}L_d^{-4}.
\end{equation}
Setting $A:=J^{-4}\eps^{-3}$ and using $\int_0^1(\eps+d)^{-4}\dd d\le C\eps^{-3}$, we deduce from \eqref{eq:Wbound} the integral and supremum estimate
\begin{equation}\label{eq:Wint}
  \int |W_\theta|\,|\dd\tau|+\sup q_0^3 L_d^3|W_r|\le C A.
\end{equation}

\begin{proposition}[Nonlinear parabolic half-orbits and wave maps]\label{prop:nonlinear}
For the initial data of Lemma~\ref{lem:inverse}, set
\[
  \mathfrak a=\begin{cases}
    A, & \text{family \textup{(I)}},\\
    (1+C_0)/J, & \text{family \textup{(II)}, with $|p_0|\le C_0$}.
  \end{cases}
\]
If $\mathfrak a\log J$ is sufficiently small, then on the indicated fixed complex strips in angle and phase the full system \eqref{eq:rad} admits a unique holomorphic solution in a prescribed weighted neighborhood of the reference parabola $(r_0,\theta_0,j_0)$, with the following boundary conditions and bounds:
\begin{enumerate}
\item[\textup{(i)}] In family~\textup{(I)}, the incoming asymptotic angle is $\theta_-=\alpha-\pi$, the outgoing physical angular momentum is $P_+=J$, and the two half-orbits share the initial radial momentum $p_r(0)=g(0)$, initial angle, and initial angular momentum. The corrections $v_r=r-r_0$, $k=j-j_0$, and $\theta-\theta_0$ obey
  \[
    \sup |v_r/q_0|\le C \mathfrak a,\qquad \sup |k|\le C \mathfrak a,\qquad \sup |\theta-\theta_0|\le C \mathfrak a\log J.
  \]
\item[\textup{(ii)}] In family~\textup{(II)}, the initial radius $r(0)=r_0(0)$, initial angle $\ee^{\ii(\theta(0)-\alpha)}=Y/\sqrt{YZ}$, and initial physical angular momentum $P(0)=J+p_0$ ($|p_0|\le C_0$) are prescribed. The solution tends to a parabolic limit at the corresponding end and obeys the same weighted bounds.
\end{enumerate}
In both families, $p_r-g=v_r^\prime$ satisfies the derivative bound in \eqref{eq:greenbound} with $M=C \mathfrak a$, the angle and angular momentum converge at infinity, and $H\to 0$. On the real periapsis section $w=0$, a constant replaces $\log J$ in the above bounds, and the wave maps from $(\theta,P/J)$ to $(\theta_\pm,P_\pm/J)$ agree with angle translation by $\pm\pi$ up to $O_{C^1}(J^{-4})$. The maps relating the periapsis coordinates, either set of asymptotic wave data, and the mixed data $(\theta_-,P_+/J)$ therefore admit unique smooth local inverses.
\end{proposition}

\begin{proof}
In family~(I), take as unknowns the radial and angular-momentum corrections $v_r$ and $k$ on both half-lines together with a common initial angle correction $\omega$, and set
\[
  r=r_0+v_r,\qquad j=j_0+k,\qquad
  \theta=\theta_0+\omega+\int_0^\tau\left(\frac{j}{r^2}-\frac{j_0}{r_0^2}\right)\dd\tau'.
\]
Define the nonlinear iteration successively by
\begin{align}
  k_*&=-\int_\tau^{+\infty} W_\theta\dd\tau',\nonumber\\
  f_{\mathrm{rad}}&=B_{\mathrm{K}}(r,j)-B_{\mathrm{K}}(r_0,j_0)
    -\pa_r B_{\mathrm{K}}(r_0,j_0)v_r-\pa_j B_{\mathrm{K}}(r_0,j_0)(k-k_*)
    + W_r,\label{eq:map}\\
  v_*&=\A f_{\mathrm{rad}},\qquad
  \omega_*=-\int_0^{-\infty}\left(\frac{j_0+k_*}{(r_0+v_*)^2}-\frac{j_0}{r_0^2}\right)\dd\tau'.\nonumber
\end{align}
Here the integral defining $k_*$ is split at $\tau=0$ whenever it crosses the section, so that the two half-orbits share their initial angular momentum and satisfy $j\to\sqrt{2}$ at outgoing infinity, while $\omega_*$ enforces the incoming condition $\theta_-=\alpha-\pi$. In family~(II), we fix $\omega$ by the initial condition $\ee^{\ii(\theta(0)-\alpha)}=Y/\sqrt{YZ}$, set $k_*=p_0/\sqrt{R}+\int_0^\tau W_\theta\dd\tau'$, and omit the equation for $\omega_*$.

Equip the space of unknowns with the norm given by the maximum of $\sup|v_r/q_0|$, $\sup|k|$, and (in family~(I)) $|\omega|/\log J$, and consider the closed ball of radius $M_0\mathfrak a$, excluding prescribed quantities from the unknowns. Since $\int q_0^{-2}L_d^{-2}|\dd\tau|\le C\log J$, the angular deviation is $O(M_0\mathfrak a\log J)$. On this ball we have $|\pa_r^2 B_{\mathrm{K}}|\le C(|r|^{-4}+|r|^{-5})$, $|\pa_{rj} B_{\mathrm{K}}|\le C|r|^{-4}$, and $|\pa_j^2 B_{\mathrm{K}}|\le C|r|^{-3}$, so the quadratic Taylor remainder of $B_{\mathrm{K}}$ multiplied by $q_0^3 L_d^3$ is $O(M_0^2\mathfrak a^2)$. By \eqref{eq:Wint} and Lemma~\ref{lem:inverse}, the output norm does not exceed $C(\mathfrak a+M_0^2\mathfrak a^2)$. Choosing $M_0$ sufficiently large first and then taking $\mathfrak a\log J$ small enough ensures that the iteration maps the ball into the concentric ball of relative radius $1/8$. Applying Cauchy's estimate along each complex unit direction shows that the map has Lipschitz constant at most $1/4$ on the concentric ball of relative radius $1/2$. By the contraction mapping principle there is a unique fixed point in this ball, at which $\pa_j B_{\mathrm{K}}(k_*-k)$ vanishes and the full system \eqref{eq:rad} is recovered.

To establish holomorphy in the parameters and overlap compatibility, freeze the weights at each base point $w$. For a small shift $\Delta w$, the relation $u'=1/(\sqrt{2}\,r_0)$ yields $|\Delta u|\le C|\Delta w|/(q_0 L_d)$, so taking $|\Delta w|\ll\eps^2$ preserves all comparison bounds and square-root margins. The quotient estimate for $Z_{\mathrm{hom}}/g$ remains valid and the improper integrals converge locally uniformly, so the iterates depend holomorphically on the parameters and local uniqueness identifies the solutions on overlapping neighborhoods.

Finally, on the real periapsis section $w=0$ we have $\eps=1$, so every $\log J$ factor may be replaced by a constant. The real-axis argument applies unchanged at $e=0$, where $E=s$. Given a real initial angle and a real initial scaled angular momentum $j_c$ close to $\sqrt{2}$, combining the momentum integral of family~(II) with the Neumann condition $v_r'(0)=0$ of family~(I) again yields a contraction. To compute spatial derivatives with respect to the initial momentum, replace the reference orbit by the Keplerian parabola of initial momentum $j_c$, namely $m r_0(\tau/m^{3/2})$ with $m=j_c^2/2$, while holding physical time $s+\om\tau$ fixed. Direct differentiation gives
\[
  \pa_m\bigl[m r_0(\tau/m^{3/2})\bigr]=r_0-\tfrac32(\tau/m^{3/2})g=\frac{1-u^2}{1+u^2}.
\]
Because this derivative is uniformly bounded along each half-line, repeating the contraction on a small complex parameter disk and applying Cauchy's estimate shows that in $(\theta,P/J)$ coordinates each wave map equals angle translation by $\pm\pi$ plus $O_{C^1}(J^{-4})$. Hence the equations relating periapsis data, either wave data, and the mixed data are small perturbations of the identity and admit unique smooth local inverses. Evaluating at $\tau=0$ also yields $\rho^\pm/R=(P/J)^2+O_{C^1}(J^{-4})$ with derivatives in $(\theta,P/J)$, so on a smaller neighborhood $\pa_P\rho^\pm>0$ and both graphs invert smoothly to $P^\pm(\rho,\theta,s)$. Since only uniform boundedness of the primary positions is used on the real axis, these spatial derivative estimates hold uniformly for $0\le e<1$.
\end{proof}

\subsection{Direct escape and local uniqueness}\label{subsec:direct_escape}

We next identify the physical branches selected by Proposition~\ref{prop:nonlinear}, which will allow us to change the fixed reference scale when varying the outgoing angular momentum in Section~\ref{sec:chain}.

\begin{proposition}[Direct escape and the contraction solution]\label{prop:direct_escape}
Take sufficiently large $R=J^2/2$. Suppose a real outgoing orbit starts at periapsis $\tau=0$ with $r'(0)=0$, initial angular momentum $j_c$ in a fixed small neighborhood of $\sqrt{2}$, and radius $r(0)$ sufficiently close to $m=j_c^2/2$, and escapes monotonically with $r'(\tau)>0$ for all $\tau>0$ and $p_r\to 0$. Then this half-orbit coincides with the outgoing solution constructed at the end of the proof of Proposition~\ref{prop:nonlinear} for the same $(\theta(0),j_c,s)$, using the reference radius $m r_0(\tau/m^{3/2})$. Conversely, every real outgoing solution constructed at periapsis in Proposition~\ref{prop:nonlinear} satisfies $r'(0)=0$ and $r'(\tau)>0$ for all $\tau>0$, and escapes monotonically to infinity. The incoming assertion follows by reversing time and reflecting across the major axis, which preserves the sign of angular momentum.
\end{proposition}

\begin{proof}
Let $r_{\mathrm{K}}$ be the reference Keplerian parabola with the same initial angular momentum $j_c$, and fix a large slow time $T_1$ so that $r_{\mathrm{K}}(T_1)>30$. Putting $\delta_r=r(0)-m$, local Lipschitz estimates for \eqref{eq:rad} and Gronwall's inequality bound the state discrepancy on $[0,T_1]$ by $C_{T_1}(|\delta_r|+R^{-2})$, and in particular $|j-j_c|\le C_{T_1}R^{-2}$.

For real $r\ge 30$, expanding $R\Phi$ in powers of $(Rr)^{-1}$ and using the identity $\sum_j m_ja_j=0$ gives $|W_r|\le CR^{-2}r^{-4}$ and $|W_\theta|\le CR^{-2}r^{-3}$ uniformly in the angles; these estimates hold prior to any comparison with the reference orbit. For $\tau\ge T_1$, as long as $|j|\le 2$, we therefore have $p_r'\le -1/(2r^2)$, and dividing by $r>0$ yields $r^{-3}\le -2p_r'/r$. Integrating by parts on $[T_1,\tau]$ and using $r'=p_r>0$ on that interval, we obtain
\[
  \int_{T_1}^\tau r^{-3}\dd\tau'
  \le -2\int_{T_1}^\tau\frac{p_r'}{r}\dd\tau'
  =\frac{2p_r(T_1)}{r(T_1)}-\frac{2p_r(\tau)}{r(\tau)}
   -2\int_{T_1}^\tau\frac{p_r^2}{r^2}\dd\tau'
  \le\frac{2p_r(T_1)}{r(T_1)}.
\]
Combined with the torque bound $|j'|\le C R^{-2}r^{-3}$, a standard continuity argument closes the uniform estimate $|j-j_c|\le C R^{-2}$ for all $\tau\ge 0$.

For $r\ge 30$, since $p_r\to 0$ as $\tau\to+\infty$, integrating $\dif(p_r^2/2)/\dif r=B_{\mathrm{K}}(r,j)+W_r$ backward from infinity gives
\[
  \tfrac12 p_r^2=\frac1r-\frac{j_c^2}{2r^2}+O\bigl(R^{-2}r^{-2}\bigr).
\]
At equal radii $r\ge 30$ on the outgoing tails, where $p_r,r_{\mathrm{K}}'\asymp r^{-1/2}$, the reciprocal radial velocities therefore satisfy $|\dif\tau/\dif r-\dif\tau_{\mathrm{K}}/\dif r|\le C R^{-2}r^{-1/2}$. Comparing arrival times at a common radius near that reached at $T_1$ and integrating out to an arbitrary radius $r$, we see that the arrival times at $r$ differ by at most $C(|\delta_r|+R^{-2}\sqrt{r})$. Since both arrival-time functions are comparable to $r^{3/2}$ while the reference radial speed is $O(r^{-1/2})$, evaluating at a common slow time $\tau$ yields $|r(\tau)-r_{\mathrm{K}}(\tau)|\le C(|\delta_r|+R^{-2})$. Integrating $\theta'=j/r^2$ then bounds the angular discrepancy to the same order.

Because bounded radial displacement excludes the growing homogeneous solution, with the initial angle and $j_c$ fixed the orbit solves the Neumann integral equation about $r_{\mathrm K}$, with $j-j_c$ obtained by integrating the torque from $\tau=0$. Because its output is $O(R^{-2}+\text{ball radius}^2)$ with Lipschitz constant $O(R^{-2}+\text{ball radius})$, we first choose a sufficiently small closed ball independent of $R$ on which the operator contracts, and then shrink the initial radius neighborhood so that the orbit lies inside that ball. The solution in the $O(R^{-2})$ ball constructed for these same initial data lies in this fixed ball for all large $R$, so the two coincide. Conversely, the real outgoing solution of Proposition~\ref{prop:nonlinear} satisfies $r'(0)=0$ and has strictly positive radial acceleration near periapsis, while outside any fixed neighborhood of $\tau=0$ we have $r_{\mathrm{K}}'\ge c(1+\tau)^{-1/3}$, which strictly dominates the derivative correction $O(R^{-2}(1+\tau)^{-1})$ from \eqref{eq:greenbound}. Thus $r'(\tau)>0$ for all $\tau>0$, so the orbit escapes directly and monotonically. Because this comparison relies only on a uniform bound on the primary positions, it remains valid at the circular endpoint $e=0$ as well.
\end{proof}

\subsection{Closed endpoint one-forms and zero mean}\label{subsec:closed_form}

\begin{lemma}[Closedness of the endpoint one-form and zero mean]\label{lem:closed_form}
Fix the masses, eccentricity, scale $J$, and reference direction $\alpha$, and take differentials only in the section variables. For the parabolic families of Proposition~\ref{prop:nonlinear}, fix either the incoming asymptotic angle $\theta_-$ on the incoming family or the outgoing physical angular momentum $P_+$ on the outgoing family. Then the pullback of $\lambda$ to the initial section is closed; in particular, on the mixed section of family~\textup{(I)}, the normalized energy difference $h$ satisfies $\av{h}_s=0$ over the primary phase $s\in\T$.
\end{lemma}

\begin{proof}
Varying the physical action $\int(\tfrac12\dot X^2+\Phi)\dd s$ of a finite orbit segment with respect to its section data and integrating by parts using Newton's equation with potential $\Phi$ yields the difference between the final and initial values of $\lambda$. Along a smooth closed curve in these data, truncate the far end at a fixed slow time; since the scale is fixed, the physical duration is fixed as well. By Proposition~\ref{prop:nonlinear}, the parameter differential of the distant radius remains bounded (the reference time translation differentiates to $g$, while the remaining part is bounded by Cauchy's estimate on a slightly smaller disk), whereas $p_r\to 0$ and $H\to 0$, and the distant angle $\theta$ and angular momentum $P$ converge uniformly together with their parameter derivatives. Passing to the limit shows that the integral of $\lambda-P_\pm\dd\theta_\pm$ around every such loop vanishes, where $\theta_\pm$ is lifted continuously along the loop. Fixing $\theta_-$ makes the far term vanish identically, while fixing $P_+$ makes it locally exact; in either case the initial pullback of $\lambda$ is closed.

Around a full loop in the initial phase $s\in\T$, the outgoing angle in family~(I) equals a fixed reference angle plus a bounded $2\pi$-periodic correction, so its net increment vanishes and hence $\int_0^{2\pi} h(s)\dd s=0$. These identities extend from real to complex parameters by holomorphy (or equivalently by performing the same integration by parts directly in the complex action).
\end{proof}

\section{Transport of the energy difference in complex time}\label{sec:outer}

On the radial momentum section the two half-orbits need not share the same radius, and closedness of the endpoint one-form yields a transport equation for their energy difference. We first transform this equation so that the Fourier coefficients evolve independently, and then locate the outer section from which the two parabolic graphs will be continued toward the complex foci.

\subsection{Exact diagonalization of the transport equation}\label{subsec:diag}

Estimating Fourier coefficients solely from the width of an analyticity strip yields upper bounds, whereas determining the leading coefficient of an exponentially small splitting also requires computing boundary data near the complex singularities. For the rapidly forced pendulum see~\cite{DS92,GOS}. Related splitting problems for maps include the standard map~\cite{Gel99}, the perturbed McMillan map~\cite{MSS} and invariant manifolds of parabolic points~\cite{BFsplit}. Gelfreich~\cite{Gel97} discusses the use of the Melnikov method at exponential scales, and in certain singular perturbation regimes even the prefactor predicted by a first-order Melnikov integral can fail~\cite{BFGS}. We therefore retain the exact mean transport velocity and determine the leading coefficient from a nonlinear boundary value problem.

On the mixed section of family~(I) in Proposition~\ref{prop:nonlinear}, set $\Delta r=r_+-r_-$ and let $\bar B_{\mathrm{K}}$ denote the average of $B_{\mathrm{K}}(r,j)+W_r$ along the segment connecting $r_-$ and $r_+$. Since the two half-orbits share the initial angle, angular momentum, and radial velocity $p_r=g(0)$, equations \eqref{eq:rad} and \eqref{eq:hdef} give
\[
  h=\frac{\bar B_{\mathrm{K}}\Delta r}{RJ},\qquad
  b_*=\frac{g'(0)}{\bar B_{\mathrm{K}}},\qquad
  |b_*-1|\le C \mathfrak a,\qquad |h|\le C J^{-3}\mathfrak a\eps^{-2},
\]
where we used $g'(0)\asymp\eps^{-3}$, the $O(\mathfrak a)$ bounds on the relative radial and momentum corrections, and $W_r/g'(0)=O(\mathfrak a)$. By Lemma~\ref{lem:closed_form}, subtracting the incoming pullback of $\lambda$ from the outgoing pullback at the initial section, dividing by $J$, and subtracting the exact differential $\dif\bigl(\sqrt{R}\,g(0)\Delta r/J\bigr)$ eliminates the shared angular terms and produces, without dividing by $h$, the closed one-form and associated transport equation
\begin{equation}\label{eq:closed}
  -\om b_* h\dd w+h\dd s,\qquad \av{h}_s=0,\qquad
  \pa_v h=-\ii\om\pa_s(b_* h)\quad (w=\ii v).
\end{equation}

Put $a=1-2/J$ and $V_0=\sqrt2(a-a^3/3)$. We straighten the transport on $[-V_0,V_0]$ while retaining the mean velocity, writing $b(v,s)=b_*(\ii v,s)$ in this subsection only.

\begin{proposition}[Diagonalization of the density]\label{prop:diag}
There is a small holomorphic change of phase $s=\sigma+\beta(v,\sigma)$ with $\av\beta_\sigma=0$, determined by
\begin{equation}\label{eq:beta}
\begin{aligned}
 c_v&=\av{b(v,\sigma+\beta)}_\sigma,\\
 (\pa_v+\ii\om c_v\pa_\sigma)\beta&=\ii\om(b(v,\sigma+\beta)-c_v),\\
 \beta_n(V_0)&=0\quad(n>0),\qquad \beta_n(-V_0)=0\quad(n<0).
\end{aligned}
\end{equation}
Here $\beta_n$ denotes the $n$th Fourier coefficient of $\beta$ in $\sigma$. On a fixed narrower phase strip,
$|c_v-1|\le C A(v)$, $\|\beta\|_{C^1_\sigma}\le C J^{-1}$, and
$\|\beta(0,\cdot)\|_{C^1_\sigma}\le C J^{-4}$, and the central phase change $\beta(0,\cdot)$ is real for real directions.
For the density $H^{\mathrm{tr}}=h(v,\sigma+\beta)(1+\beta_\sigma)$, with $h(v,s)$ denoting the section value at $w=\ii v$, one has
\begin{equation}\label{eq:diag}
  H_0(v)=0,\qquad
  H_n(v)=H_n(0)\exp\left(n\om\int_0^v c_u\dd u\right)\qquad (n\ne 0).
\end{equation}
In particular,
\begin{equation}\label{eq:high}
  |H_n(0)|\le C J^{-2}\exp\bigl[-|n|\bigl(\tfrac13 J^3-2J-C\bigr)\bigr]\qquad (n\ne 0).
\end{equation}
\end{proposition}

\begin{proof}
Choose $\nu_0>0$ so that the bounds of Section~\ref{sec:green} hold on $|\Im s|\le4\nu_0$; the Fourier coefficients of $b-1$ then have modulus at most $CA(v)\ee^{-4\nu_0|n|}$. Work in a fixed small ball inside the zero-mean subspace of the Banach algebra equipped with the norm $\sum_n\ee^{\nu_0|n|}\sup_v|\beta_n(v)|$. In the $n$th Fourier summand, the substitution introduces a factor $\ee^{\ii n\beta}$ of algebra norm at most $\exp(|n|\|\beta\|)$, while taking a difference quotient in $\beta$ incurs an additional factor of $|n|$. Since $\sup_v A(v)=O(J^{-1})$, it follows that $b(v,\sigma+\beta)-1$ has norm and Lipschitz constant $O(J^{-1})$, and at each $v$ its weighted Fourier sum is $O(A(v))$.

Moving $\ii\om(c_v-1)\pa_\sigma\beta$ to the right-hand side of \eqref{eq:beta}, we invert the constant-speed operator from $V_0$ for Fourier coefficients with $n>0$ and from $-V_0$ for those with $n<0$. For each nonzero index $n$, the integral of the modulus of the kernel multiplied by $\om$ is at most $1/|n|$, which cancels the derivative multiplier $|n|$ because $c_v$ is independent of $\sigma$. The resulting operator is therefore a contraction with Lipschitz constant $O(J^{-1})$ and value $O(J^{-1})$ at zero. For real directions, reflection swaps the two boundary conditions, so uniqueness in the ball and complex conjugation yield $\overline{\beta(-v,\bar\sigma)}=\beta(v,\sigma)$. At $v=0$, the inner half of the integration interval has $A=O(J^{-4})$ while the outer half gains the exponential factor $\exp(-\om V_0/2)$ with $V_0$ bounded below, and shrinking the strip yields the stated $C^1_\sigma$ bounds. The same estimates hold uniformly on fixed small complex direction strips, with the reality property restricted to real directions.

By \eqref{eq:closed} and \eqref{eq:beta}, the pulled-back density satisfies $\pa_v H^{\mathrm{tr}}=-\ii\om c_v\pa_\sigma H^{\mathrm{tr}}$, and its mean vanishes because $h\,\dd s$ has a periodic primitive at each fixed $v$. Integrating term by term in the Fourier series proves \eqref{eq:diag}. Since $|\dd v|=\sqrt2\,\eps(2-\eps)|\dd\eps|$, we have
\[
  \om\int_{-V_0}^{V_0} A(v)\dd v\le C J^{-1}\int_{2/J}^1\eps^{-2}\dd\eps\le C.
\]
Combining this estimate with $|H^{\mathrm{tr}}(\pm V_0,\cdot)|\le C J^{-2}$ and $\om V_0=\tfrac13 J^3-2J+\tfrac43$ in \eqref{eq:diag} yields \eqref{eq:high}.
\end{proof}

\subsection{Outer limits of the Keplerian invariants}\label{subsec:three_integrals}

We now pass to fixed outer sections in the two families of Lemma~\ref{lem:inverse}. In family~(I), fix a real number $y\ge 20$ and set $u(0)=\ii(1-z_*/J)$ with $z_*=\sqrt{2y}$, so that $\om v=\tfrac13 J^3-Jy+\tfrac16 z_*^3$. In family~(II), set $y=Y(0)$ and $z_*=\sqrt{2y}$. For sufficiently large $|\lambda|$ away from the negative real axis, using the branch continued from the positive real axis, define
\begin{gather*}
  F_{\mathrm{out}}(\lambda,s)=\sum_{j=1}^2 m_j\bigl(1-Q_j(s)/\lambda\bigr)^{-1/2}-1,\qquad
  f(\lambda)=\av{F_{\mathrm{out}}(\lambda,s)}_s,\\
  I(y)=\int_y^\infty f(\lambda)\frac{\dd\lambda}{\sqrt{2\lambda}},\qquad
  \kappa(y)=\frac{z_* f(y)+I(y)}{2},
\end{gather*}
where the integration path stays within this outer region and tends to infinity along a ray. Dipole cancellation ensures $f(\lambda)=O(\lambda^{-2})$, so the integral converges absolutely.

For sufficiently large $\Re y$, shift the eccentric anomaly in the average over the primaries from the real axis to $E=x+\ii\eta$. At any intermediate height $h\in[0,\eta]$,
\[
  q_+(x+\ii h)=\frac{1+b}{2}\ee^{-h+\ii x}+\frac{1-b}{2}\ee^{h-\ii x}-e.
\]
The sum of the two positive coefficients is $\cosh h-b\sinh h$, which equals $1$ at $h=0$ and has derivative $\cosh h(\tanh h-b)\le 0$ on $[0,\eta]$ because $\tanh\eta=b$. Thus $|q_+|\le 1+e$ throughout the closed strip $0\le\Im E\le\eta$, so no singularity is crossed during the shift. At $h=\eta$ we have $q_+=-e\varphi(x)$ and $\ell'(x+\ii\eta)=\varphi(x)+\ii b\sin x$, whose odd part integrates to zero. Hence in the outer region \eqref{eq:Sdef} agrees with $S(y)=\frac{\sqrt{2}}{3}\sum_{j=1}^2 m_j\av{(y-Q_j)^{3/2}}_s$. Differentiating and noting that the expansion at infinity starts at second order yields the identities
\begin{equation}\label{eq:ident}
  S''(y)=\frac{1+f(y)}{2z_*},\qquad
  I(y)=z_*-2S'(y),\qquad
  S(y)=\tfrac16 z_*^3+\tfrac12\int_y^\infty I(\lambda)\dd\lambda.
\end{equation}
Although the original real-phase integrand can become singular at $\lambda=Q_j(s)$, we shift the averaging contour only in the outer region. In the inner region, \eqref{eq:Sdef} directly provides the analytic continuation of the averaged primitive $S$ in the right half-plane $\Re Y>\max\bigl(0,\max_j\Re y_j\bigr)$.

\begin{lemma}[Outer limits for angular momentum, Kepler energy, and the Runge--Lenz vector]\label{lem:three}
Let $\HH_K=\HH+W$ be the scaled Kepler energy and let $\mathscr{E}=\ee^{\ii(\theta-\alpha)}(j^2/r-1-\ii j p_r)$ denote the complex component of the Laplace--Runge--Lenz vector. Along the corresponding half-lines of Lemma~\ref{lem:inverse}, the limits
\begin{equation}\label{eq:threeeq}
  \begin{gathered}
    P(0)-P_+=\kappa(y)+o(1)\ (+),\qquad
    \frac{\HH_K(0)}{J}=\frac{f(y)}{2z_*}+o(1)\ (\pm),\\
    J\bigl(\mathscr{E}(0)-\mathscr{E}_-\bigr)=\frac{z_* f(y)}{2}+o(1)\ (-),
  \end{gathered}
\end{equation}
where $\mathscr{E}_-=-\ee^{\ii(\theta_--\alpha)}$, hold uniformly as $J\to\infty$ for fast phases in a fixed narrow strip about the real axis, for $y$ in compact subsets of the outer domains of Lemma~\ref{lem:inverse} (real $y\ge 20$ in family~\textup{(I)} and the prescribed complex neighborhoods in family~\textup{(II)}), and for $|\alpha-\alpha_0|\le 1/J$.
\end{lemma}

\begin{proof}
Introduce the inner time variable $t=J^2\tau/(2\sqrt{2})$, set $\lambda=y+\ii t$ and $z_t=\sqrt{2\lambda}$ on the principal branch, and write $\zeta_u=1+\ii u$. Barker's equation then becomes
\[
  J^2\bigl(\tfrac12\zeta_u^2-\tfrac16\zeta_u^3\bigr)=y+\ii t+O(J^{-1}).
\]
On every bounded $t$-interval, the half-ray $\lambda=y+\ii t$ stays at a positive distance from the origin and the negative real cut. Lemma~\ref{lem:inverse} and Proposition~\ref{prop:nonlinear} (with $\mathfrak a=O(J^{-1})$) imply that, uniformly on bounded $t$-intervals,
\[
  J\zeta_u\to z_t,\qquad Jr\to 2z_t,\qquad J\ee^{\ii(\theta-\alpha)}\to \frac{z_t}{2},\qquad
  \frac{p_r}{J}\to \frac{\ii}{\sqrt{2}\,z_t},\qquad j\to\sqrt{2}.
\]
Differentiating $W=r^{-1}\bigl[\sum_{j=1}^2 m_j(1-Q_j/Y)^{-1/2}(1-\widetilde{Q}_j/Z)^{-1/2}-1\bigr]$ and using $Z/J^2\to 2$ gives, uniformly at fast phase $s+Jt$,
\[
  \left(\frac{W}{J},\;\frac{W_\theta}{J},\;\frac{W_r}{J^2}\right)
  =\left(\frac{F_{\mathrm{out}}(\lambda,s+Jt)}{2z_t},\;
    \frac{\ii\lambda\pa_\lambda F_{\mathrm{out}}(\lambda,s+Jt)}{2z_t},\;
    \frac{-F_{\mathrm{out}}+\lambda\pa_\lambda F_{\mathrm{out}}}{4z_t^2}\right)+o(1).
\]
On any bounded $t$-interval, taking a bounded periodic primitive of the zero-mean part of each leading coefficient and integrating by parts in the slow variable reduces the averaging error to $O(J^{-1})$.

On the other hand, direct differentiation using \eqref{eq:rad} gives the exact evolution equations
\[
  P'=\sqrt{R}\,W_\theta,\qquad
  \HH_K'=p_r W_r+\frac{j}{r^2}W_\theta,\qquad
  \mathscr{E}'=\ee^{\ii(\theta-\alpha)}\Bigl(\Bigl(\frac{2j}{r}-\ii p_r\Bigr)W_\theta-\ii j W_r\Bigr).
\]
To justify passing to the limit along the full half-lines, we control the tails uniformly. On $|d|\le 1$, combining $|\ee^{\ii(\theta-\alpha)}|\le C q_0$, $|p_r|\le C/q_0$, $\dif\tau/\dif d\asymp q_0 L_d$, and \eqref{eq:Wbound} bounds the densities of $|\dif P|$, $|\dif\HH_K|/J$, and $J|\dif\mathscr{E}|$ with respect to $|\dif d|$ by $C J^{-3}q_0^{-4}$, $C J^{-5}q_0^{-6}$, and $C J^{-3}q_0^{-4}$, respectively. On $|d|\ge 1$ the corresponding bounds are $C J^{-3}L_d^{-2}$, $C J^{-5}L_d^{-3}$, and $C J^{-3}L_d^{-2}$. Hence the tail over $J|d|>M_1$ contributes at most $O\bigl((1+M_1)^{-3}\bigr)+O(J^{-3})$, whereas on $J|d|\le M_1$ we have the uniform bound $|t|\le C(1+M_1)^2$.

Fixing a large cutoff $M_1$, letting $J\to\infty$, and then sending $M_1\to\infty$, we substitute $\dif\tau=2\sqrt{2}\,\dif\lambda/(\ii J^2)$ to obtain the limiting oriented differentials
\[
  \frac{\lambda f'(\lambda)}{z_t}\dd\lambda,\qquad
  \frac{2\lambda f'(\lambda)-f(\lambda)}{2z_t^3}\dd\lambda=\dif\left(\frac{f(\lambda)}{2z_t}\right),\qquad
  \frac{2\lambda f'(\lambda)+f(\lambda)}{2z_t}\dd\lambda=\dif\left(\frac{z_t f(\lambda)}{2}\right).
\]
Integrating the first from outgoing infinity to $y$, rotating the ray to positive real infinity using $f(\lambda)=O(\lambda^{-2})$, and integrating by parts with $\lambda/z_t=z_t/2$ yields $-\int_y^\infty \lambda f'(\lambda)/z_t\dd\lambda=\kappa(y)$. The primitives in the other two differentials vanish at their respective parabolic ends, so accounting for orientation yields \eqref{eq:threeeq}.
\end{proof}

\subsection{Displacement of the radial section and accumulated drift}\label{subsec:outer_drift}

\begin{proposition}[Configuration and drift at an outer radial section]\label{prop:outer_drift}
On the fixed outer section $y\ge 20$ of family~\textup{(I)} in Lemma~\ref{lem:inverse}, uniformly for fast phases in a fixed narrow strip about the real axis and for $|\alpha-\alpha_0|\le 1/J$ as $J\to\infty$,
\begin{equation}\label{eq:Yb}
  \begin{gathered}
    Y_\pm=y-\frac{y z_* f(y)}{J}+o(J^{-1}),\\
    \frac{Z_\pm-2J^2}{J}=-2z_*+4\kappa(y)-2z_* f(y)+o(1)=-4S'(y)+o(1),
  \end{gathered}
\end{equation}
and the mean transport velocity $c_u$ of Proposition~\ref{prop:diag} satisfies
\begin{equation}\label{eq:drift}
  \om\int_0^{v(y)} c_u\dd u=\tfrac13 J^3-Jy+y z_* f(y)+S(y)+o(1)
  =\tfrac13 J^3-JY_\pm+S(y)+o(1).
\end{equation}
\end{proposition}

\begin{proof}
Write $\kappa_J:=P(0)-J=J\bigl(j(0)/\sqrt{2}-1\bigr)$ and $\chi_\pm:=J(r_\pm/r_0-1)$. Since $A=O(J^{-1})$ at fixed $y\ge 20$, Proposition~\ref{prop:nonlinear} shows that $\kappa_J$ and $\chi_\pm$ are uniformly bounded and $\theta-\theta_0=O(J^{-1}\log J)$. Holding the section radial velocity $p_r=g(0)$ fixed, we expand $\HH_K(0)/J$ and $J(\mathscr{E}(0)-1)$ about the reference parabola, where $\mathscr{E}$ equals $1$ and the two terms $j_0^2/r_0$ and $-\ii j_0 p_r$ inside the parentheses each contribute $1/2$ in the limit after multiplication by $\ee^{\ii(\theta_0-\alpha)}$. Retaining $\kappa_J$ and $\chi_\pm$ yields the Taylor expansions
\begin{align*}
  \frac{\HH_K(0)}{J}&=\frac{\kappa_J-\chi_\pm}{2z_*^2}+O(J^{-1}),\\
  J\bigl(\mathscr{E}(0)-1\bigr)&=\ii J(\theta-\theta_0)+\frac{3\kappa_J-\chi_-}{2}+O(J^{-1}\log^2 J),
\end{align*}
where the second remainder comes from $J(\theta-\theta_0)^2$. Substituting the limits $\kappa_J=\kappa(y)+o(1)$, $\HH_K(0)/J=f(y)/(2z_*)+o(1)$, and $J(\mathscr{E}(0)-1)=z_* f(y)/2+o(1)$ from Lemma~\ref{lem:three} introduces an additional $o(1)$ error and yields
\[
  \chi_\pm=\kappa(y)-z_* f(y)+o(1),\qquad \ii J(\theta-\theta_0)=-\kappa(y)+o(1).
\]
In the small configuration component $Y_\pm=R r_\pm\ee^{\ii(\theta-\alpha)}$, whose reference value is $R r_0\ee^{\ii(\theta_0-\alpha)}=y$, the terms involving $\kappa(y)$ cancel, proving the first asymptotic in \eqref{eq:Yb}. In the large component $Z_\pm=R r_\pm\ee^{-\ii(\theta-\alpha)}$, the reference value $(2J-z_*)^2/2=2J^2-2J z_*+y$ is multiplied by the relative factor $1+(2\kappa(y)-z_* f(y))/J+o(J^{-1})$. Invoking $2\kappa-z_* f=I=z_*-2S'$ from \eqref{eq:ident} then gives the second asymptotic in \eqref{eq:Yb}.

To compute the accumulated drift, expand $B_{\mathrm{K}}$ and $W_r$ along the segment between $r_-$ and $r_+$ using $g'(0)\sim J^3/(4z_*^3)$ and the preceding limits to obtain
\[
  J\left(\frac{B_{\mathrm{K}}}{g'(0)}-1\right)=2\kappa-3(\kappa-z_* f)+o(1),\qquad
  \frac{J W_r}{g'(0)}=z_*\bigl(-F_{\mathrm{out}}+y\pa_y F_{\mathrm{out}}\bigr)+o(1).
\]
Averaging $B_{\mathrm{K}}+W_r$ along the radial segment, inverting $b_*^{-1}=\bar B_{\mathrm{K}}/g'(0)$, and averaging over $\sigma$ at the shifted phase $\sigma+\beta$ in \eqref{eq:beta} gives a vanishing phase-shift contribution to $J(b_*-1)$, since $\pa_s b_*=O(A)$ on a narrower strip and $\beta=O(J^{-1})$. It follows that
\[
  J\bigl(c_{v(y)}-1\bigr)\longrightarrow \kappa(y)-2z_* f(y)-z_* y f'(y)
  =\tfrac12 I(y)-\bigl(y z_* f(y)\bigr)'.
\]
On $20\le y\le J^2/2$, the estimate $A\asymp J^{-1}y^{-3/2}$ provides the integrable majorant $J|c_{v(y)}-1|\le C z_*^{-3}$, while $-\om\dd v=(J-z_*/2)\dd y$. Applying dominated convergence to the integral from $y$ to $J^2/2$ and invoking \eqref{eq:ident} yields
\[
  \om\int_0^{v(y)}(c_u-1)\dd u=y z_* f(y)+\tfrac12\int_y^\infty I(\lambda)\dd\lambda+o(1).
\]
Adding $\om v(y)=\tfrac13 J^3-Jy+\tfrac16 z_*^3$ and substituting \eqref{eq:ident} and \eqref{eq:Yb} proves \eqref{eq:drift}. Because the displacement $J(Y_\pm-y)$ is of order one, it contributes an $O(1)$ shift to \eqref{eq:drift} and hence a nontrivial factor upon exponentiation.
\end{proof}

\section{Parabolic graphs and the two focal contributions}\label{sec:graphs_sum}

The transport equation governs the evolution of each Fourier coefficient once its boundary value is known. To determine that value we now prescribe the configuration, using family~\textup{(II)} of Lemma~\ref{lem:inverse}, whose outer limits from Lemma~\ref{lem:three} yield two holomorphic graphs over $(Y,B_0,E)$. The singular kernels arising between them must then be summed uniformly across all directions, even when the two focal contributions have comparable size.

\subsection{Two holomorphic graphs on configuration sections}\label{subsec:graphs}

When two invariant manifolds are compared via their action primitives, coordinate changes alter the expression for the splitting. For splitting potentials of whiskered tori see~\cite{DG00}. The geometric measurement of splitting in higher dimensions is developed in~\cite{Sauzin,LMS}. Having prescribed the outgoing physical angular momentum and the incoming asymptotic angle at the two ends, we represent the two parabolic half-orbit families as holomorphic graphs over configuration variables so that the differentials of their local primitives can be compared in Section~\ref{sec:bvp_match} without losing the exponentially small velocity difference.

Returning to the complex coordinates \eqref{eq:YZ}, we introduce the parametrization
\[
  Z=2J^2+J B_0,\qquad U=\frac{\ii}{J}\left(1+\frac{a}{J}\right).
\]
On the end domains of family~(II) in Lemma~\ref{lem:inverse}, the next proposition represents the outgoing half-orbits ($P_+=J$) and incoming half-orbits ($\theta_-=\alpha-\pi$) as holomorphic graphs over $(Y,B_0,E)$, establishes their limiting slopes, and verifies compatibility with the complex Newtonian flow.

\begin{proposition}[Parabolic graphs and their limiting slopes]\label{prop:slopes}
Use the plus domains of family~\textup{(II)} in Lemma~\ref{lem:inverse} for the outgoing graph and the minus domains for the incoming graph. On these respective domains, for $B_0$ in any fixed bounded complex set, for $|\alpha-\alpha_0|\le 1/J$, and on a sufficiently small fixed open neighborhood of the closed strip $0\le\Im E\le\eta$, there exist $2\pi$-periodic holomorphic parabolic graphs $(a_\pm,V_\pm)(Y,B_0,E)$. For real $E$, the outgoing graph has $P_+=J$ and the incoming graph has $\theta_-=\alpha-\pi$, whereas at nonreal $E$ the graphs are obtained by analytic continuation via finite transport in $E$, so that their end conditions refer to the half-lines attached after transporting back to a real anomaly. Uniformly as $J\to\infty$,
\begin{equation}\label{eq:m1}
  V_\pm=-4\ii S''(Y)+o(1),\qquad
  a_+=-\frac{B_0}{2}-S'(Y)+o(1),\qquad
  a_-=-\frac{B_0}{4}+o(1).
\end{equation}
On slightly smaller fixed domains, every partial derivative of the error terms with respect to $(Y,B_0,E)$ of any fixed order remains $o(1)$. Each graph is locally compatible with the complex Newtonian flow, and for fixed $(\alpha,J)$ the pullback of $\lambda=\tfrac12(V\dd Y+U\dd Z)-H\dd\ell(E)$ to either graph is closed.
\end{proposition}

\begin{proof}
Work first in a small complex neighborhood of the real eccentric anomaly $E$, applying family~(II) of Proposition~\ref{prop:nonlinear} with the initial angular momentum written as $P(0)=J+p_0$ ($|p_0|\le C_0$). The polar relation $U=\ee^{\ii(\theta-\alpha)}(p_r+\ii j/r)/\sqrt{R}$ immediately gives $JU=\ii+o(1)$. Because two large terms nearly cancel in the direct polar expression for $V$, we determine $V$ instead from the Kepler energy limit of Lemma~\ref{lem:three}. The physical Kepler energy $H_0=UV/2-1/\sqrt{YZ}=\HH_K/R$ satisfies $J H_0=f(Y)/z_*+o(1)$ with $z_*=\sqrt{2Y}$, whence
\[
  V=-\frac{2\ii(1+f(Y))}{z_*}+o(1)=-4\ii S''(Y)+o(1).
\]
Substituting this into the angular momentum identity $ZU=2\ii(J+p_0)+YV$ shows that $a=O(1)$ and
\[
  p_0=a+\frac{B_0}{2}+2Y S''(Y)+o(1),\qquad 2Y S''(Y)=\frac{z_*(1+f(Y))}{2}.
\]
For the outgoing graph, Lemma~\ref{lem:three} gives $p_0=\kappa(Y)+o(1)$, and substituting $\kappa=z_*(1+f)/2-S'$ yields $a_++B_0/2+S'(Y)=o(1)$. For the incoming graph, observe that $\mathscr{E}=-\ii PU-Y/\sqrt{YZ}$ in complex coordinates. Since the angle correction tends to zero, on the chosen lift the incoming condition $\theta_-=\alpha-\pi$ is equivalent to $\mathscr{E}_-=1$, so Lemma~\ref{lem:three} gives $p_0+a-z_*/2=z_* f(Y)/2+o(1)$. Eliminating $a$ using the formula for $p_0$ yields $2p_0=B_0/2+z_*(1+f)+o(1)$ and therefore $a_-+B_0/4=o(1)$.

More precisely, the outgoing and incoming residuals, respectively, are
\[
 P_+-J=p_0-\kappa(Y)+o(1),\qquad
 J(\mathscr E_--1)=2p_0-B_0/2-z_*(1+f(Y))+o(1).
\]
These expansions hold uniformly on a complex $p_0$-disk enclosing both candidate roots with a fixed margin. Applying Cauchy's estimate on a slightly smaller disk shows that the $p_0$-derivatives of the residuals likewise converge to $1$ and $2$. Inverting the leading linear parts yields a unique nearby root $p_0$ for each graph, proving \eqref{eq:m1} together with the claimed derivative bounds on smaller domains. By Lemma~\ref{lem:closed_form}, the pullback of $\lambda$ is closed on both graphs.

Next, continue both graphs from the real axis along paths of bounded length in $E$ to a small open neighborhood of the closed strip $0\le\Im E\le\eta$. By Section~\ref{subsec:three_integrals}, we have $|Q_j|\le(1+e)\ee^{|\Im\alpha|}$ across the closed strip, while $|\widetilde{Q}_j|$ is bounded by a constant depending only on $e$. We take continuous roots away from the negative real axis on the lateral ends and right half-plane roots on the right end. In the outer region, \eqref{eq:YZ} yields $|\ddot Y|\le C J^{-3}$ and $|\ddot Z|\le C J^{-1}$, so along bounded-length paths in $E$ the variables $Y,B_0,a,V$ change by $O(J^{-1})$ and, on slightly smaller domains, their derivatives with respect to initial data also change by $O(J^{-1})$. Hence the projection onto the terminal values of $(Y,B_0)$ is the identity plus $O_{C^1}(J^{-1})$ and admits a unique local inverse.

To verify compatibility with the original graphs, fix a sufficiently large $J$ and shift the real initial time slightly. The shifted half-orbit retains its asymptotic condition at infinity, while changing the initial radius translates the Barker reference by a small slow-time increment whose effects on the reference radius and its derivative are controlled by $g$ and $g'$, varying continuously in the weighted space of Lemma~\ref{lem:inverse}. Lifting the initial angle continuously and using \eqref{eq:rad} for the angular momentum keeps the shifted half-orbit in the interior of the contraction neighborhood, so local uniqueness identifies it with the graph on the shifted section. We continue this compatibility holomorphically in the time increment, extend vertically from each real $E$, and compare neighboring base points along short horizontal segments. Because the first-order system in $E$ remains holomorphic even where $\ell'(E)=0$, path independence for analytic differential equations in small rectangles patches these local solutions into $2\pi$-periodic holomorphic graphs across the strip. Since the contraction of $\dif\lambda$ with the space-time Hamiltonian vector field vanishes, transport along the flow preserves closedness, so $\lambda$ remains closed on both continued graphs.
\end{proof}

\subsection{Periodic summation and uniform stationary phase}\label{subsec:sum}

Along the upper boundary of the complex strip we write the eccentric anomaly of the primaries as $\xi+\ii\eta$ and set
\[
  \ell_h(\xi)=\ell(\xi+\ii\eta)=\xi-\sin\xi+\ii(\eta-b\cos\xi),\qquad
  Q_j(\xi)=c_j\varphi(\xi),\qquad \xi=x+Jt,\qquad |t|\le T:=40.
\]
Fix the outer location $y_{\rm b}=20$. For an inner distance parameter $D>0$, set $y_i=L+D/J$ and consider $y\in[y_i,y_{\rm b}]$, $x\in[0,2\pi]$, and $|\alpha-\alpha_0|\le 1/J$. Put
\[
  Y(t)=y+J^{-1}\bigl[\ii(\ell_h(\xi)-x)+r(t)\bigr],\qquad
  t_j=\Im y_j(\alpha_0),\qquad d=J(y-L).
\]
Given a radius $M_0<\infty$, consider complex-valued functions $r,w\in C([-T,T],\C)$ whose supremum norms and Lipschitz constants are at most $M_0$. Since $\Re Q_j\le L+C/J$ for $|\alpha-\alpha_0|\le 1/J$, choosing $D>D_0(M_0,\mu,e)$ sufficiently large ensures the uniform real-part margin $\Re(Y-Q_j)\ge (D-C)/J>0$ throughout $[-T,T]$.

\begin{lemma}[Discrete and continuous averages of singular kernels]\label{lem:period}
Fix the radius $M_0$ of the function ball and then choose $D>D_0(M_0,\mu,e)$ sufficiently large. As $J\to\infty$ at fixed $D$, the estimates
\begin{align}
  \int_{-T}^T w(t)\ell_h'(\xi)\sum_{j=1}^2 m_j(Y-Q_j)^{-1/2}\dd t
  &=2\sqrt{2}\int_{-T}^T w(t)S''(y+\ii t)\dd t+o_J(1),\label{eq:half1}\\
  -\frac{1}{\sqrt{2}}\int_{-T}^T w(t)\ell_h'(\xi)\sum_{j=1}^2 m_j(Y-Q_j)^{-3/2}\dd t
  &=\begin{aligned}[t]
      &4\int_{-T}^T w(t)S'''(y+\ii t)\dd t\\
      &\quad+\sum_{j=1}^2 w(t_j)K_j+o_J(1)
    \end{aligned}\label{eq:half3}
\end{align}
hold uniformly for $r,w$ in this ball and for $y\in[y_i,y_{\rm b}]$, $x\in[0,2\pi]$, $\alpha_0\in\T$, and $|\alpha-\alpha_0|\le1/J$, where the periodic focal sums are
\begin{equation}\label{eq:Kj}
  K_j=-4A_j\sum_{n\ge 1}\exp\Bigl(n\bigl[J(y_j-y)+\ii(x-\ell_*)-r(t_j)\bigr]\Bigr).
\end{equation}
The estimate \eqref{eq:half1} also remains valid on every subinterval of $[-T,T]$ with an error uniform in both endpoints, and on any subinterval of length $h$ the integral of the termwise moduli on the left-hand side of \eqref{eq:half1} is $O(\sqrt{h}+J^{-1/2})$, while the corresponding integral for \eqref{eq:half3} over $[-T,T]$ is $O(\sqrt{J})$.
\end{lemma}

\begin{proof}
\textbf{Step 1. Lattice layering and the exponent $-1/2$.}\quad Here $s\in[0,2\pi)$ is a local integration variable for the real part $\xi$ of the eccentric anomaly modulo $2\pi$. Introduce the lattice $t_k=(s+2\pi k-x)/J$ so that, up to endpoint sets of measure zero, each integral takes the form $\int_0^{2\pi}J^{-1}\sum_{|t_k|\le T}(\cdots)\dd s$. For fixed $s$ and $j$, put $t_*=\Im Q_j(s;\alpha_0)$ at the real center $\alpha_0$. By the real-part margin $\Re(Y-Q_j)\ge(D-C)/J$ and the $O(J^{-1})$ imaginary discrepancy, treating $|t-t_*|\le C_1/J$ and its complement separately yields the common lower bound $c(J^{-1}+|t-t_*|)$ for $|y+\ii t-Q_j(s)|$, and the same bound with $t=t_k$ for $|Y(t_k)-Q_j(s)|$.

Grouping lattice points into layers by their distance from $t_*$ in units of $2\pi/J$, each layer contains a bounded number of points. On any interval of length $h$, the sum of moduli for the exponent $-1/2$ is bounded by $C J^{-1/2}\sum_{m\le 2+Jh}(1+m)^{-1/2}=O(\sqrt{h}+J^{-1/2})$, and over $[-T,T]$ the corresponding sum for $-3/2$ is bounded by $C J^{1/2}\sum_{m\ge 0}(1+m)^{-3/2}=O(\sqrt{J})$. The continuous integrals obey the same bounds. For the power $-1/2$, removing $|t-t_*|<h$ leaves uniformly Lipschitz integrands on the remaining intervals, where the Riemann sum discrepancy and the $O(J^{-1})$ denominator shift contribute $O_h(J^{-1})$ even for variable endpoints. Letting $J\to\infty$ and then $h\downarrow 0$, and observing that the odd part of $\ell_h'(s)$ integrates to zero while its even part equals $\varphi(s)$, we differentiate \eqref{eq:Sdef} twice to obtain \eqref{eq:half1}.

\paragraph{Step 2. Freezing and Poisson summation for the exponent $-3/2$.}
For the power $-3/2$, freeze both $w(t_k)$ and $r(t_k)$ at $t_*$ in the discrete sum and freeze $w(t)$ at $t_*$ in the continuous average. Setting $a_t:=J^{-1}+|t-t_*|$, the uniform Lipschitz bounds on $w$ and $r$ together with linear interpolation along a segment preserving the positive real-part margin bound the modulus of the freezing error on the near region by
\[
  C\left(\frac{|t-t_*|}{a_t^{3/2}}+\frac{|t-t_*|/J}{a_t^{5/2}}\right)\le C' a_t^{-1/2}.
\]
Because the singularity is thus reduced to the integrable power $-1/2$ while uniform Riemann summation controls the far region, the discrete and continuous remainders differ by $o_J(1)$. To compare the frozen expressions, extend both the lattice sum and the continuous integral to all of $\R$. For $|t|>T=40$, the distance to both foci is bounded below and the derivative of the $-3/2$ kernel is $O(|t|^{-5/2})$, so the discrete and continuous tails differ by $O(J^{-1})$. The continuous integral over $\R$ vanishes because its primitive tends to zero at both ends.

To evaluate the full lattice sum, set $a=\Re A>0$, and observe that the integrable function $\mathbf{1}_{\sigma>0}\sigma^{1/2}\ee^{-a\sigma}/\Gamma(3/2)$ has Fourier transform $(a+\ii v)^{-3/2}\in L^1(\R)$. Periodizing the latter with period $2\pi$ and applying Fourier inversion~\cite{Stein} yields a vanishing constant term and
\[
  \sum_{k\in\Z}(A+2\pi\ii k)^{-3/2}=\frac{1}{\Gamma(3/2)}\sum_{n\ge 1}\sqrt{n}\,\ee^{-nA}\qquad (\Re A>0).
\]
Substituting $A=J(y-Q_j(s))+\ii(\ell_h(s)-x)+r(t_*)$ and noting the lattice scaling $J^{3/2}/J=\sqrt{J}$, we obtain for each $n\ge 1$, apart from the prefactor $-m_j/\sqrt{2}$, the integral
\begin{equation}\label{eq:station}
  \frac{\sqrt{nJ}}{\Gamma(3/2)}\int_0^{2\pi}\ell_h'(s)w(t_*)\exp\Bigl(n\bigl[J(Q_j(s)-y)+\ii(x-\ell_h(s))-r(t_*)\bigr]\Bigr)\dd s.
\end{equation}

\paragraph{Step 3. Uniform stationary phase near imaginary directions.}
For classical stationary-phase and endpoint asymptotics, see~\cite{Wong}. Here the real part of the phase may change sign with $J$, so we establish asymptotics for \eqref{eq:station} uniformly across all directions, including nearly imaginary ones. Factor out the maximal real exponential
\[
  \exp\Bigl(nJ\bigl(\max(0,\Re y_j)-y\bigr)\Bigr)\le\ee^{-n(d-C)}.
\]
The remaining real exponential takes values in $(0,1]$ and is monotone on $[0,\pi]$ and on $[\pi,2\pi]$, so its total variation is at most $2$. By the Lipschitz bound on $t_*$ and the chain rule, the sum of the supremum norm and total variation of the remaining amplitude is at most $C(1+n)\ee^{Cn}$. If $|\Im c_j|\ge\mu e/4$, remove neighborhoods of radius $\rho_{\mathrm{sp}}=M_2/\sqrt{nJ}$ around the stationary points $0,\pi,2\pi$ and integrate by parts against the oscillatory phase $nJ\Im c_j\,\varphi(s)$ on each remaining interval of monotonicity. Both the supremum and the total variation of $1/|\sin s|$ are $O(1/\rho_{\mathrm{sp}})$, so after multiplying by $\sqrt{nJ}$ the contribution from outside these neighborhoods has modulus at most $C(1+n)\ee^{Cn}/M_2$. Setting $M_2=1$ and bounding the removed neighborhoods by their lengths yields a uniform estimate. If instead $|\Im c_j|<\mu e/4$, then $|\Re c_j|\ge\mu e/4$ and the real Gaussian decay $\exp(-c nJ\,\mathrm{dist}^2)$ applies near the maximizing endpoint. In either case we obtain the summable majorant $C(1+n)\ee^{-n(d-C)}$ for all $n\ge 1$ once $D$ is sufficiently large, allowing us to truncate the series before passing to the limit term by term.

Fix $n\ge 1$ and consider any sequence of parameters and functions in the prescribed ball; it suffices to establish the limit along a subsequence. If $J\Re c_j\to-\infty$, then the other focal coefficient $c_k$ is a fixed negative real multiple of $c_j$, so $J(y-\max(0,\Re y_j))\to+\infty$, and both \eqref{eq:station} and the asserted leading term vanish in the limit. Otherwise we may pass to a subsequence along which $J\Re c_j$ is bounded below and $c_j\to c\ne 0$ with $\Re c\ge 0$. Near $s=0\bmod 2\pi$ we have $\ell_h'(0)=0$, so any fixed rescaled window contributes $o_J(1)$. Near $s=\pi$, factor out the endpoint exponential and set $v=\sqrt{nJ}(s-\pi)$ so that $nJ(Q_j-y_j)=-\tfrac12 c_j v^2+O_{M_2}((nJ)^{-1})$. Replacing the amplitude on $|v|\le M_2$ by its value at $s=\pi$ introduces an error of $O_{M_2,n}(J^{-1/2})$, while the exterior contribution (before extracting the endpoint exponential) is controlled uniformly by the $O_n(1/M_2)$ bound or the Gaussian tail above. Letting $J\to\infty$ first and then $M_2\to\infty$ produces the Gaussian or Fresnel integral $\int_\R\ee^{-cv^2/2}\dd v=\sqrt{2\pi/c}$ (in the purely imaginary limit, introducing a small positive real damping parameter yields tails controlled uniformly by the integration-by-parts bound). Since $\ell_h'(\pi)=2$ and $\Gamma(3/2)=\sqrt{\pi}/2$, restoring the prefactor $-m_j/\sqrt{2}$ gives
\[
  -\frac{m_j}{\sqrt{2}}\cdot\frac{2\sqrt{2\pi}}{\Gamma(3/2)\sqrt{c_j}}=-\frac{4m_j}{\sqrt{c_j}}=-4A_j.
\]
Because this subsequence argument uses only the uniform bounds and common modulus of continuity on the ball, \eqref{eq:half3} holds uniformly across the ball. The factor $4S'''$ in the continuous integral comes directly from $4(\sqrt{2}/3)(3/2)(1/2)(-1/2)=-1/\sqrt{2}$.
\end{proof}

\section{Matching the two graphs and changing sections}\label{sec:bvp_match}

The first harmonic is accessible near the foci, whereas transport from the real section is controlled at the outer boundary, so we must determine boundary data at both ends of the same problem. At $y=y_i$, Lemma~\ref{lem:period} determines the leading velocity difference on the two graphs of Proposition~\ref{prop:slopes}. At $y=20$, we match this description to the radial momentum section so that the comparison error remains small after transport across the strip.

\subsection{A nonlinear boundary value problem for the velocity difference}\label{subsec:bvp}

Choose a fixed smooth cutoff function $\gamma(y)$ vanishing for $y\le 18$ and equal to $\gamma_b:=-20\sqrt{40}\,f(20)$ on a neighborhood of $y=20$, depending holomorphically on $\alpha$. At the center $t=0$ (where $\xi=x$), we require both half-orbits to share the configuration
\[
  Y(0)=y+J^{-1}\bigl[\gamma(y)+\ii(\ell_h(x)-x)\bigr]
\]
together with $Z$ and $U$, while allowing their velocities $V_\pm$ to differ. Along the complex time segment $t\in[-T,T]$, define
\[
  \tau(t)=\frac{\ell_h(x+Jt)-\ell_h(x)}{J},\qquad
  r(t)=\gamma(y)+\ii\int_0^t a(v)\dd\tau(v),\qquad
  \mathcal{G}=\frac{J^3\ddot Y}{\ii},\qquad
  \mathcal{F}=J\ddot Z,
\]
where $\tau'(t)=\ell_h'(x+Jt)$, $\tau(t)=t+O(J^{-1})$, and $\mathcal{G},\mathcal{F}$ are evaluated via \eqref{eq:YZ} at $Y(t)=y+J^{-1}[\ii(\ell_h(x+Jt)-x)+r(t)]$ and $Z(t)=2J^2+J B(t)$. Denote the endpoints by $t_\sigma=\sigma T$ ($\sigma=\pm 1$), and write $a_\sigma^b,V_\sigma^b$ for the exact parabolic graph values of Proposition~\ref{prop:slopes} evaluated at $(Y(t_\sigma),B(t_\sigma),x+Jt_\sigma+\ii\eta)$. For $t,v$ on the same side of the origin ($\sigma t\ge 0$, $\sigma v\ge 0$), let $m(t,v)$ denote the one closer to zero. The central boundary value problem is then
\begin{equation}\label{eq:bvp}
  \begin{split}
    a(t)-a_c&=\int_0^t \mathcal{G}\dd\tau,\\
    B(t)-B_c&=\tau(t)V_\sigma^b-\int_0^{t_\sigma}\tau\bigl(m(t,v)\bigr)\mathcal{F}(v)\dd\tau(v)
      \qquad (\sigma t\ge 0),\\
    a(t_\sigma)&=a_\sigma^b,\qquad a_c=a(0),\qquad B_c=B(0).
  \end{split}
\end{equation}
Indeed, integrating $\dif V=\mathcal{F}\dd\tau$ back from $t_\sigma$ gives $V(t)=V_\sigma^b-\int_t^{t_\sigma}\mathcal{F}\dd\tau$, and integrating $\dif B=V\dd\tau$ and exchanging the order of integration over the triangle yields the second equation (with both orientation reversals on the negative half-line absorbed into the oriented integrals). Conversely, differentiating \eqref{eq:bvp} recovers \eqref{eq:YZ} and all boundary conditions.

\begin{proposition}[Local uniqueness and the first harmonic at the inner boundary]\label{prop:bsol}
Choose $D$ sufficiently large and then $J$ sufficiently large. For all $y\in[y_i,y_{\rm b}]$, $x\in[0,2\pi]$, and $|\alpha-\alpha_0|\le 1/J$, the boundary value system \eqref{eq:bvp} admits a locally unique solution $(a,B)\in C([-T,T],\C)^2$ near $\bigl(S'(y+\ii t),-4S'(y+\ii t)\bigr)$, and both components differ from this approximation uniformly on $[-T,T]$ by $O(\ee^{-d})+o_J(1)$, where $d=J(y-L)$. Define the weighted central velocity difference by
\begin{equation}\label{eq:Wdef}
  \W(y,x)=\frac{J}{2}(V_--V_+)\bigl(U\ell_h'(x)-Y_x\bigr).
\end{equation}
Then $\norm{\W(y,\cdot)}_\infty\le C\ee^{-d}+o_J(1)$, and at the inner boundary $y=y_i=L+D/J$ its first Fourier coefficient in $x$ satisfies
\begin{equation}\label{eq:inner}
  \W_1(y_i)=-2\ii\ee^{-\ii\ell_*}\sum_{j=1}^2 A_j\exp\bigl[J(y_j-y_i)+S(y_i)-S_j\bigr]
  +O(\ee^{-2D})+o_J(1),
\end{equation}
where the implied constant in $O(\ee^{-2D})$ is independent of $D$.
\end{proposition}

\begin{proof}
\textbf{Step 1. Asymptotic evaluation of the integral increments.}\quad Work in the Banach space $C([-T,T],\C)^2$ equipped with the supremum norm. By \eqref{eq:Sdef}, $S'(y+\ii t)$ is uniformly bounded. Fix a closed complex ball enclosing the candidate $\bigl(S'(y+\ii t),-4S'(y+\ii t)\bigr)$ with a margin of four units, and then choose $D$ sufficiently large in terms of that ball radius. Throughout the ball, $r(t)$ has the common Lipschitz bound $\sup|a|\sup|\ell_h'|$, so the real-part margin of Lemma~\ref{lem:period} holds and the endpoints lie inside the domain of Proposition~\ref{prop:slopes}.

Replacing the large component $Z-\widetilde{Q}_j$ by $2J^2$ in \eqref{eq:YZ} introduces only a relative error $O(J^{-1})$. In the two force kernels the unknown $B$ enters only through this relative error, so no derivative bound on $B$ is needed here. By the absolute integral bounds of Lemma~\ref{lem:period}, this replacement changes the integrals of $\mathcal{G}$ and $\mathcal{F}$ by $O(J^{-1})$ and $O(J^{-1/2})$, respectively. Hence \eqref{eq:half1} evaluates the first increment as
\[
  \int_0^t \mathcal{G}\dd\tau=\int_0^t\ii S''(y+\ii v)\dd v+o_J(1)=S'(y+\ii t)-S'(y)+o_J(1).
\]
In the second increment, replacing $\tau(m(t,v))$ by $m(t,v)$ likewise introduces an error of $O(J^{-1/2})$. Extending $m(t,v)$ by zero to the opposite side of the origin, including the minus sign in \eqref{eq:bvp}, and integrating over $[-T,T]$ in increasing order produces the weight $-m(t,v)$ for $t\ge0$ and $+m(t,v)$ for $t<0$, which in either case is continuous with Lipschitz constant at most $1$, as required in \eqref{eq:half3}. Substituting $V_\sigma^b=-4\ii S''(y+\ii t_\sigma)+o_J(1)$ and noting that the first two $t$-derivatives of $-4S'(y+\ii t)$ are $-4\ii S''(y+\ii t)$ and $4S'''(y+\ii t)$, we integrate by parts to express the second increment as
\[
  -4\bigl(S'(y+\ii t)-S'(y)\bigr)+O(\ee^{-d})+o_J(1).
\]
Meanwhile, \eqref{eq:m1} reduces the endpoint conditions to $a(T)+B(T)/2+S'(y+\ii T)=o_J(1)$ and $a(-T)+B(-T)/4=o_J(1)$.

\paragraph{Step 2. Invertibility of the affine model and contraction.}
View the difference between the left- and right-hand sides of \eqref{eq:bvp} as a map from $C([-T,T],\C)^2$ into the direct sum of two copies of the space of continuous functions vanishing at $t=0$ and $\C^2$. Omitting the $O(\ee^{-d})+o_J(1)$ terms yields an affine map $\mathcal{L}_0$ vanishing precisely at $\bigl(S'(y+\ii t),-4S'(y+\ii t)\bigr)$. Given an image vector, one first determines the increments $(a-a_c,B-B_c)$ directly and then solves the $2\times 2$ linear system for $(a_c,B_c)$, whose coefficient matrix $\bigl(\begin{smallmatrix}1 & 1/2\\ 1 & 1/4\end{smallmatrix}\bigr)$ has determinant $-1/4$. Thus the linear part $M_{\mathrm{lin}}$ of $\mathcal{L}_0$ has a bounded inverse uniform in $J$ and $D$.

The exact residual differs from $\mathcal{L}_0$ by a map $\mathcal{R}_{\mathrm{err}}$ that is holomorphic on the closed ball, since all integrals, elementary functions, and boundary graphs are evaluated with fixed margins. Applying Cauchy's estimate on the inner ball along every complex unit direction yields $\norm{D\mathcal{R}_{\mathrm{err}}}\le C\ee^{-d}+o_J(1)$. Taking $D$ and then $J$ sufficiently large makes both $\norm{\mathcal{R}_{\mathrm{err}}}$ and $\norm{D\mathcal{R}_{\mathrm{err}}}$ smaller than $1/(2\norm{M_{\mathrm{lin}}^{-1}})$, so subtracting $M_{\mathrm{lin}}^{-1}\mathcal{R}_{\mathrm{err}}$ from the candidate defines a strict contraction on the unit ball around the candidate. This proves existence, local uniqueness, and the stated error bound. Every solution of the differential equations in this neighborhood sharing the same boundary graphs must coincide with it. For fixed $J$, the solution is holomorphic on small complex parameter neighborhoods (and smooth in $y$ by the real implicit function theorem where $\gamma$ is only smooth), and uniqueness forces $2\pi$-periodicity in real $x$.

\paragraph{Step 3. Inner-boundary first harmonic.}
Finally, consider \eqref{eq:Wdef}. Applying \eqref{eq:half3} to the leading integral in $V_--V_+=V_-^b-V_+^b+\int_{-T}^T\mathcal{F}\dd\tau$ as in Step~1 cancels the endpoint jump $[-4\ii S''(y+\ii t)]_{-T}^T$ against the continuous average and leaves $V_--V_+=\sum_{j=1}^2 K_j+o_J(1)$. Since $U\ell_h'(x)-Y_x=(\ii/J)(1+\ell_h'(x)a_c/J)$, it follows that $\norm{\W}_\infty\le C\ee^{-d}+o_J(1)$. At the inner boundary $y=y_i$ we have $\gamma(y_i)=0$. Because the principal square root in the right half-plane satisfies $|\sqrt{z_1}-\sqrt{z_2}|\le C\sqrt{|z_1-z_2|}$, it follows from \eqref{eq:Sdef} that $S'$ is uniformly Hölder continuous of exponent $1/2$. Partitioning the integration interval into $\max(1,\lceil |t|\sqrt J\rceil)$ equal subintervals, approximating $S'$ by its left-endpoint value on each subinterval, and using $\tau(t)-t=O(J^{-1})$ gives
\[
  r(t)=\ii\int_0^t S'(y_i+\ii v)\dd\tau(v)+O(\ee^{-D})+o_J(1)
  =S(y_i+\ii t)-S(y_i)+O(\ee^{-D})+o_J(1).
\]
Given any sequence of parameters, extract a common subsequence for both foci. Since $J(L-\Re y_j)$ is uniformly bounded below, for each focus this quantity either diverges to $+\infty$ (in which case the corresponding term vanishes in the limit) or stays bounded, in which case boundary continuity in \eqref{eq:Sdef} yields $S(y_i+\ii t_j)=S_j+o_J(1)$ (and whenever both foci remain comparable, the direction approaches the imaginary axis so the principal branches at both endpoints agree). Substituting $r(t_j)$ into \eqref{eq:Kj}, all harmonics $n\ge 2$ sum to $O(\ee^{-2D})$, while in the $n=1$ term the $O(\ee^{-D})+o_J(1)$ relative error from replacing $r(t_j)$ multiplies a term of size $O(\ee^{-D})$ and contributes at most $O(\ee^{-2D})+o_J(1)$. Projecting onto the first Fourier harmonic in $x$, with the coefficient $\tfrac{\ii}{2}\cdot(-4A_j)=-2\ii A_j$, yields \eqref{eq:inner}. Because every sequence admits a further subsequence along which this limit holds, the error is uniform.
\end{proof}

\subsection{Changing sections at the outer boundary}\label{subsec:matching}

Flow-box and transport coordinates are widely used to obtain upper bounds on exponentially small splitting under fast forcing~\cite{DGJS,DGS}. Because we must also determine the leading coefficient of the first harmonic, our comparison of sections at the outer boundary keeps errors proportional to the size of that harmonic strictly separate from absolute errors coming from higher harmonics.

Recall the outer location $y_{\rm b}=20$, the corresponding slow-time height $v_b=v(20)$, the displaced configuration $Y_b=20+\gamma_b/J$, and the pulled-back first harmonic $C_b=J^2 H_1(v_b)$. We now match the energy difference on the radial momentum section of Section~\ref{sec:outer} to the central configuration solution of Section~\ref{subsec:bvp} at $y=20$. The absolute error from the other harmonics must remain far smaller than the reciprocal of the amplification factor $\ee^{20J}$ across the strip.

The two boundary calculations are formulated on different sections: on the radial section we fix the radial momentum and compare two radii, whereas on the configuration section we fix $Y$ and choose the common $Z$ so that the two values of $U$ coincide. Because the energy difference on the radial momentum section is exponentially small at the outer boundary, a first-order error in changing sections could alter the leading coefficient. Comparing the action primitives before differentiating with respect to the phase ensures that both short displacements contribute only quadratic remainders.

\begin{proposition}[Change of section with exponentially small error]\label{prop:match}
Uniformly for real $x\in\T$, real centers $\alpha_0\in\T$, and complex directions $|\alpha-\alpha_0|\le 1/J$, as $J\to\infty$,
\begin{align}
  C_b&=J^2 H_1(0)\exp\bigl[\tfrac13 J^3-20J-\gamma_b+S(20)+o(1)\bigr],\label{eq:Cb}\\
  \W(20,x)&=C_b\ee^{\ii x}+o(1)|C_b|+O(\ee^{-30J}),\label{eq:M7}
\end{align}
where $o(1)|C_b|$ denotes a remainder bounded in modulus by $o(1)|C_b|$, and the case $C_b=0$ is allowed.
\end{proposition}

\begin{proof}
Combining \eqref{eq:diag} from Proposition~\ref{prop:diag} with \eqref{eq:drift} from Proposition~\ref{prop:outer_drift} immediately gives \eqref{eq:Cb}. By \eqref{eq:high}, the positive harmonics of the pulled-back density at height $v_b$ satisfy
\[
  |C_b|\le C\ee^{-18J},\qquad
  J^2\sum_{n\ge 2}|H_n(v_b)|\le C\sum_{n\ge 2}\exp\bigl[n(-18J+C)\bigr]=O(\ee^{-35J}),
\]
and the sum of the negative harmonics is even smaller. On a fixed narrow complex strip about real fast phases, only the constant $C$ changes. Inverting the phase change of Proposition~\ref{prop:diag}, which satisfies $\beta=O_{C^1}(J^{-1})$, to return to the original physical phase $s$, and writing $h^p(s)=(H_--H_+)/J$ for the normalized energy difference on the radial momentum section at $v=v_b$, we obtain throughout this strip
\begin{equation}\label{eq:hp}
  J^2 h^p(s)=C_b\ee^{\ii s}+O\bigl(J^{-1}|C_b|\bigr)+O(\ee^{-35J}),
\end{equation}
where the relative error $O(J^{-1}|C_b|)$ comes from inverting the phase change.

\paragraph{Step 1. Identification of the two half-orbits at the outer boundary.}
At height $v_b$, equation \eqref{eq:Yb} gives $Y_\pm=Y_b+o(J^{-1})$ and $B_\pm=-4S'(20)+o(1)$. Both halves have the same initial angular momentum, with $P(0)-J=\kappa(20)+o(1)$ by Lemma~\ref{lem:three}. Fix the bound $C_0$ of family~\textup{(II)} large enough to include this range of $p_0=P(0)-J$ and the two roots defining the configuration graphs. For each true half-orbit on the radial momentum section, retain its initial physical angular momentum $P(0)$ at its initial configuration and replace the reference parabola by the Barker orbit passing through that initial radius. Because $r_\pm-r_0=O(J^{-2})$ and $|g(0)|\asymp J$, the required slow-time shift is $\Delta w=O(J^{-3})$, with local invertibility ensured by the quadratic remainder $O(J^3|\Delta w|^2)$. Along the entire half-line, the change in the reference radius has modulus at most $C J^{-3}/q_0\le C q_0/J$ and the change in the reference angle has modulus at most $C J^{-3}/q_0^2\le C/J$, with corresponding bounds for the derivatives, while boundedness at infinity excludes the growing homogeneous solution. Choosing the fixed radius constant of the family~(II) contraction ball sufficiently large in advance places both half-orbits inside its uniqueness ball as solutions of its integral equations. Since they preserve their asymptotic conditions at infinity, they lie on the outgoing and incoming graphs of Proposition~\ref{prop:slopes}, respectively.

Conversely, for $Y$ near $20$, imposing equal velocity $U$ on the two graphs of Proposition~\ref{prop:slopes} amounts to solving $a_+-a_-=0$. By \eqref{eq:m1}, the derivative with respect to $B$ is $-1/4+o(1)$, so there is a unique nearby solution $B=-4S'(Y)+o(1)$. At the lifted central eccentric anomaly $E=x+\ii\eta$ with $Y(0)=Y_b+\ii(\ell_h(x)-x)/J$, integrate along the two graphs from this common point to $t=\pm T$. By Proposition~\ref{prop:slopes}, $\dif Y/\dif t=JU\ell_h'$ and $\dif B/\dif t=V\ell_h'$ along each graph. As long as the solution remains in the graph domain, $Y(t)=20+\ii t+O(J^{-1})$. Since the segment $20+\ii t$ ($|t|\le T$) stays at a uniform positive distance from the branch cuts of $S$, we have $S''(Y(t))=S''(20+\ii t)+O(J^{-1})$ and therefore $V(t)=-4\ii S''(20+\ii t)+\eta_V(t)$ with $\sup_{|t|\le T}|\eta_V(t)|=o(1)$. Because the leading term of $V$ is independent of $B$, we first choose a uniform bound $M_B$ for $|B(0)|$ from the expansion above and fix the radius of the $B$-ball larger than $M_B+T\sup|\ell_h'|(1+4\sup|S''|)+2$. For all sufficiently large $J$, integrating the bound on $\dif B/\dif t$ up to a putative first exit yields a strict interior bound there, so the solution stays inside the ball on both half-intervals.

Now integrate $\dif B/\dif t=V\ell_h'$. The smooth leading term $t\mapsto S''(20+\ii t)$ has bounded derivative $\ii S'''(20+\ii t)$ on $[-T,T]$, so applying integration by parts with $\tau(t)-t=O(J^{-1})$ and $\tau'=\ell_h'$ to this term alone yields
\[
\begin{aligned}
  \int_0^t\bigl(-4\ii S''(20+\ii v)\bigr)\tau'(v)\dd v
  &=\int_0^t\bigl(-4\ii S''(20+\ii v)\bigr)\dd v+O(J^{-1})\\
  &=-4\bigl(S'(20+\ii t)-S'(20)\bigr)+O(J^{-1}).
\end{aligned}
\]
For the remainder $\eta_V$, we avoid differentiating the error; using $\int_{-T}^T|\ell_h'(x+Jv)|\dd v=O(1)$ directly gives
\[
  \abs{\int_0^t\eta_V(v)\ell_h'(x+Jv)\dd v}
  \le\sup_{|v|\le T}|\eta_V(v)|\int_{-T}^T|\ell_h'(x+Jv)|\dd v=o(1).
\]
Adding $B(0)=-4S'(20)+o(1)$ gives $B(t)=-4S'(20+\ii t)+o(1)$ and hence $a(t)=S'(20+\ii t)+o(1)$. By flow compatibility in Proposition~\ref{prop:slopes}, this pair solves the complex Newton equations on each half, so local uniqueness in Proposition~\ref{prop:bsol} identifies it with the solution of \eqref{eq:bvp} at $y=20$.

\paragraph{Step 2. Two first-order cancellations in the action difference.}
On a fixed narrow complex strip about real phases $s$, choose local primitives $F_\pm$ on the two graphs of Proposition~\ref{prop:slopes} satisfying $\dif F_\pm=\lambda_\pm$. On the locus where the graphs share $Y,Z,U$, define
\[
  D_*=\frac{V_+-V_-}{2J},\qquad h^Y=-U D_*,\qquad
  \dif\left(\frac{F_+-F_-}{J}\right)=D_*\dd Y+h^Y\dd s.
\]
Because $U_+=U_-$ implies $\pa_Z(F_+-F_-)=0$, no term involving $Z_Y$ appears. Denote the initial configurations on the radial section by $q_\pm^p=(Y_\pm,Z_\pm)$, write $Y_p(s):=Y_-(s)$ for the moving section, and let $q_*$ be the configuration at $(Y_p,s)$ where the two graphs have equal $U$.

Put $\eps_b:=|C_b|+\ee^{-35J}$. From $\Delta r=RJ h^p/\bar B_{\mathrm{K}}$, $|\bar B_{\mathrm{K}}|\asymp J^3$, and \eqref{eq:hp} we obtain $|\Delta r|\le C J^{-2}\eps_b$. Since $|\ee^{\pm\ii(\theta-\alpha)}|\le C J$ and $|1/r|\le C J$ in this region, and the two states share angle, angular momentum, and radial velocity, converting from polar coordinates bounds both $|q_+^p-q_-^p|$ and the modulus of the velocity difference by $C J^2\eps_b$.

Because the derivatives of $a$ and $V$ with respect to $(Y,B)$ are bounded on both graphs, at $q_-^p$ we have $|a_+-a_-|\le C J^4\eps_b$, and inverting $a_+-a_-=0$ using the limiting slope $-1/4$ gives $|q_*-q_-^p|\le C J^5\eps_b$.

At fixed $s$ the two first-order terms can be evaluated separately.
\begin{enumerate}
\item Along the common polar ray from $q_-^p$ to $q_+^p$, let $p_{\mathrm{ph}}=g(0)/\sqrt{R}$ denote the shared physical radial momentum and $\rho_\pm=R r_\pm$ the physical radii. Because the radial derivative of $F_+$ along this ray at $q_+^p$ equals $p_{\mathrm{ph}}$, subtracting the linear term leaves a purely quadratic remainder.
\item Along the segment of constant $Y=Y_p$ from $q_*$ to $q_-^p$, the $Z$-derivative of $F_+-F_-$ at $q_*$ is $(U_+-U_-)/2=0$, so the first-order term again vanishes.
\end{enumerate}
Since the first derivatives of $U$ and $V$ provide polynomial bounds on the configuration Hessians of $F_\pm$, combining these with the distance bounds above yields the coarse estimates
\begin{align*}
  F_+(q_+^p)-F_+(q_-^p)&=p_{\mathrm{ph}}(\rho_+-\rho_-)+O\bigl(J^{16}\eps_b^2\bigr),\\
  (F_+-F_-)(q_-^p)-(F_+-F_-)(q_*)& =O\bigl(J^{16}\eps_b^2\bigr).
\end{align*}
Each remainder is a path integral of second differentials along a short segment and is therefore independent of additive constants in $F_\pm$. Differentiating in $s$ on a slightly narrower fixed strip preserves the order $O(J^{16}\eps_b^2)$. To compare the derivatives, use the same local choices of additive constants and set
\[
 \begin{aligned}
 D_p(s)&=J^{-1}\big[F_+(q_+^p)-F_-(q_-^p)
                 -p_{\mathrm{ph}}(\rho_+-\rho_-)\big],\\
 D_Y(s)&=J^{-1}(F_+-F_-)(q_*).
 \end{aligned}
\]
Here the phase argument $s$ is implicit in each primitive. In $D_p'$ the radial terms cancel against the derivative of the subtracted term because $p_{\mathrm{ph}}$ is fixed, while the two angular terms cancel because the angle and angular momentum are shared. In $D_Y'$, the point of comparison moves along the curve $Y=Y_p(s)$, so pulling back the one-form on the common configuration locus to that curve gives
\[
 D_p'(s)=h^p(s),\qquad D_Y'(s)=h^Y(Y_p(s),s)+D_*Y_p'(s).
\]
The preceding Taylor estimates bound the difference of these derivatives. Using $D_*=-h^Y/U$ gives
\begin{equation}\label{eq:leg}
  h^Y\bigl(Y_p(s),s\bigr)\left(1-\frac{Y_p'(s)}{U}\right)=h^p(s)+O\bigl(J^{16}\eps_b^2\bigr).
\end{equation}
Because $|C_b|\le C\ee^{-18J}$, multiplying by $J^2$ produces a remainder bounded by $J^{18}\eps_b^2\le C J^{18}\ee^{-36J}=O(\ee^{-35J})$, which remains valid even if $C_b=0$.

\paragraph{Step 3. Transport to the fixed section and continuation in the fast angle.}
Differentiating \eqref{eq:Yb} on a narrower phase strip gives $Y_p-Y_b=o(J^{-1})$ and $Y_p'=o(J^{-1})$. Closedness of $D_*\dd Y+h^Y\dd s$ is equivalent to the homogeneous transport equation $\pa_Y h^Y=-\pa_s(h^Y/U)$. On a complex disk $|Y-Y_b|\le c/J$ with $c>0$ fixed and small, the formula $U=(\ii/J)(1+a/J)$ and the derivative bounds of Proposition~\ref{prop:slopes} give $1/U=O(J)$ and $\pa_s(1/U)=O(1)$.

Following the characteristic $\dif s/\dif Y=1/U$ from $(Y,s)$ back to the moving section, the intersection equation $Y'=Y_p(s(Y'))$ has $Y'$-derivative $Y_p'/U=o(1)$ and thus contracts on the small disk. The resulting characteristic has length $O(c/J)+o(J^{-1})$ in the $Y$-plane and changes the phase by $O(c)+o(1)$, staying inside the fixed strip.

Along the characteristic, $\dif h^Y/\dif Y=-h^Y\pa_s(1/U)$, so $J^2 h^Y=O(\eps_b)$ throughout the disk, and Cauchy's estimate on a slightly smaller disk gives $J^2\pa_Y h^Y=O(J\eps_b)$. At $Y=Y_b$ the phase shift along the characteristic is $o(1)$. Substituting \eqref{eq:leg} and \eqref{eq:hp} yields
\[
  J^2 h^Y(Y_b,s)=C_b\ee^{\ii s}+o(1)|C_b|+O(\ee^{-35J}).
\]

Finally, for real $x\in\T$, start at the real eccentric anomaly $E$ satisfying $\ell(E)=x$ and continue along a bounded path to $x+\ii\eta$. Closedness gives the homogeneous equation $\dif D_*/\dif E=-U_Y\ell'(E)D_*$ along the characteristics $\dif Y/\dif E=U\ell'(E)$, where $U=\ii/J+O(J^{-2})$ and $U_Y=O(J^{-2})$ on the graph. Because the terminal configuration $Y_b+\ii(\ell_h(x)-x)/J$ cancels the leading translation, integrating backward to the real axis reaches $Y_b+O(J^{-2})$ with transport multiplier $1+O(J^{-2})$. Since $\W=-J^2 D_*(U\ell_h'-Y_x)$ and the parenthetical factor is $\ii/J+O(J^{-2})$, the shift in $Y$ and the change in the prefactor together contribute $O(J^{-1}\eps_b)$. As $\eps_b=|C_b|+\ee^{-35J}$, the resulting error is $o(1)|C_b|+O(\ee^{-35J})$. Weakening only the absolute error bound to $O(\ee^{-30J})$ gives \eqref{eq:M7}.
\end{proof}

\section{The first harmonic and the selection of two phases}\label{sec:propagate}

The two boundary estimates now determine the physical first harmonic in Theorem~\ref{thm:first}, where cancellation between the two leading terms is still permitted. For the scattering construction, however, we require a nonvanishing lower bound over all directions, and Proposition~\ref{prop:cut} supplies a common momentum interval on which every real direction admits two simple phase zeros.

\subsection{Recovery of the physical first harmonic}\label{subsec:proof_first}

The proof below couples the inner estimate \eqref{eq:inner} at $y=y_i$ to the outer matching bound \eqref{eq:M7} at $y=20$ via $L^2$ Fourier transport across the strip.

\begin{proof}[Proof of Theorem~\ref{thm:first}]
Pull back the closed one-forms $\lambda_\pm$ from the two end graphs of Proposition~\ref{prop:slopes} along the finite complex arcs to the center $t=0$. By the endpoint variation formula, the difference between the endpoint values equals the differential of the action even when the initial and terminal times vary. Parametrizing each arc by the eccentric anomaly $E$ keeps the vector field holomorphic at $\ell'=0$, and $\dif\lambda$ annihilates the space-time Hamiltonian direction. Because the two half-orbits share $Y,Z,U$ at the center, we have $H_+-H_-=U(V_+-V_-)/2$ and therefore
\[
  \lambda_+-\lambda_-=\frac{V_+-V_-}{2}\bigl(\dif Y-U\dd\ell_h\bigr).
\]
Substituting $\dif Y=Y_x\dd x+(1+\gamma'(y)/J)\dd y$ and comparing with the normalization in \eqref{eq:Wdef}, we see that the coefficient of $\dif x$ in $J(\lambda_+-\lambda_-)$ is precisely $\W$. On the $(y,x)$-plane we thus obtain the closed one-form
\[
  J(\lambda_+-\lambda_-)=\W\dd x-\W\,\frac{1+\gamma'(y)/J}{U\ell_h'(x)-Y_x}\dd y
  =\W\dd x+\ii(J+q)\W\dd y,
\]
where
\[
  q(y,x)=J\left(\frac{1+\gamma'(y)/J}{1+\ell_h'(x)a_c/J}-1\right).
\]
Introduce the rescaled density $\widetilde{\W}(y,x):=\ee^{J(y-y_i)}\W(y,x)$. Closedness yields $\pa_y\W=\ii\pa_x\bigl((J+q)\W\bigr)$, and taking the $n$-th Fourier coefficient in $x$ produces the coupled linear system
\begin{equation}\label{eq:transport}
  \widetilde{\W}_n'=-(n-1)J\widetilde{\W}_n-n(q\widetilde{\W})_n\qquad (n\in\Z).
\end{equation}
By Proposition~\ref{prop:bsol} and the identity $\av{\ell_h'}_x=1$, the coefficient $q$ is uniformly bounded and its zeroth harmonic satisfies
\[
  \widehat q_0(y)=\gamma'(y)-S'(y)+O\bigl(\ee^{-J(y-L)}\bigr)+o_J(1).
\]

Because multiplication by $\ee^{J(20-y_i)}$ leaves the absolute remainder in \eqref{eq:M7} exponentially small while $\ee^{J(20-y_i)}|C_b|$ has not yet been bounded, we retain $C_b$ as an unknown until the first harmonic has been estimated.

We estimate all non-principal harmonics jointly with the unknown outer coefficient $C_b$. Set $R_*:=\widetilde{\W}-\widetilde{\W}_1\ee^{\ii x}$ and $M_*:=\sup_{y\in[y_i,20]}|\widetilde{\W}_1(y)|$, equipping $[y_i,20]\times\T$ with the measure $\dif y\dd x/(2\pi)$ for the $L^2$ norm.

Integrate \eqref{eq:transport} forward from $y_i$ for $n\ge 2$ and backward from $y=20$ for $n\le 0$ (including $n=0$, whose source vanishes). Denoting by $u\ge 0$ the propagation distance (the distance from $y$ to the prescribed endpoint for the boundary term, and $|y-y'|$ on the corresponding one-sided integration interval for a source at $y'$), the boundary kernel is $\ee^{-|n-1|Ju}$ while the source kernel carries an additional factor of modulus $|n|$; their respective norms are therefore bounded by
\[
 \left(\int_0^\infty\ee^{-2|n-1|Ju}\dd u\right)^{1/2}
       \le (2J)^{-1/2},\qquad
 \int_0^\infty |n|\ee^{-|n-1|Ju}\dd u
       =\frac{|n|}{J|n-1|}\le\frac2J .
\]
This is where excluding the first harmonic is essential. Extending the Fourier coefficients by zero outside $[y_i,20]$, applying Young's convolution inequality, squaring, summing over $n\ne 1$, and invoking Parseval's identity yields
\[
  \norm{R_*}_2\le C J^{-1/2}\bigl(\norm{\W(y_i)}_{2,x}+\norm{\widetilde{\W}(20)}_{2,x}\bigr)
  +C J^{-1}\bigl(M_*+\norm{R_*}_2\bigr).
\]
At the outer boundary $y=20$, using $y_i\ge 0$, projecting \eqref{eq:M7} onto the first harmonic, and absorbing the $o(1)$ factor gives $(1-o(1))\ee^{J(20-y_i)}|C_b|\le |\widetilde{\W}_1(20)|+O(\ee^{-10J})$, and hence $\norm{\widetilde{\W}(20)}_{2,x}\le C|\widetilde{\W}_1(20)|+O(\ee^{-10J})$.

On the other hand, the first harmonic satisfies $\widetilde{\W}_1'+\widehat q_0\widetilde{\W}_1=-(q R_*)_1$. Since $\widehat q_0$ and the interval length are bounded, the integrating factor and its reciprocal are uniformly bounded, so $M_*\le C(|\W_1(y_i)|+\norm{R_*}_2)$. To close the estimate, set $E_i=\norm{\W(y_i)}_{\infty}$ and substitute the outer boundary estimate into the inequality for $R_*$ to obtain
\[
 \norm{R_*}_2\le C J^{-1/2}\bigl(E_i+M_*+\ee^{-10J}\bigr)
                  + C J^{-1}\norm{R_*}_2 .
\]
Using the first-harmonic inequality to replace $M_*$ on the right-hand side by $C(E_i+\norm{R_*}_2)$ allows us to absorb all terms containing $\norm{R_*}_2$ for large $J$. Substituting back into the first-harmonic inequality and invoking $E_i\le C\ee^{-D}+o_J(1)$ from Proposition~\ref{prop:bsol} yields
\[
  M_*=O(\ee^{-D})+o_J(1),\qquad \norm{R_*}_2=o_J(1).
\]
The amplified outer coefficient therefore satisfies $\ee^{J(20-y_i)}|C_b|=O(\ee^{-D})+o_J(1)$. Only at this stage can the amplified remainder $o(1)\ee^{J(20-y_i)}|C_b|$ in \eqref{eq:M7} be bounded by $o_J(1)$.

Integrating the first-harmonic equation once more and using $\int_{y_i}^{20}\ee^{-J(y-L)}\dd y\le\ee^{-D}/J$ gives
\[
  \ee^{J(20-y_i)}C_b=\ee^{S(20)-S(y_i)-\gamma_b}\W_1(y_i)+o_J(1).
\]
Substituting \eqref{eq:inner} and \eqref{eq:Cb}, canceling the common nonzero bounded factor $\ee^{S(20)-\gamma_b}$, and multiplying by $\ii\ee^D$ yields
\[
  \ii J^2\ee^{J^3/3-JL}H_1(0)
  =2\ee^{-\ii\ell_*}\sum_{j=1}^2 A_j\ee^{J(y_j-L)-S_j}+O(\ee^{-D})+o_J(1),
\]
where $o_J(1)$ may depend on $D$, whereas the left-hand side, the leading sum, and the implied constant in $O(\ee^{-D})$ are independent of $D$. Fixing $D$ sufficiently large, taking $\limsup_{J\to\infty}$ of the modulus of the error, and then letting $D\to\infty$ shows that the error tends to zero as $J\to\infty$, uniformly for $|\alpha-\alpha_0|\le 1/J$.

We now pass from the transformed phase $\sigma$ back to the original physical phase $s$. At $v=0$, Proposition~\ref{prop:diag} supplies $s=\sigma+\beta(0,\sigma)$ with $\beta(0,\cdot)=O_{C^1}(J^{-4})$. Integrating the pulled-back one-form $H^{\mathrm{tr}}(0,\sigma)\dd\sigma=h(s)\dd s$ against $\ee^{-\ii(\sigma+\beta(0,\sigma))}$ with normalized measure recovers $\widehat{h}_1$. By conjugate reflection $H_{-1}(0;\alpha)=\overline{H_1(0;\bar\alpha)}$, the negative first harmonic obeys the same bound, while \eqref{eq:high} bounds the sum of the moduli of all higher harmonics by $C J^{-2}\ee^{-2J^3/3+4J}$. Extending the real-angle change of variables by holomorphy to the complex disk $|\alpha-\alpha_0|\le 1/J$ and estimating the two first harmonics separately there yields
\[
  \abs{\widehat h_1-H_1(0)}\le C J^{-4}\bigl(|H_1(0)|+|H_{-1}(0)|\bigr)
        +C J^{-2}\ee^{-2J^3/3+4J}.
\]
Because both $|H_1(0)|$ and $|H_{-1}(0)|$ are bounded by $C J^{-2}\ee^{-J^3/3+JL}$, this establishes \eqref{eq:r1}. Only upon returning to real angles do we use $|H_{-1}(0)|=|H_1(0)|$.

For real directions $\alpha\in\T$, inverting the phase change and comparing the full density with its leading pair of harmonics gives $\norm{h-2\Re(H_1(0)\ee^{\ii s})}_\infty\le C J^{-4}|H_1(0)|+C J^{-2}\ee^{-2J^3/3+4J}$. Projecting onto the first harmonic and absorbing the $O(J^{-4})$ term establishes \eqref{eq:r2}.

It remains to verify the derivative bound in the transition region and the joint lower bound \eqref{eq:joint_lower}. Whenever $J|\cos\alpha_0|\le M$, the factorization of the bases in \eqref{eq:Sdef} ensures that both $S_j(\alpha)$ continue holomorphically throughout $|\alpha-\alpha_0|\le 1/J$. Applying Cauchy's estimate on the disk of radius $1/(2J)$ to the error in \eqref{eq:r1} with $L=L(\alpha_0)$ held fixed shows that its $\alpha$-derivative at $\alpha=\alpha_0$ is $o(J)$. Putting $T_j=A_j\ee^{J(y_j-L)-S_j}$ and omitting the constant factor $2\ee^{-\ii\ell_*}$, the normalized leading term and its $\alpha$-derivative divided by $J$ form the pair
\[
  \bigl(T_1+T_2,\; -\ii y_1 T_1-\ii y_2 T_2\bigr)+O(J^{-1}).
\]
Since $\det\bigl(\begin{smallmatrix}1 & 1\\ -\ii y_1 & -\ii y_2\end{smallmatrix}\bigr)=\ii(y_1-y_2)$ has constant modulus $2e>0$ and at least one $|T_j|$ is bounded below by a uniform positive constant, \eqref{eq:joint_lower} follows throughout the transition region. Outside it, where $J|\cos\alpha_0|>M$, choosing $M$ sufficiently large makes the modulus of the subdominant term at most $C\ee^{-2eM}<1/2$ times that of the dominant term, so \eqref{eq:r1} implies \eqref{eq:joint_lower} directly.
\end{proof}

\subsection{Aligned momentum bands and simple phase zeros}\label{subsec:cut}
For a real direction $\alpha$ put
\[
 \mathcal B(\alpha,J)=J^{-2}\exp(-J^3/3+J L(\alpha)).
\]
\begin{proposition}[Two simple phase zeros on a common momentum band]\label{prop:cut}
Fix $0<e<1$ and $0<\mu\le 1/2$. There exist constants $r_*,c,\nu,C>0$ and an unbounded arithmetic progression $\{\Lambda_k\}$ with spacing $\pi/e$ such that for every sufficiently large $\Lambda=\Lambda_k$,
\begin{equation}\label{eq:r3}
  \abs{\widehat{h}_1(\alpha,J)}\ \ge\ c J^{-2}\ee^{-J^3/3+JL(\alpha)}
\end{equation}
holds for all real $J$ with $|J-\Lambda|\le2r_*$ and all real directions $\alpha$. For each such pair $(\alpha,J)$, the function $h(\alpha,J,\cdot)$ has exactly two zeros on the real phase circle, at both of which $|h_s|\ge c'\mathcal B(\alpha,J)$. Moreover, for every sufficiently large real $J$ (not restricted to the aligned bands) and every real center $\alpha_0\in\T$,
\begin{equation}\label{eq:angle-disc}
 |h(\alpha,J,s)|\le C\mathcal B(\alpha_0,J)
 \quad (|\alpha-\alpha_0|\le1/J,\ |\Im s|\le\nu).
\end{equation}
\end{proposition}

\begin{proof}
Write $T_j=A_j\ee^{J(y_j-L)-S_j}$. Each factor $|A_j\ee^{-S_j}|$ is uniformly bounded above and away from zero across all directions. Because $y_1-y_2=2e\,\ee^{-\ii\alpha}$, we may fix $M>0$ sufficiently large that on $J|\cos\alpha|\ge M$ the subdominant term has modulus at most half that of the dominant term, keeping $|T_1+T_2|$ bounded away from zero there. Of the two remaining transition arcs, consider first the arc near $\alpha=\pi/2$, where $J(1-\sin\alpha)=O_M(J^{-1})$ and the endpoint factors are smooth and nonvanishing. Define
\[
  \psi:=\arg\left[\frac{A_1}{A_2}\ee^{-S_1+S_2}\right]_{\alpha=\pi/2},\qquad
  \Lambda_k:=\frac{2\pi k+\psi}{2e}\qquad (k\in\Z).
\]
Since $\Im(y_1-y_2)=-2e\sin\alpha$, we have $\arg(T_1/T_2)=-2eJ+\psi+O_M(J^{-1})\pmod{2\pi}$, while the opposite arc near $-\pi/2$ yields the negated argument by conjugation. Choosing $r_*>0$ small enough that $4e r_*<\pi/4$ ensures that, for sufficiently large $\Lambda=\Lambda_k$ and $|J-\Lambda|\le 2r_*$, the angle between $T_1$ and $T_2$ does not exceed $\pi/3$ on either arc. Hence $|T_1+T_2|$ remains uniformly bounded away from zero even when $|T_1|=|T_2|$, and \eqref{eq:r1} gives \eqref{eq:r3} with a constant $c>0$ unaffected by any further decrease in $r_*$.

Next, for any sufficiently large real $J$ and any real center $\alpha_0\in\T$, the proof of Theorem~\ref{thm:first} bounds $|H_1(0)|+|H_{-1}(0)|$ by $C\mathcal B(\alpha_0,J)$ throughout $|\alpha-\alpha_0|\le1/J$, while all higher harmonics obey \eqref{eq:high}. Inverting the central phase change on a smaller fixed complex phase strip $|\Im s|\le\nu$ therefore establishes \eqref{eq:angle-disc} uniformly in $(\alpha_0,J)$, including for momenta outside the aligned bands. At the real center $\alpha_0$, the same inverse change together with \eqref{eq:high} shows that subtracting $\widehat h_1\ee^{\ii s}+\overline{\widehat h_1}\ee^{-\ii s}$ from $h$ leaves an error of $o(\mathcal B(\alpha_0,J))$ on the strip, and Cauchy's estimate yields the same order for the first phase derivative on the real circle. On the aligned bands, this leading sinusoid has amplitude at least $2c\mathcal B$. In small fixed intervals around its two zeros, its derivative has fixed sign and magnitude comparable to $\mathcal B$, its values at the endpoints of each interval have opposite signs, and off these intervals its modulus is bounded below by a positive multiple of $\mathcal B$. For large $J$, all of these strict inequalities persist for $h$ and produce exactly two simple zeros with the stated derivative bound.
\end{proof}

\begin{remark}[Cancellation for equal masses]\label{rem:equal_mass}
When $\mu=1/2$ and $\alpha=\pi/2$, the two focal amplitudes have identical modulus, $|A_1\ee^{-S_1}|=|A_2\ee^{-S_2}|$. If the aligned sequence of Proposition~\ref{prop:cut} is replaced by the opposite-phase sequence $2eJ=\psi+(2k+1)\pi$, the leading sum in \eqref{eq:r1} cancels identically and leaves only $o(1)$ for the normalized first harmonic in Theorem~\ref{thm:first}. Thus the lower bound \eqref{eq:r3} cannot hold uniformly for all sufficiently large $J$ in the equal-mass problem. Restricting to the aligned momentum bands avoids this cancellation.
\end{remark}

\section{Selecting a hyperbolic scattering chain}\label{sec:chain}

The two simple zeros supplied by Proposition~\ref{prop:cut} give two distinct parabolic passages for each pair of mixed wave data in an aligned momentum band. In this section we select a branch at each node of a periodic chain so as to produce a saddle, even when the scattering dynamics averaged over the fast phase has a degenerate periodic orbit. For the geometry of scattering maps and their use in instability problems we refer to~\cite{DLS,GdLS}; what we require here is the difference between the two critical values corresponding to the same mixed data.

\subsection{A periodic mixed generating function}\label{subsec:mixed}
At periapsis we use coordinates $(x,P,s)$, where $x$ is the physical polar angle, and denote by $\rho^\pm(x,P,s)$ and $H^\pm(x,P,s)$ the parabolic periapsis radii and corresponding physical energies. We take $P$ near a large positive momentum $G$ in the sense that $P/G$ is close to $1$, keeping the length and time units $G^2/2$ and $(G^2/2)^{3/2}$ fixed even when the angular momentum varies. Writing the incoming wave coordinates as $(\alpha,g)=(\theta_-+\pi,P_-)$ and the outgoing ones as $(\alpha',J)=(\theta_+-\pi,P_+)$ (so that both angles have lifts close to $x$, and $g$ denotes the incoming physical angular momentum throughout this section), we adopt $(\alpha,J,s)$ as independent variables.

\begin{lemma}[Mixed action]\label{lem:mixed}
There is a real analytic function $\gen(\alpha,J,s)$, periodic in both angles, such that
\begin{equation}\label{eq:mixed}
 g=J+\gen_\alpha,\qquad \alpha'=\alpha+\gen_J,\qquad \gen_s=Jh .
\end{equation}
The coordinates $(\alpha,J/G,s)$ and $(x,P/G,s)$ are related by a near-identity analytic diffeomorphism on smaller neighborhoods. On a fixed complex neighborhood of the real angle torus and $J/G=1$, $h$ is holomorphic and bounded by a polynomial in $G$. We also have
\begin{equation}\label{eq:radial-monotone}
 H_\rho=-P^2/\rho^3+1/\rho^2+O(\rho^{-4})<0
\end{equation}
at zero radial velocity for real radii in a sufficiently small relative neighborhood of $P^2/2$, so that $h=0$ is equivalent to equality of the two radii.
\end{lemma}

\begin{proof}
Apply the real periapsis construction of Proposition~\ref{prop:nonlinear} at the fixed reference scale $G^2/2$. Because Barker's equation admits a regular inverse on bounded real intervals and, after dividing $u$ by $(1+|\tau|)^{1/3}$, a uniformly regular root in the tails, the estimates for the reference orbit $m r_0(\tau/m^{3/2})$ and its kernels extend to a fixed complex neighborhood of $m=(P/G)^2=1$. Since the physical time stays real apart from the bounded imaginary part of the initial phase, the contraction yields both wave maps, in scaled momentum, as their reference translations plus $O(G^{-4})$ on fixed complex neighborhoods. On a smaller neighborhood, contraction about the identity on the angular lift produces a unique inverse for the mixed coordinate change. Uniqueness implies degree one with periodic corrections, and the polynomial bound on $h$ follows directly from the energies.

For real variable $J$, these half-orbits coincide with those used to define $h$ at scale $J^2/2$. Indeed, in physical units they are directly escaping by Proposition~\ref{prop:direct_escape}, and their initial data satisfy $P/J=1+O(G^{-4})$ and $\rho^\pm/(J^2/2)=1+O(G^{-4})$. At the new scale, direct-escape uniqueness first identifies each half for its given periapsis data $(x,P,s)$, and local inversion of $(x,P)\mapsto(\theta_-,P_+)$ at fixed $s$ then identifies the pair for the prescribed mixed data. By analytic continuation, this identity extends to complex angles on common domains. On the real section, the multipole expansion yields \eqref{eq:radial-monotone}.

At the fixed reference scale, consider closed curves in the real $(x,P,s)$ domain. Repeating the endpoint variation argument of Lemma~\ref{lem:closed_form} while retaining the far angular term shows that the one-forms
\[
 P\,\dd x-H^\pm\dd s-P_\pm\,\dd\theta_\pm
\]
have vanishing periods. Indeed, the far radial derivatives remain bounded in the momentum direction as well by the bounded $m$-derivative in Proposition~\ref{prop:nonlinear}, the far velocities and energies tend to zero, the angular data converge with their first derivatives, and the action of a truncated orbit is single-valued around each loop by periodicity. Hence these one-forms admit periodic primitives $f^\pm$. Setting $\gen=f^+-f^-+J(\alpha'-\alpha)$ with the small angular difference and taking its exterior derivative yields
\[
 \dd\gen=(g-J)\dd\alpha+(\alpha'-\alpha)\dd J+(H^--H^+)\dd s ,
\]
where $H^--H^+=Jh$. Integrating these holomorphic one-forms, whose periods vanish on the real torus, extends the primitives to the smaller complex domains.
\end{proof}

\paragraph{Exact zeros of the first harmonic for arbitrary mass ratios.}
Combining Theorem~\ref{thm:first} with Lemma~\ref{lem:mixed} shows that the cancellation in Remark~\ref{rem:equal_mass} produces exact zeros of $\widehat{h}_1$ for every fixed $0<\mu\le 1/2$ and $0<e<1$. Put $B_j(\alpha):=A_j(\alpha)\ee^{-S_j(\alpha)}$. Since $c_1(\pi/2)=-\ii\mu e$ and $c_2(\pi/2)=\ii(1-\mu)e$ stay away from the negative real axis, $B_1,B_2$ are smooth and nonvanishing near $\alpha=\pi/2$; with $\psi$ from the proof of Proposition~\ref{prop:cut}, write $(B_1/B_2)(\pi/2)=R_*\ee^{\ii\psi}$ ($R_*>0$). For a large integer $k$ and real $(u,v)$ in the closed unit disk $u^2+v^2\le 1$, set
\[
  2eJ=\psi+(2k+1)\pi+v,\qquad \alpha=\frac{\pi}{2}+\frac{\log R_*+u}{2eJ}.
\]
Here $J|\cos\alpha|$ and $J(L(\alpha)-\Re y_2(\alpha))$ stay uniformly bounded, $|B_2(\alpha)|$ is bounded away from zero, and Lemma~\ref{lem:mixed} (with $G=(\psi+(2k+1)\pi)/(2e)$) makes $\widehat{h}_1(\alpha,J)$ continuous on the disk. Dividing \eqref{eq:r1} by $2\ee^{-\ii\ell_*}B_2(\alpha)\ee^{J(y_2-L)}$ and using $y_1-y_2=2e\,\ee^{-\ii\alpha}$ gives, uniformly on $u^2+v^2\le 1$,
\[
  F_k(u,v):=\frac{\ii J^2\ee^{J^3/3-Jy_2(\alpha)}\widehat{h}_1(\alpha,J)}{2\ee^{-\ii\ell_*}B_2(\alpha)}
  =1+\frac{B_1(\alpha)}{B_2(\alpha)}\ee^{J(y_1-y_2)}+o(1)
  =1-\ee^{-u-\ii v}+o(1).
\]
The limit map $F_\infty(u,v)=1-\ee^{-u-\ii v}$ vanishes on $u^2+v^2\le 1$ only at $(0,0)$, with identity real Jacobian there, so $F_\infty$ maps the unit circle with winding number $1$ about the origin. By uniform convergence, for all sufficiently large $k$, $F_k$ vanishes at some interior point $(u_k,v_k)$, and compactness with uniqueness of the limit zero forces $(u_k,v_k)\to(0,0)$. Hence
\[
  \widehat{h}_1(\alpha_k,J_k)=0,\qquad
  2eJ_k=\psi+(2k+1)\pi+o(1),\qquad
  2eJ_k(\alpha_k-\pi/2)=\log R_*+o(1).
\]
At $(\alpha_k,J_k)$, \eqref{eq:joint_lower} gives $\pa_\alpha\widehat{h}_1\ne 0$, while \eqref{eq:r2} yields only $\|h\|_\infty\le C J_k^{-2}\ee^{-2J_k^3/3+4J_k}$ (without forcing $h\equiv 0$ or uniqueness of the zero). Because $2eJ_k$ lies midway between the aligned band centers $2e\Lambda_k=\psi+2k\pi$ of Proposition~\ref{prop:cut}, restricting to those bands is necessary for every fixed mass ratio $0<\mu\le 1/2$.

\subsection{The averaged twist}\label{subsec:twist}
Set
\[
 a_e=\tfrac{3\pi}{2}\mu(1-\mu)(1+\tfrac32e^2)>0,\qquad
 v=J/G,\qquad k(\alpha,v,s)=G^{-1}\gen(\alpha,Gv,s),\qquad
 k_0=\av{k}_s .
\]
Hence $k_s=vh$.

\begin{lemma}[Twist in wave coordinates]\label{lem:twist}
On a fixed smaller complex neighborhood of $\alpha\in\T$, $v=1$, we have
\begin{equation}\label{eq:H1}
 (k_{0,v},k_{0,\alpha})=(a_eG^{-4}v^{-4},0)+O(G^{-6}).
\end{equation}
The same estimate holds prior to averaging for $k_v,k_\alpha$ on a small fixed phase strip, and after shrinking the neighborhood the errors obey the same bounds for spatial derivatives of any fixed order.
\end{lemma}

\begin{proof}
We first evaluate the quadrupole contribution to the angular deflection of a real parabolic half-orbit. Take the actual periapsis direction $x$ as the horizontal axis and the actual periapsis radius $R_p$ as the local unit of length (within this paragraph, $r$ and $j$ refer to this local scaling). The time-averaged quadrupole potential is $R_p^{-2}Q(x+f)/r^3$. Writing $n_\theta=(\cos\theta,\sin\theta)$ and averaging over one period of the primaries via $\dif s=(1-e\cos E)\dd E$ yields zero mixed moment and diagonal moments $\tfrac12+2e^2$ and $\tfrac12(1-e^2)$, so $\av{|q|^2}_s=1+\tfrac32 e^2$ and
\begin{gather*}
  Q(\theta)=\frac{\mu(1-\mu)}{2}\av{3(q\cdot n_\theta)^2-|q|^2}_s=c_0+c_2\cos 2\theta,\\
  c_0=\tfrac14\mu(1-\mu)\bigl(1+\tfrac32 e^2\bigr),\qquad
  c_2=\tfrac{15}{8}\mu(1-\mu)e^2.
\end{gather*}
Set $F_r=W_r$ and $F_\theta=W_\theta/r$. Taking the imaginary part of the Runge--Lenz vector evolution equation from Section~\ref{subsec:three_integrals} gives the component perpendicular to the periapsis axis,
\[
  \mathscr{E}_y'=2j F_\theta\sin f-(j F_r+r r' F_\theta)\cos f.
\]
Its value is $0$ at periapsis and $-\sin f_\infty$ at infinity. Substituting the reference parabola $j=\sqrt{2}$, $r=2/(1+\cos f)$, $r'=\sin f/\sqrt{2}$, and $\dif\tau=r^2\dd f/\sqrt{2}$, we find that the coefficient of $R_p^{-2}$ in the outgoing deflection is
\[
  I_+(x)=\int_0^\pi\bigl(C(f)Q'(x+f)+D(f)Q(x+f)\bigr)\dd f,
\]
where $C(f)=\tfrac14\sin f(1+\cos f)(2+\cos f)$ and $D(f)=\tfrac34\cos f(1+\cos f)^2$. Since $C(0)=C(\pi)=0$ and $D(f)-C'(f)=\tfrac34(1+\cos f)$, integrating by parts and using $\int_0^\pi\cos f\sin 2f\dd f=4/3$ gives
\[
  I_+(x)=\tfrac34\int_0^\pi(1+\cos f)Q(x+f)\dd f=\tfrac{3\pi}{4}c_0-c_2\sin 2x.
\]
By the reversing symmetry $(\theta,s)\mapsto(-\theta,-s)$, the incoming deflection coefficient relative to $x-\pi$ is $-I_+(-x)$, so subtracting gives the net deflection coefficient $I_+(x)+I_+(-x)=\tfrac{3\pi}{2}c_0$.

The leading change in angular momentum is obtained by integrating $j'=W_\theta$: with $r=2/(1+\cos f)$ and $\dd\tau=r^2\dd f/\sqrt2$, its normalized full-passage coefficient is proportional to $\int_{-\pi}^{\pi}(1+\cos f)Q'(x+f)\dd f$, which vanishes by Fourier orthogonality. Since the two halves share $(x,P,s)$ with possibly different periapsis radii, we compare the two momentum changes at these periapsis data before inverting the wave coordinates.

To establish uniformity, we work in the original scale $R=G^2/2$, writing $\eps=R^{-2}$ and $D_\tau=1+|\tau|$. The reference parabola with $m=(P/G)^2$ satisfies $r\asymp D_\tau^{2/3}$ and $r'=O(D_\tau^{-1/3})$, while the half-line estimates bound the corrections to $r,j,\theta$ by $C\eps$ and that to $r'$ by $C\eps/D_\tau$. Since the equally admissible choice $m=R_p/R$ differs by $O(\eps)$ and
\[
 \pa_m[m r_0(\tau/m^{3/2})]=O(1),\qquad
 \pa_m\pa_\tau[m r_0(\tau/m^{3/2})]=O(D_\tau^{-5/3}),
\]
replacing the reference by the true orbit alters the integrated quadrupole deflection and the normalized torque by $O(\eps^2)$ (specifically, the force components change by $O(\eps^2 r^{-4})$, the torque by $O(\eps^2 r^{-3})$, and $rr'$ by $O(\eps D_\tau^{-1/3})$). The octupole and higher multipole terms contribute $O(G^{-6})$. The zero-mean part of each quadrupole coefficient has a bounded periodic primitive whose Barker kernels and first slow-time derivatives are integrable, so integrating by parts, including the periapsis endpoint, introduces an error of $O(\eps/R^{3/2})=O(G^{-7})$.

All of these bounds persist on the complex neighborhood from Lemma~\ref{lem:mixed}: we keep $s+R^{3/2}\tau$ fixed in the spatial variables and rescale only the averaged integrals, first at real $m$ and then by holomorphy, extending the real component identity above by expressing the perpendicular component in sine and cosine coordinates. Because the outgoing and incoming radii separately satisfy $R_p=(P^2/2)(1+O(G^{-4}))$, we obtain
\[
 \alpha'-\alpha=4P^{-4}(I_+(x)+I_+(-x))+O(G^{-6}),\qquad
 (g-J)/G=O(G^{-6}).
\]
Since the two values of $R_p$ differ by a relative $O(G^{-4})$, using the common leading radius $P^2/2$ in both torque integrals introduces an error of only $O(G^{-8})$. Similarly, replacing $(P/G,x)$ by $(v,\alpha)$ in the leading terms introduces an error of $O(G^{-8})$ on a smaller fixed complex neighborhood, where both the displacement and the first derivatives of the leading terms are $O(G^{-4})$. Cauchy's estimates preserve these orders on further fixed shrinkages, and substituting $6\pi c_0=a_e$ proves \eqref{eq:H1}.
\end{proof}

\subsection{Relative estimates for the two critical values}\label{subsec:values}
Take $\Lambda$ in the progression of Proposition~\ref{prop:cut} and put
\begin{equation}\label{eq:resonance}
 n=\text{a nearest integer to }2\pi\Lambda^4/a_e,\qquad
 G=(na_e/(2\pi))^{1/4},\qquad d=2\pi/n=a_eG^{-4}.
\end{equation}
Then $G=\Lambda+O(\Lambda^{-3})$. Throughout this section we use $\scaleerr=\exp(-G^3/3+C G)$ as an upper bound, allowing $C$ to increase from one estimate to the next so as to absorb fixed powers of $G$, while always using $\mathcal B$ explicitly for bounds relative to the local amplitude.

For each real $\alpha$ and $|J-G|\le C_1/G$, with $C_1$ fixed, let $u_+(\alpha,J)$ and $u_-(\alpha,J)$ be the maximum and minimum of $-(k-k_0)(\alpha,J/G,s)$ as functions of $s$, and set
\[
 C_0=(u_++u_-)/2,\qquad W=(u_+-u_-)/2.
\]
Throughout this section $W$ denotes the half-difference of the critical values; the potential perturbation of Section~\ref{sec:green} will not reappear in this notation until Section~\ref{sec:finite}.

\begin{lemma}[Holomorphic bounds for the critical values]\label{lem:values}
Throughout these real domains we have $W\asymp\mathcal B$. At every real center $(\alpha_*,J_*)$ in the domain, the critical values extend holomorphically to
\begin{equation}\label{eq:discs}
 |\alpha-\alpha_*|<c/G,\qquad |J-J_*|<c/G^2
\end{equation}
and satisfy $|u_\pm|\le C\mathcal B(\alpha_*,J_*)$, with constants that may depend on $C_1$.
\end{lemma}

\begin{proof}
Since $k_s=vh$ and $k-k_0$ has zero phase mean, taking the zero-mean periodic primitive preserves the $o(\mathcal B)$ remainder while the leading sinusoidal part has amplitude $2v|\widehat h_1|$, so the first-harmonic estimate and lower bound in Proposition~\ref{prop:cut} yield $W\asymp\mathcal B$.

For the complex angle variable we use \eqref{eq:angle-disc}. To pass to complex $J$, fix $|\alpha-\alpha_*|\le c_2/G$ and a phase in the fixed smaller strip. For every real $J$ satisfying $|J-J_*|\le c_3G$, the function
\[
 f(J)=J^2 h(\alpha,J,s)\exp(J^3/3-JL(\alpha_*))
\]
is bounded by a common constant, since $c_2/G\le 1/J$ there for small $c_2,c_3$. Only an upper bound is used on this full real diameter, whereas the lower bound on the phase derivative at a zero is applied only at the real center in the aligned band. By Lemma~\ref{lem:mixed}, $f$ is holomorphic on the disk $|J-J_*|\le c_3G$ and obeys $\log|f|\le C G^3$ on its boundary. On either half-disk, scaling to the unit half-disk, reflecting the bounded harmonic measure oddly across the central part of its diameter, and applying an interior gradient bound shows that the harmonic measure of the semicircle at distance $r\le c_3G/2$ from the center is at most $Cr/G$. Applying the maximum principle to $\log|f|$ therefore yields $\log|f|\le C+C G^2 r$. For $r<c/G^2$, the modulus of the exponential normalization changes by at most a constant factor, so $|h|\le C\mathcal B(\alpha_*,J_*)$ on the polydisk \eqref{eq:discs} and a phase strip.

Now rescale both spatial radii to $1$ and divide $h$ by the center amplitude $\mathcal B(\alpha_*,J_*)$. On the concentric polydisk of radii $1/2$ and a smaller phase strip, Cauchy's estimates give uniform bounds through order two. Because the normalized phase derivative at each real zero is bounded away from zero at the center, inverting it there yields a contraction on a small fixed phase disk after shrinking the spatial radii by a fixed factor, so each zero admits a local holomorphic lift. Integrating $-vh$ along bounded paths then gives $|k_0-k|\le C\mathcal B(\alpha_*,J_*)$ for its zero-mean periodic primitive $k_0-k$, whose critical values provide the stated holomorphic extensions. The maximum and minimum labels remain global on the real cylinder even when the critical phases wind.
\end{proof}

The two disk radii in Lemma~\ref{lem:values} have different origins: the complex angle estimate \eqref{eq:angle-disc} gives the radius $c/G$ in $\alpha$, whereas a displacement of order $G^{-2}$ in physical momentum changes $J^3/3$ by order one, and the half-disk harmonic-measure bound is what permits this latter displacement with a bound relative to $\mathcal B(\alpha_*,J_*)$.

At a critical phase, differentiating in the other variables produces no contribution from the phase derivative. Put
\[
 l_\epsilon(\alpha,v)=k_0(\alpha,v)-u_\epsilon(\alpha,Gv),\qquad \epsilon\in\{+,-\}.
\]
The critical values of $k$ satisfy $l_\epsilon=k$ at the respective phases, and the chain rule gives $l_{\epsilon,\alpha}=k_\alpha$ and $l_{\epsilon,v}=k_v$ there. The associated scattering map sends $(\alpha,v_{\rm in})$ to $(\alpha',v_{\rm out})$ via
\begin{equation}\label{eq:step}
 v_{\rm in}=v_{\rm out}+l_{\epsilon,\alpha}(\alpha,v_{\rm out}),
 \qquad \alpha'=\alpha+l_{\epsilon,v}(\alpha,v_{\rm out}),
\end{equation}
where $v_{\rm in}=g/G$ and $v_{\rm out}=J/G$. Because it is generated by $\alpha v_{\rm out}+l_\epsilon$ and the mixed derivative of $l_\epsilon$ is small by \eqref{eq:H1} and Lemma~\ref{lem:values}, this map is exact symplectic. By \eqref{eq:radial-monotone}, each zero of $h$ gives an actual parabolic passage, and a sequence of such passages with successive wave data matched modulo $2\pi$ in angle is a scattering chain, equivalently an orbit of the scattering maps \eqref{eq:step}. In Sections~\ref{sec:finite} and~\ref{sec:coding} we realize the selected hyperbolic chains by finite flights.

\subsection{From a forced periodic chain to a saddle}
\begin{proposition}[A hyperbolic scattering chain]\label{prop:chain}
Along an unbounded subsequence of \eqref{eq:resonance}, there exist signs $\epsilon_0,\ldots,\epsilon_{n-1}$ for which \eqref{eq:step} admits a periodic chain with angular lift increment $2\pi$ and $J=G+O(G^{-1})$ at every step, whose $n$-step derivative has trace greater than $2$.
\end{proposition}

\begin{proof}
Write $\Delta$ for the forward difference operator and read all indices modulo $n$. Introducing a real parameter $t$, set
\[
 \alpha_j=t+jd+X_j,\qquad v_j=1+Y_j,\qquad
 \sum_{j=0}^{n-1}X_j=0 .
\]
Because the corrections are $n$-periodic, we have $\alpha_n=\alpha_0+2\pi$. For given functions $l_j$, we solve the forced system
\begin{equation}\label{eq:H2}
 \Delta\alpha_j=l_{j,v}(\alpha_j,v_{j+1}),\qquad
 \Delta v_j=-l_{j,\alpha}(\alpha_j,v_{j+1})+b_f,
\end{equation}
where the scalar $b_f=b_f(t)$ is the same at every step.

\paragraph{The averaged solution.}
First take $l_j=k_0$ at all nodes, multiply both equations by $n$, and treat $B_f=nb_f$ as the scalar unknown. The linear part of the integrable model at the origin is
\[
 (X,Y,B_f)\longmapsto
 (n\Delta X_j+8\pi Y_{j+1},\,n\Delta Y_j-B_f).
\]
Its inverse has supremum norm bounded independently of $n$: taking means determines $B_f$ from the second component and the mean of $Y$ from the first, after which inverting $n\Delta$ on zero-mean sequences by partial sums and mean subtraction increases the norm by a factor of at most $2$ (applied first to $Y$ and then to $X$). By \eqref{eq:H1}, the residual at the origin is $O(nG^{-6})=O(G^{-2})$, while on a ball of fixed small radius $\delta_0$ the derivative differs from the displayed linear operator by $O(\delta_0+G^{-2})$. The inverse therefore yields a contraction, uniformly on a fixed complex strip in $t$, and the resulting solution, denoted with a superscript $0$, satisfies $\|X^0\|_\infty+\|Y^0\|_\infty+|B_f^0|=O(G^{-2})$.

\paragraph{Perturbed solutions.}
Now set $l_j=l_{\epsilon_j}$. In the real ball of radius $G^{-3}$ about the averaged solution we have $J=G+O(G^{-1})$; fix $C_1$ in Lemma~\ref{lem:values} large enough to include this ball. By Cauchy's estimate on \eqref{eq:discs}, every fixed-order derivative of the added critical-value term is $O(\scaleerr)$, even after multiplication by $n$. The same linear inverse therefore yields a unique solution in this ball whose difference from the averaged solution is $O(\scaleerr)$ in $C^2_t$, uniformly in the signs. To verify the derivative bounds, observe that the linearized operators have uniformly bounded inverses by the contraction estimate. Differentiating once and then twice in $t$ and subtracting the averaged equations cancels the linear difference terms $n\Delta$ in the difference of the two operators. After subtracting the displayed model linear part, the derivatives of the residual through order three remain bounded independently of $n$ by \eqref{eq:H1} and the local estimates (since $nd=2\pi$), while the differences of the right-hand sides are $O(\scaleerr)$ at each stage.

\paragraph{Reduction to one angle.}
Evaluate the periodic action
\[
 \mathcal A(t)=\frac1n\sum_{j=0}^{n-1}
 \big[v_{j+1}\Delta\alpha_j-l_j(\alpha_j,v_{j+1})\big]
\]
along the perturbed solution. By \eqref{eq:H2}, its momentum derivatives vanish and each angle derivative before substitution equals $-b_f/n$, so $\mathcal A'=-b_f$. Cyclic relabeling and uniqueness for the averaged equations give $(\alpha_j^0,v_{j+1}^0)(t)=(\alpha_0^0,v_1^0)(t+jd)$ on consistent lifts, so $\mathcal A^0$ has period $d$. The uniformly bounded holomorphic derivative $(\mathcal A^0)'$ therefore has zero mean and only nonzero Fourier frequencies divisible by $n$, which yields $\|(\mathcal A^0)'\|_{C^1}=O(\ee^{-cn})$.

Restricting $C_0$ and $W$ to $(\alpha_0^0(t),Gv_1^0(t))$ and denoting the resulting functions by $C(t)$ and $W(t)$, with the signs $\epsilon_j$ now read as $\pm1$, Taylor's formula gives
\begin{equation}\label{eq:H3}
 \mathcal A(t)=\mathcal A^0(t)+
 \frac1n\sum_{j=0}^{n-1}\big[C(t+jd)+\epsilon_j W(t+jd)\big]
 +O_{C^2_t}(\scaleerr^2).
\end{equation}
Indeed, because the averaged action is stationary with respect to zero-mean angle corrections and all momentum corrections, its Taylor remainder contains two factors of the solution difference, while the variation of the added critical values contains one such factor multiplying a derivative of size $O(\scaleerr)$. These bounds persist through two derivatives in $t$ by the preceding $C^2_t$ estimates and the boundedness of higher derivatives on smaller domains.

\paragraph{A persistent Fourier coefficient as the chain grows.}
The integer $n$ fixes the sampling mesh in \eqref{eq:H3}. We now choose a frequency $m$ that remains fixed as the mesh shrinks, using the fact that the exponent in the envelope has a corner whereas the correction from the displacement of the mean orbit is real analytic.

Set $\meanW=\av{W}_t$. For $0\le j\le3$ we have
\begin{equation}\label{eq:relative}
 |C^{(j)}(t)|+|W^{(j)}(t)|\le C_jG^j W(t),
 \qquad \meanW\ge\exp(-G^3/3-CG).
\end{equation}
Indeed, by the fixed-strip estimates on $X^0$ and $Y^0$, on a disk of radius $c/G$ the averaged curve changes by $O(c/G)$ in angle and $O(c/G^2)$ in physical momentum, which fits inside \eqref{eq:discs}. Lemma~\ref{lem:values} then gives \eqref{eq:relative} via Cauchy's estimate and the real lower bound.

By normality, pass to a subsequence along which $G^2Y_1^0(t)$ converges uniformly on a smaller strip to a real analytic function $f(t)$. Then
\begin{equation}\label{eq:shape}
 G^{-1}\log\big(W(t)\ee^{G^3/3}\big)\longrightarrow L(t)-f(t)
 \quad\text{uniformly for real }t .
\end{equation}
Indeed, writing $J=G(1+Y_1^0)$, the linear term of $J^3/3-G^3/3$ is $G^3Y_1^0$, while the angle shifts by $O(G^{-2})$ and $L$ is Lipschitz. The limit $L-f$ is nonconstant because
\[
 L(t)=\max\{2\mu e\cos t,-2(1-\mu)e\cos t\}
\]
has a jump of $2e$ in its derivative at $t=\pi/2$, which no real analytic function $f$ can cancel.

Every weak limit of the probability measures $W(t)\dd t/(2\pi\meanW)$ is supported on the proper closed set where $L-f$ attains its maximum, since any compact subset separated in value from the maximum carries exponentially less mass than a fixed neighborhood of a maximum point. Extracting a weakly convergent subsequence, its limit differs from normalized Lebesgue measure, so by density of trigonometric polynomials some fixed $m\ge1$ satisfies $|\widehat W_m|\ge c_0'\meanW$ along a further subsequence.

The order of these choices is essential: we obtain a fixed frequency $m$ along a subsequence of chains before assigning either branch to any step, because allowing $m$ to grow with $n$ would introduce extra factors in the derivative estimates for the sampled weights. With $m$ fixed, we now realize its effect by an explicit sequence of signs.

\paragraph{Choosing signs.}
Put $w_j=\cos(mjd)$, let $p_k=\lfloor\sum_{j=0}^{k-1}(1+w_j)/2+1/2\rfloor$ be the nearest integer to the cumulative sum, and set $\epsilon_j=2(p_{j+1}-p_j)-1$ for $0\le j<n$. Because each unrounded increment lies in $[0,1]$, consecutive rounded values differ by $0$ or $1$, so each $\epsilon_j\in\{-1,1\}$ and every partial sum $S_p=\sum_{j=0}^{p-1}(\epsilon_j-w_j)$ has modulus at most $1$. Summation by parts then bounds the error from replacing $\epsilon_j$ by $w_j$ in \eqref{eq:H3}, for derivatives through order two, by $C_m G^3\meanW/n$: specifically, writing $a_j=W^{(q)}(t+jd)$ for $0\le q\le2$, we have
\[
 \left|\sum_{j=0}^{n-1}(\epsilon_j-w_j)a_j\right|
 =\left|S_n a_{n-1}+\sum_{j=1}^{n-1}S_j(a_{j-1}-a_j)\right|
 \le |a_{n-1}|+\int_0^{2\pi}|W^{(q+1)}(u)|\dd u ,
\]
where the endpoint term $|a_{n-1}|$ is bounded by the mean absolute value plus the same total variation, and both are controlled by \eqref{eq:relative}. Replacing the two discrete averages in \eqref{eq:H3} by circle integrals satisfies the same bound upon integrating the variation over each mesh interval. Since the mean of $C$ is constant, $\av{\cos(m\theta) W(t+\theta)}_\theta=\Re(\ee^{\ii mt}\widehat W_m)$, $G^3/n\to0$, and $\ee^{-cn}+\scaleerr^2=o(\meanW)$, we obtain
\[
 \mathcal A(t)=\mathrm{const}+\Re(\ee^{\ii mt}\widehat W_m)
                    +o_{C^2_t}(\meanW).
\]
After division by $\meanW$, the cosine term has a maximum with curvature bounded away from zero: on a small fixed interval centered at that maximum, its second derivative is strictly negative with a uniform margin and its first derivative has opposite signs at the endpoints. Thus $\mathcal A$ has a nondegenerate local maximum, at which $b_f=0$ and $b_f'>0$.

\paragraph{Sign of the trace.}
Let $M_0$ denote the derivative of the unforced $n$-step product along this chain, and let $Q$ be the derivative of its terminal point with respect to the common momentum increment at fixed initial point. Because adding $b_f$ in \eqref{eq:H2} amounts to adding $b_f$ to the input momentum of each step, differentiating along the solutions at $z=(\alpha_0,v_0)$ gives $(1-M_0)z'=Q b_f'$. By \eqref{eq:H1} and $v=1+O(G^{-2})$, each one-step matrix differs from $\left(\begin{smallmatrix}1&-8\pi/n\\0&1\end{smallmatrix}\right)$ by $O(G^{-6})$, so telescoping and the bound $(1+C/n)^n\le\ee^C$ show that any product of at most $n$ consecutive matrices differs in norm from the corresponding power of that shear by $O(nG^{-6})=O(G^{-2})$. Since $Q$ is the sum of the suffix products applied to the unit momentum vector $e_2=(0,1)^t$, it follows that
\[
 (M_0)_{12}=-8\pi+o(1),\quad (M_0)_{22}=1+o(1),\quad
 Q/n=(O(1),1+o(1))^t,\quad \alpha_0'=1+o(1).
\]
Computing the determinant of the two columns $(1-M_0)z'$ and $(1-M_0)e_2$ in two ways yields
\[
 \det(1-M_0)\alpha_0'=b_f'\det\bigl[Q,(1-M_0)e_2\bigr].
\]
Here the second column on the right is $(8\pi+o(1),o(1))^t$, while the vertical component of $Q/n$ tends to $1$ and its horizontal component stays bounded, whence
\[
 \det(1-M_0)\alpha_0'=n b_f'(-8\pi+o(1))<0.
\]
Because each step map is symplectic by \eqref{eq:step}, we have $\det M_0=1$ and therefore $\operatorname{tr}M_0>2$, completing the proof.
\end{proof}

\section{Long flights between successive periapses}\label{sec:finite}

While the periodic chain in Proposition~\ref{prop:chain} matches asymptotic wave data at infinity, an actual orbit must turn back at a finite radius. We therefore replace each ideal parabolic connection by a long finite flight while keeping both endpoint phases free, since the matching problem in Section~\ref{sec:coding} requires the first derivatives with respect to both phases as well as the angular data.

Fix the chain, its length $n$, and its momentum scale $G$. Set $R=G^2/2$, $\om=R^{3/2}$, and $\eps=R^{-2}$, and once again write $W=R\Phi-1/r$ for the scaled potential perturbation. At periapsis, the initial data consist of the physical angle $x$, the primary phase $s$, and the angular momentum $P=G I$, with $I$ in a small fixed neighborhood of $1$, and we put $h_0=\sqrt2\,I$. We first construct flights of a prescribed real duration $T$, and then set $T=2\pi k+S-s$ in order to differentiate independently in the two lifted phase representatives $s$ and $S$.
\subsection{The two-point Neumann inverse along a long ellipse}\label{subsec:neumann}

Let the scaled half-period be $L_0=T/(2\om)=\pi w_{\mathrm{K}}^{-3/2}$, where $w_{\mathrm{K}}>0$ is the energy parameter of the reference Keplerian ellipse. Measuring scaled time $t\in[0,L_0]$ from either periapsis toward the midpoint, the Keplerian ellipse of angular momentum $h_0$ and semimajor axis $1/w_{\mathrm{K}}$ is given by
\[
  b_{\mathrm{K}}=\sqrt{1-w_{\mathrm{K}}h_0^2},\qquad
  m=\frac{h_0^2}{1+b_{\mathrm{K}}},\qquad
  r_{\mathrm{K}}=\frac{1-b_{\mathrm{K}}\cos\mathcal{E}_{\mathrm{K}}}{w_{\mathrm{K}}},\qquad
  \mathcal{E}_{\mathrm{K}}-b_{\mathrm{K}}\sin\mathcal{E}_{\mathrm{K}}=w_{\mathrm{K}}^{3/2}t,
\]
where $\mathcal{E}_{\mathrm{K}}\in[0,\pi]$ is the eccentric anomaly of the particle along the reference ellipse. Set $u_{\mathrm{K}}=\mathcal{E}_{\mathrm{K}}/\sqrt{w_{\mathrm{K}}}$ and $D_t=1+t$.

\begin{lemma}[Uniform Neumann inverse]\label{lem:neumann}
Let $w_{\mathrm{K}}>0$ be sufficiently small and take $h_0$ in a fixed small complex disk about $\sqrt{2}$. On each half of the flight, measure $t\in[0,L_0]$ from the nearer endpoint. Then for every continuous function $f_{\mathrm{rad}}$ with $M:=\sup D_t^2|f_{\mathrm{rad}}|<\infty$, the two-point Neumann problem
\[
  v''-\pa_r B_{\mathrm{K}}(r_{\mathrm{K}},h_0)v=f_{\mathrm{rad}},\qquad
  v'(0)=v'(2L_0)=0
\]
admits a unique solution, which satisfies the weighted bound
\begin{equation}\label{eq:neumann_bound}
  \sup\bigl(|v|+D_t|v'|\bigr)\le C M
\end{equation}
with a constant $C$ independent of $T$.
\end{lemma}

\begin{proof}
In terms of $u_{\mathrm{K}}$ the time and radius equations read
\[
  t=m u_{\mathrm{K}}+b_{\mathrm{K}}u_{\mathrm{K}}^3\frac{\mathcal{E}_{\mathrm{K}}-\sin\mathcal{E}_{\mathrm{K}}}{\mathcal{E}_{\mathrm{K}}^3},\qquad
  r_{\mathrm{K}}=m+b_{\mathrm{K}}u_{\mathrm{K}}^2\frac{1-\cos\mathcal{E}_{\mathrm{K}}}{\mathcal{E}_{\mathrm{K}}^2},\qquad
  \frac{\dif t}{\dif u_{\mathrm{K}}}=r_{\mathrm{K}}.
\]
Suppose first that $h_0$ is real. Both analytic quotients are uniformly bounded above and away from zero on $\mathcal{E}_{\mathrm{K}}\in[0,\pi]$, so $1+u_{\mathrm{K}}\asymp D_t^{1/3}$ and $r_{\mathrm{K}}\asymp D_t^{2/3}$. Differentiating with respect to $w_{\mathrm{K}}$ at fixed $(h_0,t)$ and noting that $B_{\mathrm{K}}$ does not depend explicitly on $w_{\mathrm{K}}$, we obtain a fundamental pair $z_{\mathrm{K}}:=\pa_{w_{\mathrm{K}}}r_{\mathrm{K}}/m_{w_{\mathrm{K}}}$ (with $m_{w_{\mathrm{K}}}=h_0^4/[2b_{\mathrm{K}}(1+b_{\mathrm{K}})^2]>0$) and $g_{\mathrm{K}}:=r_{\mathrm{K}}'/r_{\mathrm{K}}''(0)$ for $v''-\pa_r B_{\mathrm{K}}(r_{\mathrm{K}},h_0)v=0$, with initial columns $(1,0)$ and $(0,1)$ and Wronskian identically $1$. Because both quotients are analytic functions of $\mathcal{E}_{\mathrm{K}}^2$ with bounded derivatives, we have $\pa_{w_{\mathrm{K}}}t=O((1+u_{\mathrm{K}})^5)$ at fixed $u_{\mathrm{K}}$ and hence $\pa_{w_{\mathrm{K}}}u_{\mathrm{K}}=O((1+u_{\mathrm{K}})^3)$ at fixed $t$. Substituting into $r_{\mathrm{K}}$ and $r_{\mathrm{K}}'=b_{\mathrm{K}}u_{\mathrm{K}}(\sin\mathcal{E}_{\mathrm{K}}/\mathcal{E}_{\mathrm{K}})/r_{\mathrm{K}}$ gives
\[
  |z_{\mathrm{K}}|+D_t|z_{\mathrm{K}}'|\le C D_t^{4/3},\qquad
  |g_{\mathrm{K}}|+D_t|g_{\mathrm{K}}'|\le C D_t^{-1/3}.
\]
For complex $h_0$ in a small disk, work in the relative neighborhood $|\Delta u_{\mathrm{K}}|\le c(1+u_{\mathrm{K}})$ of the real solution. The relative change in $\dif t/\dif u_{\mathrm{K}}$ is $O(c+|\Delta h_0|)$ while the time residual at the center is $O(|\Delta h_0|(1+u_{\mathrm{K}})^3)$, so choosing $c$ small and then shrinking the disk yields a contraction with respect to the center derivative. Because $|m_{w_{\mathrm{K}}}|$ stays bounded away from zero, both homogeneous bounds hold uniformly on a fixed complex $h_0$-disk independent of $L_0$.

At the midpoint $t=L_0$ we have $g_{\mathrm{K}}(L_0)=0$ and $r_{\mathrm{K}}''(L_0)=-b_{\mathrm{K}}w_{\mathrm{K}}^2/(1+b_{\mathrm{K}})^2$. Differentiating $r_{\mathrm{K}}(L_0)=2/w_{\mathrm{K}}-m$ and $r_{\mathrm{K}}'(L_0)=0$ gives
\[
  z_{\mathrm{K}}(L_0)=\frac{-2/w_{\mathrm{K}}^2-m_{w_{\mathrm{K}}}}{m_{w_{\mathrm{K}}}},\qquad
  z_{\mathrm{K}}'(L_0)=-\frac{r_{\mathrm{K}}''(L_0)L_{0,w_{\mathrm{K}}}}{m_{w_{\mathrm{K}}}},
\]
where $L_{0,w_{\mathrm{K}}}=-\tfrac32\pi w_{\mathrm{K}}^{-5/2}$. Thus $|z_{\mathrm{K}}(L_0)|\asymp L_0^{4/3}$ and $|z_{\mathrm{K}}'(L_0)|\asymp L_0^{1/3}$, and both are nonzero. On each half, form the particular solution
\[
  v_0(t)=g_{\mathrm{K}}(t)\int_0^t z_{\mathrm{K}}f_{\mathrm{rad}}\dd s'+z_{\mathrm{K}}(t)\int_t^{L_0} g_{\mathrm{K}}f_{\mathrm{rad}}\dd s'.
\]
The two integrals have moduli $O(M D_t^{1/3})$ and $O(M D_t^{-4/3})$, respectively, so $|v_0|+D_t|v_0'|\le C M$ with $v_0'(0)=v_0(L_0)=0$. Adding the same multiple of $z_{\mathrm{K}}$ to both halves with coefficient
\[
  -\frac{v_{0,l}'(L_0)+v_{0,r}'(L_0)}{2z_{\mathrm{K}}'(L_0)}=O\bigl(M L_0^{-4/3}\bigr)
\]
matches both the values and the forward derivatives at the midpoint (accounting for the sign reversal of the right-half derivative) while preserving \eqref{eq:neumann_bound}. Finally, any homogeneous Neumann solution must be a multiple of $z_{\mathrm{K}}$ on each half. Continuity of the value at $t=L_0$ forces the two coefficients to coincide, and continuity of the forward derivative forces them to vanish because $z_{\mathrm{K}}'(L_0)\ne 0$, proving uniqueness.
\end{proof}

\subsection{First return to periapsis and the two-phase parabolic limit}\label{subsec:first_return}

\begin{proposition}[First-return orbits and the two-phase limiting map]\label{prop:first_return}
Prescribe the initial periapsis angle $x$, initial phase $s$, and normalized momentum $I$ as above. For sufficiently large $G$ and all sufficiently large finite durations $T$, there exists a unique smooth collision-free orbit in the contraction neighborhood specified below such that both endpoints satisfy $p_r=0$, $p_r'>0$ and there is exactly one intervening apoapsis, so that the terminal endpoint is the first subsequent periapsis. The solution obeys
\[
  |r-r_{\mathrm{K}}|+D_t|r'-r_{\mathrm{K}}'|+|j-h_0|\le C\eps,
\]
where $D_t=1+\min(t,2L_0-t)$ in forward scaled time. Write $I'=P_{\rm end}/G$ for the normalized terminal momentum. Now fix $G$ and let $T\to\infty$ along a sequence for which the endpoint phases $(s,S)$ with $S=s+T\bmod 2\pi$ converge on $\T^2$. Then the terminal data maps of the prescribed-duration flights $(x,I)\mapsto(\theta_{\mathrm{end}},I')$ converge uniformly in $C^1_{x,I}$ to the two-phase limiting map $(L_S^-)^{-1}\circ L_s^+$ evaluated at the limiting phases, where $L_s^\pm$ are the real wave maps of Proposition~\ref{prop:nonlinear} from periapsis at phase $s$ to infinity, expressed here in momentum divided by $G$. The terminal angle is compared modulo $2\pi$, while for the lift obtained by integrating along the physical flight it lies near $x+2\pi$.
\end{proposition}

\begin{proof}
For forward scaled time $t\in[0,2L_0]$ and input $(v,k)$, define $r=r_{\mathrm{K}}+v$, $j=h_0+k$, and $\theta=x+\int_0^t j/r^2\dd t'$, with physical time $s+\om t$. Put $k_*=\int_0^t W_\theta\dd t'$, and apply the uniform Neumann inverse of Lemma~\ref{lem:neumann} to the radial right-hand side $f_{\mathrm{rad}}$ of the form \eqref{eq:map} (with reference $r_{\mathrm{K}},h_0$) to obtain $v_*$.

Since the real radius stays bounded away from zero and the primary positions have norm at most $2$, dipole cancellation yields $|\pa_r^a\pa_\theta^b W|\le C_{a,b}\eps|r|^{-3-a}$ on a small relative complex neighborhood as well. Because $\int_0^{2L_0}|r_{\mathrm{K}}|^{-2}\dd t\le C$, angular deviations are controlled uniformly, and shrinking the complex $h_0$-disk keeps the reference angle in a narrow strip. To verify uniformity on a closed supremum ball of radius $\rho_0$, observe that $|r_{\mathrm K}|\asymp D_t^{2/3}$ on each half, so the time integral of the torque on that half is bounded by $C\eps\int_0^{L_0}(1+t)^{-2}\dd t$ and hence $k_*=O(\eps)$ over the entire flight. In the radial equation, the subtraction in \eqref{eq:map} leaves
\[
 f_{\mathrm{rad}}=\pa_j B_{\mathrm K}(r_{\mathrm K},h_0)k_*+W_r+
 \bigl[B_{\mathrm K}(r,j)-B_{\mathrm K}(r_{\mathrm K},h_0)
       -\pa_r B_{\mathrm K}(r_{\mathrm K},h_0)v
       -\pa_j B_{\mathrm K}(r_{\mathrm K},h_0)k\bigr],
\]
so that it is the updated torque integral $k_*$ that enters linearly. Multiplying by $D_t^2$, the first two terms are $O(\eps)$ while the Taylor remainder is $O(\rho_0^2)$, since the slowest decay among the second derivatives is $O(|r_{\mathrm K}|^{-3})$. Applying the same estimates to differences yields a factor $C(\rho_0+\eps)$, where the uniform angular integral bounds the phase-space arguments of the force, and the Neumann inverse bound is independent of $L_0$.

Taking $\rho_0=C_0\eps$, with $C_0$ chosen sufficiently large first and $G$ sufficiently large thereafter, gives a contraction with a unique fixed point obeying the stated weighted bound. Pulling both halves linearly back to fixed intervals for each finite $T$, smoothness of the kernels and integrals yields smooth dependence on parameters by the implicit function theorem.

Near each endpoint we have $r''>c>0$, so $r'>0$ immediately after $t=0$ and $r'<0$ immediately before $t=2L_0$. Outside these neighborhoods up to time $L_0/2$ from either endpoint, the relation $\mathcal{E}_{\mathrm{K}}-b_{\mathrm{K}}\sin\mathcal{E}_{\mathrm{K}}\le\pi/2$ keeps $\mathcal{E}_{\mathrm{K}}$ bounded away from $\pi$, so $|r_{\mathrm{K}}'|\ge c D_t^{-1/3}$ strictly dominates the $O(\eps/D_t)$ correction and preserves the sign of $r'$. On the middle segment $[L_0/2,3L_0/2]$ we have $r\asymp L_0^{2/3}$, hence $r''<0$ and the radius is strictly concave, so $r'$ crosses zero exactly once from positive to negative. Both absence of collisions and the transverse first-return property follow.

Now fix $G$ and take any sequence with $T\to\infty$ along which $(x,I,s,S)$ converges. By the differential equations and uniform weighted bounds, the trajectories are precompact on bounded time intervals measured from either endpoint, and every subsequential limit consists of two parabolic half-orbits with uniformly bounded radial corrections. Moreover, measuring $t\ge 0$ inward from either endpoint and passing to the limit $T\to\infty$ at each fixed $t$ in the uniform bounds above yields $r_{\lim}''\ge c>0$ on a fixed small neighborhood of $t=0$ and $r_{\lim}'(t)\ge c(1+t)^{-1/3}-C\eps(1+t)^{-1}>0$ outside it (for sufficiently large fixed $G$), together with $r_{\lim}'(t)\to 0$ and $r_{\lim}(t)\to\infty$. Both limiting half-orbits therefore satisfy the direct-escape hypotheses of Proposition~\ref{prop:direct_escape} (with time reversal and reflection across the major axis for the terminal half-orbit).

Since the variations of angle and angular momentum from time $t$ (measured from either end) to the midpoint are bounded by $C D_t^{-1/3}$ and $C\eps D_t^{-1}$, respectively, the two limiting half-orbits share the same lifted asymptotic angle and angular momentum at infinity. The initial half-orbit is uniquely determined by $(x,P,s)$ via real half-line uniqueness. On the terminal half-orbit, replacing the reference initial momentum by the terminal value shifts the reference by only $O(\eps)$, using the bounded radius derivative in the proof of Proposition~\ref{prop:nonlinear}. This keeps the orbit inside the fixed small uniqueness ball used in Proposition~\ref{prop:direct_escape} for the incoming wave map, whose local inverse determines the final angle and momentum.

Every pair of phases $(s,S)$ is realized along $T=2\pi n+S-s$ as $n\to\infty$, so compactness and uniqueness of the limit give uniform convergence. Finally, uniform bounds on fixed complex disks in $(x,I)$ yield uniform bounds on second spatial derivatives on the real domain, and passing to the limit in difference quotients establishes uniform convergence in $C^1_{x,I}$.
\end{proof}

\subsection{Differentiation in the two endpoint phases}\label{subsec:both}
Write $p=(x,P)$ and denote the physical periapsis energies of the two parabolic graphs by $H^\pm(p,s)$. Set $L_s^-(p)=(\alpha,g)$ and $L_s^+(p)=(\alpha',J)$ using the angular shifts of Section~\ref{subsec:mixed}; here physical momenta are used in both the source and the target of each map, and the two angular shifts amount to the same rotation modulo $2\pi$ in their common target.

Choose local real representatives for the two endpoint phases. For a large positive integer $k$, denote by $B_k(p,s,S)$ the terminal angle and momentum of the flight in Proposition~\ref{prop:first_return} of duration $T=2\pi k+S-s$, using local angular lifts about the reference endpoints and subtracting the full turn of the physical flight when comparing with the outgoing and incoming wave charts. Let $U_k$ and $V_k$ denote the initial and terminal physical energies of this flight.

\begin{proposition}[Convergence in the angular data and both phases]\label{prop:edge}
On sufficiently small fixed closed neighborhoods of the reference flight data, as $k\to\infty$,
\begin{equation}\label{eq:H4}
 \begin{aligned}
 B_k(p,s,S)&\longrightarrow B(p,s,S)=(L_S^-)^{-1}L_s^+(p),\\
 U_k(p,s,S)&\longrightarrow H^+(p,s),\\
 V_k(p,s,S)&\longrightarrow H^-(B(p,s,S),S)
 \end{aligned}
\end{equation}
in $C^1$ with respect to $x,P,s,S$. For each such flight a solution of the variational equations preserving zero radial velocity at both endpoints, including the variation of the terminal time, is uniquely determined by its variations of $x,P,s,T$.
\end{proposition}

\begin{proof}
Uniform convergence of the real endpoint data, including both radii, follows from the two-ended compactness argument of Proposition~\ref{prop:first_return}. To differentiate with respect to $s$ and $S$, we establish a common holomorphic neighborhood valid for all large $k$.

Fix a real center $(p_*,s_*,S_*)$, write $T_*=2\pi k+S_*-s_*$ and $2L=T_*/\om$, and for complexified variables set $\kappa=T/T_*$. Pulling the time interval back via the linear scaling $t\mapsto\kappa t$ ($0\le t\le2L$) transforms the time argument of the primary potential into
\[
 s+\om\kappa t=(1-t/(2L))s+(t/(2L))(2\pi k+S),
\]
whose imaginary part is bounded in modulus by the larger of $|\Im s|$ and $|\Im S|$. A fixed small complex phase neighborhood therefore suffices uniformly as $L\to\infty$.

Measuring $t$ from the nearer endpoint on each half, we replace the central Kepler parameter $w_*=(\pi/L)^{2/3}$ by $w=w_*\kappa^{-2/3}$ (choosing the branch near $1$), so that the time equation of Lemma~\ref{lem:neumann} now has right-hand side $\kappa t$. Around the real root $u_*$ at the center, work on a disk of radius $c(1+u_*)$. The two analytic quotients in the time and radius equations are entire functions of the squared eccentric anomaly, which stays bounded on these disks, and $|w-w_*|\le Cw_*|\kappa-1|$. Hence the derivative of the time equation with respect to $u_{\rm K}$ (namely $r_{\rm K}$) varies relative to its center value by at most $C(c+|\kappa-1|+|h_0-h_{0,*}|)$, while the residual at the center is bounded by $C(|\kappa-1|+|h_0-h_{0,*}|)(1+u_*)^3$. Inverting with the center derivative yields a unique holomorphic root by contraction, with $|\kappa-1|=O(1/L)$ and $|r_{\rm K}|\asymp(1+t)^{2/3}$ throughout.

The homogeneous column obtained by differentiating with respect to $w$ is still computed at fixed complex time, and the bounds $\pa_w u_{\rm K}=O((1+u_*)^3)$ and $\pa_w(\sin(\sqrt w\,u_{\rm K})/\sqrt w)=O((1+u_*)^3)$ follow from the same entire quotients and the time equation. Both homogeneous columns and their derivatives in complex time therefore satisfy the bounds of Lemma~\ref{lem:neumann}, while at the midpoint the eccentric anomaly remains exactly $\pi$, so both nonzero midpoint bounds persist by the displayed identities in that proof.

In the Green integrals we replace the integration element by $\kappa\dd t$ while keeping the same midpoint matching of forward derivatives. Since $|\kappa|$ is close to $1$, the weighted inverse bound is unchanged up to a constant factor. The angle also stays inside its analyticity strip by the small relative change in the radius and the uniform bound on $\int |r_{\rm K}|^{-2}|\kappa|\dd t$. After one fixed shrinkage, the nonlinear contraction therefore holds on a complex neighborhood independent of $k$.

For the fixed scale $G$, the endpoint radii, lifted angles, momenta, and energies are uniformly bounded on this neighborhood, so Cauchy's estimates provide uniform second-derivative bounds. Let $E_k$ be any component of the endpoint data, $E$ its real limit, and $e_*$ a coordinate unit vector. Forming real difference quotients of step $a$ in the direction $e_*$ on a slightly smaller chart, the uniform second-derivative bounds and smoothness of the limiting half-maps give
\[
 \|\partial_{e_*} E_k-\partial_{e_*} E\|_\infty
 \le C|a|+\frac{2}{|a|}\|E_k-E\|_\infty .
\]
Letting $k\to\infty$ first and then $a\to0$ establishes convergence of the first derivatives. For an endpoint phase, this difference quotient varies the flight duration while keeping the integer $k$ and the other phase fixed, which is why the common complex neighborhood in both phase variables was needed. This proves \eqref{eq:H4} with all first derivatives.

Finally, by the same angular and momentum integrations together with uniqueness of the radial Neumann inverse, any homogeneous linearized solution with fixed $x,P,s,T$ satisfies the differentiated fixed-point equations; its norm is bounded by a strict contraction factor times itself, so it vanishes identically. For general input variations, the terminal condition in elapsed physical time is $\delta p_r(T)+\dot p_r(T)\,\delta T=0$, and subtracting the derivative of the flight family for the same input variations leaves the homogeneous Neumann conditions, which proves the uniqueness assertion for each fixed finite flight.
\end{proof}

\section{The compact horseshoe on the phase-zero section}\label{sec:coding}

Two steps remain in the proof of Theorem~\ref{thm:main}: we first solve simultaneously for all periapses of a two-sided orbit, and then choose two blocks of flights with the same elapsed time on the phase-zero section. Only the second step constrains the sum of the waiting integers.

For each passage of the chosen $n$-step chain, let $(p_j^*,s_j^*)$ denote its periapsis data, extended $n$-periodically with fixed local lifts. Because the incoming and outgoing radii agree at these data and the outgoing wave of each passage equals the incoming wave of the next, we have
\[
 B(p_j^*,s_j^*,s_{j+1}^*)=p_{j+1}^*,\qquad
 H^+(p_j^*,s_j^*)=H^-(p_j^*,s_j^*),
\]
where all angular equalities are read in the local charts at the indicated nodes. Around these phase representatives we choose intervals of length less than $\pi/4$, which need not be disjoint across different nodes.

\subsection{Matching a two-sided sequence of flights}\label{subsec:matched}
Given any finite subset $A\subset\{N,N+1,\ldots\}$ and a two-sided waiting sequence $\mathbf k=(k_j)_{j\in\Z}\in A^\Z$, the $j$th edge has duration $2\pi k_j+s_{j+1}-s_j$. Abbreviating by $B_j,U_j,V_j$ the three functions of Proposition~\ref{prop:edge} evaluated at $(p_j,s_j,s_{j+1})$ with integer $k_j$, we solve the infinite matching system
\begin{equation}\label{eq:H5}
 B_j-p_{j+1}=0,\qquad U_j-V_{j-1}=0,\qquad j\in\Z .
\end{equation}
We equip the sequence of displacements from $(p_j^*,s_j^*)$ with the supremum norm. Because the reference list is finite modulo $n$, all charts and margins can be chosen uniformly in $j$; in particular, the simple roots and the entire periodic chain are fixed before $N$ is taken large.

\begin{proposition}[Local realization of waiting sequences]\label{prop:matchwords}
For all sufficiently large $N$, with threshold independent of the finite alphabet $A$, every waiting sequence $\mathbf k\in A^\Z$ admits a unique realization in one fixed small closed ball of these charts on the prescribed flight branches, defining a collision-free orbit with the specified successive periapses. The derivative of \eqref{eq:H5} at the solution has a bounded inverse on $\ell^\infty(\Z,\R^3)$, uniformly in $\mathbf k$ and in all sufficiently large $N$. For each fixed finite $A$, every coordinate of the solution depends continuously on $\mathbf k$ in the product topology.
\end{proposition}

\begin{proof}
By Proposition~\ref{prop:edge}, the single-edge estimates in \eqref{eq:H4} hold on a common neighborhood for all integers $k\ge N$, with the supremum of the $C^1$ errors over that tail tending to zero; this is the only uniformity in $A$ needed to choose $N$. Let $\mathcal F_\infty$ be the residual in \eqref{eq:H5} obtained by replacing all flights with their limits in \eqref{eq:H4}, so that $\mathcal F_\infty$ vanishes at the reference data. Because each row depends on only three neighboring nodes and Proposition~\ref{prop:edge} gives uniform $C^1$ convergence on each of finitely many compact charts, the finite-flight residuals $\mathcal F_{\mathbf k}$ converge to $\mathcal F_\infty$ in $C^1$ on the ball uniformly in $\mathbf k$, and uniform continuity of their local derivatives implies Fréchet differentiability on an open neighborhood of the ball.

\paragraph{Row operations at the reference sequence.}
At the linearized level, multiplying the first row at $j$ by $D_p L^-_{s_{j+1}}(p_{j+1})$ gives the differential of $L^+_{s_j}(p_j)-L^-_{s_{j+1}}(p_{j+1})$, including the phase variations, while adding to the second row the original first row at $j-1$ multiplied by $D_pH^-(p_j,s_j)$ gives the differential of $H^+(p_j,s_j)-H^-(p_j,s_j)$. Both operations and their inverses are uniformly bounded. In mixed coordinates, the energy difference is $-J_j h(\alpha_j,J_j,s_j)$, where $J_j$ is the outgoing momentum of passage $j$, and its derivative in $s_j$ at fixed mixed data is nonzero by Proposition~\ref{prop:cut}. Differentiating this energy row after changing the three local variables $(p_j,s_j)$ to $(\alpha_j,J_j,s_j)$ produces no contribution from differentiating the prefactor $-J_j$ at a root $h=0$, which explains why simplicity at fixed mixed data suffices for this elimination.

Using this nonvanishing scalar derivative, we eliminate each phase variation: for an inhomogeneous equation, the phase variation equals its derivative along the selected root plus a bounded linear function of the scalar right-hand side (with bounds that may depend on the fixed chain). On the critical graph we may use the incoming coordinates $z_j=(\alpha_j,g_j/G)$, since $1+l_{j,\alpha v}$ is close to $1$ by \eqref{eq:step}. After dividing momenta by $G$ and transferring the contributions from the scalar right-hand sides, the first row takes the exact form
\begin{equation}\label{eq:diffseq}
 \xi_{j+1}-M_j\xi_j=f_j ,
\end{equation}
where $M_j$ is the single-step derivative of the selected scattering map and $\xi_j$ denotes the incoming coordinate variation in the reduced system.

\paragraph{Inversion on the whole line.}
Since the matrices $M_j$ are $n$-periodic, grouping $n$ successive equations gives $y_{r+1}=M_0^{\rm per}y_r+F_r$, where $y_r=\xi_{rn}$, $M_0^{\rm per}=M_{n-1}\cdots M_0$, and $\|F\|_\infty\le C_n\|f\|_\infty$. Write $A_*=M_0^{\rm per}$; by Proposition~\ref{prop:chain}, $\det A_*=1$ and $\operatorname{tr} A_*>2$. With $\Pi_s$ and $\Pi_u$ denoting the projections onto its two eigenlines, the unique bounded solution is
\[
 y_r=\sum_{i<r} A_*^{r-1-i}\Pi_s F_i
       -\sum_{i\ge r} A_*^{r-1-i}\Pi_u F_i ,
\]
where both series converge geometrically, and the splitting forces any bounded homogeneous solution to vanish. Filling in the $n-1$ intermediate values and undoing the row operations proves bounded invertibility of $D\mathcal F_\infty$ at the reference sequence.

\paragraph{Finite waiting integers.}
Write $D_0$ for the derivative of $\mathcal F_\infty$ at the reference sequence, and choose the ball radius $\delta$ small enough that $\|1-D_0^{-1}D\mathcal F_\infty\|\le1/4$ on the ball (with $D\mathcal F_\infty$ evaluated at the variable point of the ball). Increasing $N$ so that the corresponding bound for $\mathcal F_{\mathbf k}$ is at most $1/2$ and the norm of the residual at the center after applying $D_0^{-1}$ is at most $\delta/4$ ensures that the map $u\mapsto u-D_0^{-1}\mathcal F_{\mathbf k}(u)$ sends the ball strictly into itself as a contraction. It therefore admits a unique fixed point in the ball, at which the linearized inverse has norm at most $2\|D_0^{-1}\|$.

At each node, the angle, angular momentum, phase, and physical energy coincide while both radial velocities vanish. Since the finite-flight estimates and the limit keep all endpoint radii close to $P^2/2$ in relative terms, \eqref{eq:radial-monotone} forces the radii to agree. Uniqueness of the physical flow joins consecutive flights into a single orbit, with each arc ending at the first subsequent periapsis. Finally, for a fixed finite alphabet $A$, compactness of the finite-dimensional closed charts and a diagonal argument show that along any converging sequence of words, every subsequence admits a further subsequence converging at all nodes. Its limit solves \eqref{eq:H5} for the limiting word in the same ball, and local uniqueness identifies every subsequential limit, proving coordinatewise continuity.
\end{proof}

\begin{lemma}[Bounded variations of a two-sided orbit]\label{lem:nokernel}
For a fixed admissible finite alphabet $A$, any two-sided orbit of the derivative of the four-dimensional periapsis return map along a realization from Proposition~\ref{prop:matchwords} that is bounded in both directions vanishes identically.
\end{lemma}
\begin{proof}
In local coordinates $(x,P,s,\rho)$ on the periapsis section, projecting the variation onto $(p_j,s_j)$ yields a bounded sequence. Because the integer $k_j$ in the lifted time equation is locally constant at each transverse first return, the flight-time variation is $\delta s_{j+1}-\delta s_j$, so by the last assertion of Proposition~\ref{prop:edge} the actual variation on each finite flight coincides with the derivative of the flight family in these endpoint data. The projected sequence therefore solves the homogeneous linearization of \eqref{eq:H5} and hence vanishes by Proposition~\ref{prop:matchwords}, after which finite-flight uniqueness forces the radial variation at each node to vanish as well.
\end{proof}

\subsection{Two blocks with the same elapsed time}\label{subsec:equal}
\begin{proof}[Proof of Theorem~\ref{thm:main}]
Take $n\ge 3$ as in Proposition~\ref{prop:chain}. For each integer $r$, choose a block of $n$ consecutive waiting integers according to the symbol at position $r$ by the rule
\[
 0\ \longmapsto\ (N,N+1,\underbrace{N,\ldots,N}_{n-2}),\qquad
 1\ \longmapsto\ (N+1,N,\underbrace{N,\ldots,N}_{n-2}).
\]

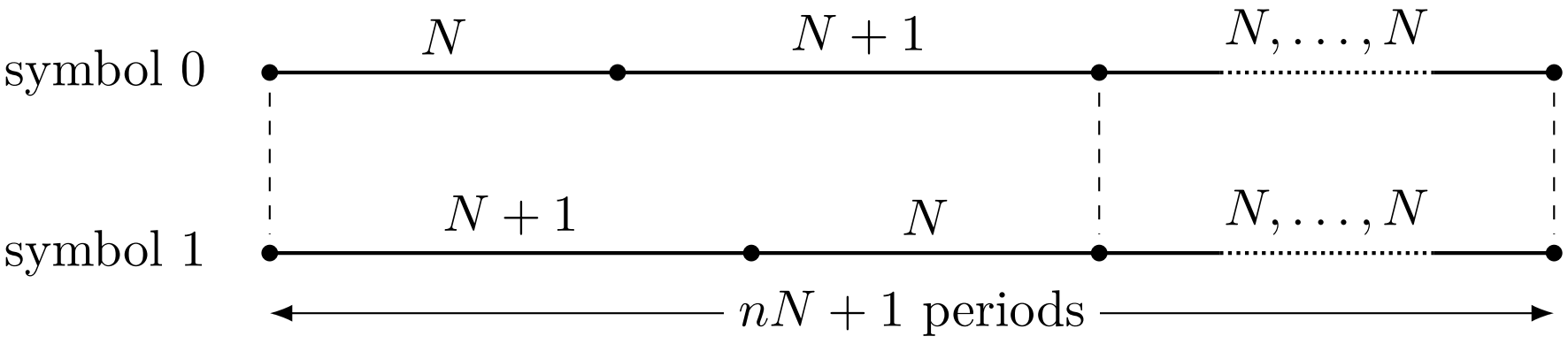
\begin{figure}[htbp]
\centering
\begin{tikzpicture}[x=1cm,y=1cm,>=Latex,nodepoint/.style={circle,fill=black,inner sep=1.25pt}]
 \foreach \y/\word/\a/\b in {1.35/0/2.6/3.6,0/1/3.6/2.6}{
  \node[anchor=east] at (-.34,\y) {symbol $\word$};
  \draw[thick] (0,\y) -- (6.2,\y);
  \draw[thick] (6.2,\y) -- (7.1,\y);
  \draw[thick,densely dotted] (7.1,\y) -- (8.7,\y);
  \draw[thick] (8.7,\y) -- (9.6,\y);
  \foreach \x in {0,\a,6.2,9.6}{\node[nodepoint] at (\x,\y) {};}
  \node[above] at (\a/2,\y) {$\ifnum\word=0 N\else N+1\fi$};
  \node[above] at ({(\a+6.2)/2},\y) {$\ifnum\word=0 N+1\else N\fi$};
  \node[above] at (7.90,\y) {$N,\ldots,N$};
 }
 \foreach \x in {0,6.2,9.6}{\draw[dashed,thin] (\x,1.2)--(\x,.14);}
 \draw[<->] (0,-.45)--node[fill=white,inner sep=3pt] {$nN+1$ periods} (9.6,-.45);
\end{tikzpicture}
\caption{Waiting integers for the two coding blocks after shifting the endpoints to phase zero. The first intermediate mark distinguishes the two symbols while the total number of primary periods is identical (distances are schematic).}
\label{fig:blocks}
\end{figure}

Only the first two entries of the two blocks differ (Figure~\ref{fig:blocks}). Increase the lower threshold for $N$ so that every flight lasts longer than $2\pi$ plus twice the maximum absolute value of the phase representatives in the chosen charts; keep $N$ fixed thereafter and set $A=\{N,N+1\}$.

Let $z(\omega)$ be the periapsis state at node zero, including its radius and phase, corresponding to the concatenation prescribed by $\omega\in\shiftspace$. By Proposition~\ref{prop:matchwords} and the flight formulas, $z(\omega)$ depends continuously on $\omega$. Conversely, the orbit through $z(\omega)$ determines all preceding and succeeding periapses, while the node index modulo $n$ specifies which short phase interval provides the unique lift, so the successive flight times recover every waiting integer $k_j$. This proves injectivity. Shifting $\omega$ by one symbol shifts the realization by $n$ nodes by uniqueness, so the $n$th return on the set of block starts is conjugate to the full shift.

For a block start $z$ with lifted phase $s_0$, put $\Theta(z)=\phi^{-s_0}z$. Because $\dot\rho=0$ and $\ddot\rho>0$ at periapsis while $\dot s=1$ everywhere, $\Theta$ is locally a smooth change of transverse section. On the set of block starts it is also injective: equal images would place two periapses of the same orbit within the length of the phase interval (less than $\pi/4$), whereas neighboring periapses are farther apart. Writing $\mathcal R$ for the first periapsis return and $s_n$ for the lifted phase of $\mathcal R^n z$, the elapsed time between consecutive block starts is $2\pi(nN+1)+s_n-s_0$, whence
\[
 \strobe^{nN+1}\Theta(z(\omega))=\Theta(\mathcal R^n z(\omega))=\Theta(z(\sigma_{\rm sh}\omega)).
\]
Thus $\omega\mapsto\Theta(z(\omega))$ is a continuous bijection from the compact shift space $\shiftspace$ onto its image $K$, and hence a homeomorphism. The resulting trajectories are complete in both directions, and by continuity and the construction of the return arcs the set $\{\phi^t z:z\in K,\ 0\le t\le2\pi(nN+1)\}$ is compact, invariant, and collision-free.

\paragraph{From trivial bounded kernel to uniform hyperbolicity.}
The identity between the block return and the fixed iterate $F=\strobe^{nN+1}$ holds on an open neighborhood of each given finite itinerary, with its locally constant waiting integers and chosen endpoint lifts, and may therefore be differentiated in the ambient section. At each block start this gives
\[
 DF(\Theta z)\,D\Theta(z)
  =D\Theta(\mathcal R^n z)\,D\mathcal R^n(z),
 \qquad F=\strobe^{nN+1}.
\]
Compactness bounds the derivatives of the section changes and their inverses, and inserting the $n-1$ intermediate returns likewise involves only uniformly bounded derivatives and inverses, since $N$ and $n$ are fixed, the return arcs form a compact family, and every crossing is transverse. By Lemma~\ref{lem:nokernel}, $DF$ therefore admits no nonzero two-sided bounded orbit over $K$.

In physical Cartesian coordinates, the derivative $DF$ on the phase-zero section is symplectic. Compactness of the unit sphere bundle over $K$ yields an integer $l\ge1$ such that for every unit vector $v$ over $K$ some $|i|\le l$ satisfies $\|DF^i v\|>2$, since otherwise a convergent subsequence would yield a nonzero bounded full orbit. Hence, along any nonzero finite derivative orbit, a maximum norm must occur within fewer than $l$ steps of an endpoint.

For each $z\in K$ and $k>2l$, the symplectic matrix $DF^k(z)$ has reciprocal singular values (its inverse is orthogonally equivalent to its transpose), so we may choose a two-plane on which its norm is at most $1$. Every unit vector in this plane has norm at most $1$ at both endpoints of $[0,k]$, and the maximum property together with the bounds over at most $l$ forward or backward steps bounds all intermediate norms by a common constant $C$. Taking a subsequential limit of these planes as $k\to\infty$ gives a two-plane of forward-bounded vectors, and applying the same argument backward gives a two-plane of backward-bounded vectors. Since the two spaces of bounded vectors are linear subspaces with zero intersection, each has dimension exactly two and together they span the tangent space. Both subbundles are $DF$-invariant, and they depend continuously on $z$ because any limiting plane inherits the same uniform bound and must therefore coincide with the unique bounded subspace at the limit.

Finally, for a forward-bounded vector $v$, let $b_r=\sup_{j\ge r}\|DF^j v\|$. At every $j\ge r+l$, the expansion in a window of radius $l$ gives $2\|DF^j v\|\le b_r$, so $b_{r+l}\le b_r/2$ while $b_0\le C\|v\|$. The identical backward estimate for the complementary plane proves the asserted uniform hyperbolicity.
\end{proof}

\section{Unbounded waiting integers}\label{sec:count}

For the compact horseshoe we restricted to two blocks of fixed total duration. We now let each waiting integer vary independently over the entire tail of positive integers. Although the matching estimates remain uniform on that tail, the coding space is no longer compact, so we prove continuity of the inverse coding by recovering finite itineraries directly from physical states. The radial bounds of Section~\ref{sec:radius} then complete the proof of Theorem~\ref{thm:count}.

\subsection{Uniform neighborhoods for arbitrarily large waiting integers}

By \eqref{eq:H1}, \eqref{eq:H2}, and Lemma~\ref{lem:values}, the angular lift along the periodic chain increases by $2\pi/n+O(G^{-6})>0$ at each step and has total increment $2\pi$, so the $n$ incoming angles are distinct modulo $2\pi$. Because each incoming angle depends continuously on the periapsis coordinates $u=(p,s)$ via the incoming half-orbit map, we may choose closed boxes around the $n$ reference points $\bar u_i=(p_i^*,s_i^*)$ that remain pairwise disjoint even after reducing both angles modulo $2\pi$. Within each box we fix a single lift of each angle, keeping the phase in an interval of length less than $\pi/4$, and we put $S_*=\max|s|$ over these lifts. All boxes may be shrunk further below.

\begin{lemma}[Uniform matching for unbounded waiting integers]\label{lem:tail}
There exists an integer $N_0$ such that, once the initial label is fixed, every two-sided sequence of waiting integers $k_j\ge N_0$ has a unique realization on the specified flight branches in these boxes, and the derivative of the matching equations has a bounded inverse on $\ell^\infty(\Z,\R^3)$ with a common bound.
\end{lemma}

\begin{proof}
Equip the finitely many pairs of neighboring charts with the maximum norm, and write $D_k=(B_k,U_k,V_k)$ and $D_\infty$ for the two sides of \eqref{eq:H4}. By Proposition~\ref{prop:edge},
\begin{equation}\label{eq:tailnorm}
  \eta_m=\sup_{k\ge m}\|D_k-D_\infty\|_{C^1}\longrightarrow0,
\end{equation}
and its proof also yields uniform bounds on second derivatives over slightly larger boxes, requiring only that $2\pi m-2S_*$ exceed the common flight threshold even though successive flight times may differ by an arbitrarily large factor.

Let $\mathcal F_{\mathbf k}$ denote the residual in \eqref{eq:H5} for the given infinite waiting sequence $\mathbf k$, and let $\mathcal F_\infty$ be its limiting counterpart. Only the displacements $u_j-\bar u_j$ are measured in $\ell^\infty$, while $k_j$ indexes the edge functions in the $j$th row. Uniform second-derivative bounds yield Fr\'echet differentiability, and because each row depends on only three neighboring nodes, for $\inf_j k_j\ge m$ we have
\[
 \sup_u\left(\|\mathcal F_{\mathbf k}(u)-\mathcal F_\infty(u)\|_\infty+
 \|D\mathcal F_{\mathbf k}(u)-D\mathcal F_\infty(u)\|_{\infty\to\infty}\right)
 \le C\eta_m .
\]
By the whole-line inversion in Proposition~\ref{prop:matchwords}, the operator $L_*=D\mathcal F_\infty(\bar u)$ has a bounded inverse. Choose a ball of radius $\delta$ about $\bar u$ in these charts so that $\|1-L_*^{-1}D\mathcal F_\infty(u)\|<1/4$ throughout the ball, and choose $N_0$ large enough that $C\|L_*^{-1}\|\eta_{N_0}<\min\{1/4,\delta/4\}$. Since $\mathcal F_\infty(\bar u)=0$, the map $u\mapsto u-L_*^{-1}\mathcal F_{\mathbf k}(u)$ preserves the ball with Lipschitz constant at most $1/2$. Its unique fixed point lies in the ball of radius $\delta/2$ and satisfies $\|(D\mathcal F_{\mathbf k})^{-1}\|\le2\|L_*^{-1}\|$. Taking the corresponding closed coordinate balls as boxes (and applying cyclic relabeling for arbitrary initial labels) gives the uniqueness and inverse bounds.

At each joint, the angular data, phase, and energy coincide while both radial velocities vanish, so the strict radial monotonicity \eqref{eq:radial-monotone} determines the same radius on both sides. By Proposition~\ref{prop:first_return}, each edge contains precisely one intermediate apoapsis. Increasing $N_0$ so that $2\pi N_0-2S_*>2S_*+2\pi$ prevents accumulation of the periapses in either time direction, so the resulting orbit is complete.
\end{proof}

\subsection{Recovering a finite word from a physical state}

Let $X_i$ denote the set of zeroth periapsis states of these realizations with initial label $i$, where each state includes its radius and circular phase. By uniqueness and shifting the index, $\mathcal R X_i=X_{i+1\bmod n}$; we denote the coding map at label $i$ by $\Phi_i\colon\mathcal A^\Z\to X_i$.

To prove continuity of $\Phi_i$, consider a sequence of words converging in the product topology, so that on each fixed finite window the letters are eventually constant. By compactness of the coordinate boxes, any subsequence of the resulting solutions admits a further subsequence converging at every node. Because each fixed row eventually uses fixed edge functions, the limit solves \eqref{eq:H5} for the limiting word and is therefore uniquely identified by Lemma~\ref{lem:tail}, while at node zero the radius also converges via $U_{k_0}$ and radial monotonicity.

Conversely, a physical state determines all of its preceding and subsequent periapses. Along any fixed finite itinerary, every zero of the radial velocity is simple, and away from small disjoint intervals about these zeros its modulus has a positive lower bound on the remaining compact time interval. By continuous dependence and transversality, sufficiently small perturbations of the state preserve the order and type of the zeros in both directions. With the lifts fixed by the boxes, each quotient
\[
 \frac{T_j-s_{j+1}+s_j}{2\pi}
\]
is a continuous integer-valued function on that local itinerary and is therefore locally constant. Hence the word is unique and the inverse coding is continuous, using compactness only on a finite segment of a single orbit.

Because the boxes are pairwise disjoint, this gives the stated conjugacy on $\bigcup_i X_i$. Starting at label zero and grouping the letters into blocks $(k_{an},\ldots,k_{an+n-1})$ ($a\in\Z$) identifies the first return $\mathcal R^n$ to $X_0$ with the full shift on $\mathcal A^n$. Since the continuous coordinate $k_0$ takes every value in $\mathcal A$ on each $X_i$, these sets are noncompact, whereas the uniform periapsis bounds in Proposition~\ref{prop:first_return} show that they are relatively compact. Indeed, if $k_0\to\infty$, any convergent subsequence of initial states has limiting energy $H^+(p,s)$ by \eqref{eq:H4}, so its limit lies on the outgoing parabolic graph and has no next periapsis on the selected branch.

This coding describes individual orbits and does not address the Hausdorff dimension of the oscillatory set or the abundance of tangencies; in the circular problem, these questions are related to the dimension results in~\cite{GK} and the Newhouse domains in~\cite{GMP}.

\section{Excursion heights and two-sided oscillation}\label{sec:radius}

The symbolic coding serves two independent purposes: choosing a sufficiently distant chain controls the distance from the binary at all times, whereas choosing the waiting integers controls how far the particle travels between returns to the periapsis region.

\begin{lemma}[Radial estimates for a flight]\label{lem:exc}
For a sufficiently remote chain, all periapsis radii lie in $[cR,CR]$ with $R=G^2/2$, and throughout every flight the radius remains at least $cR$. For fixed physical parameters, the constants $c,C>0$ can be chosen independently of the chain scale after increasing the threshold on the waiting integers for each chain, and the second estimate in \eqref{eq:excursion} holds uniformly in the waiting letters.
\end{lemma}

\begin{proof}
By Proposition~\ref{prop:chain}, the wave momentum divided by $G$ is $1+O(G^{-2})$, and the real half-orbit estimates of Proposition~\ref{prop:nonlinear} show that the scaled momentum changes by $O(G^{-4})$ between a parabolic end and periapsis. Shrinking the boxes so that $h_0=P/\sqrt R$ remains in the fixed neighborhood of $\sqrt2$ used in Section~\ref{sec:finite}, we write on the $j$th flight
\[
 w_{\mathrm K}=R(2\pi/T_j)^{2/3},\qquad b_{\mathrm K}=\sqrt{1-w_{\mathrm K}h_0^2}.
\]
Fixing $R$ first and increasing $N_0$ until $w_{\mathrm K}h_0^2\le1/2$, Proposition~\ref{prop:first_return} implies that $\rho/R$ stays within $CR^{-2}$ of the comparison radius $r_{\mathrm K}$ throughout the flight. Since $r_{\mathrm K}$ has minimum $h_0^2/(1+b_{\mathrm K})$ at its endpoints and maximum $(1+b_{\mathrm K})/w_{\mathrm K}$, this proves both the global lower bound and the periapsis estimates.

Because taking maxima alters the error by at most the uniform norm of the difference, no estimate of the time of the true apoapsis is needed. Using $(1-b_{\mathrm K})/w_{\mathrm K}=h_0^2/(1+b_{\mathrm K})$, we obtain
\[
 \rho_{\max,j}
  = 2(T_j/(2\pi))^{2/3}-R\,\frac{h_0^2}{1+b_{\mathrm K}}+O(R^{-1}).
\]
Since the phase lifts are bounded and $T_j/(2\pi)=k_j+O(1)$, this yields the asserted estimate uniformly for the fixed chain.
\end{proof}

\begin{proof}[Proof of Theorems~\ref{thm:count} and~\ref{thm:osc}]
Choose the chain sufficiently remote that $cR>\max\{D_0,3\}$. Since the primaries stay within radius $2$, the preceding lemma and Section~\ref{sec:count} immediately yield Theorem~\ref{thm:count}. At either time end, the lower limit of the radius lies in $[cR,CR]$, whereas by \eqref{eq:excursion} its upper limit is infinite precisely when the waiting integers are unbounded on that end. Taking $k_j=N_0+|j|$ on a half-line where oscillation is desired and $k_j=N_0$ on a bounded end realizes all combinations of bounded and oscillatory ends. In the doubly oscillatory case, adding $0$ or $1$ independently at every index yields uncountably many distinct codes. Since a single orbit in extended phase space has only countably many marked periapses, uncountably many distinct orbits remain after forgetting the marked origin.
\end{proof}

\paragraph{The first return on the phase-zero section.}
Shifting each point $z\in X_0$ by time $-s_0$ along the flow, $\Theta(z)=\phi^{-s_0}z$, as in Section~\ref{sec:coding}, defines a homeomorphism onto its image $\Theta(X_0)$ in the phase-zero section. Indeed, the marked periapsis is the unique periapsis within $[-S_*,S_*]$ of the new time origin and extends continuously as a simple zero on a slightly larger interval. The separation ensured by Lemma~\ref{lem:tail} preserves the order of all marked events, so any return to the image recovers a label-zero periapsis via the inverse time shift. By telescoping the phase differences, the first return of $\strobe$ to this image takes exactly $\sum_{j=0}^{n-1}k_j$ periods. In general this return time is unbounded, whereas for the two coding words in the proof of Theorem~\ref{thm:main} the sum is always $nN+1$.

\begin{proposition}[Horseshoes and minimal periods for all sufficiently large $M$]\label{prop:periods}
Fix a periodic scattering chain of length $n\ge 3$ as in the proof of Theorems~\ref{thm:count} and~\ref{thm:osc} (so that every coded orbit satisfies $\rho>D_0$ for all time), the pairwise disjoint boxes of Section~\ref{sec:count}, and an integer $N\ge N_0$ from Lemma~\ref{lem:tail}. Then for every integer $q\ge 1$, setting $M=nN+q$ and $L_q=\binom{n+q-1}{n-1}=\binom{M-nN+n-1}{n-1}$, there exists a compact collision-free subset $K_q\subset\Theta(X_0)$ in the phase-zero section such that
\[
  \strobe^M(K_q)=K_q,\qquad
  (K_q,\strobe^M|_{K_q})\ \cong\ (\{1,\ldots,L_q\}^{\Z},\sigma_q),
\]
where $\sigma_q$ is the left shift on $L_q$ symbols. The set $K_q$ is uniformly hyperbolic for $\strobe^M$ with $\dim E^s=\dim E^u=2$, its invariant union $\widehat K_q=\bigcup_{j=0}^{M-1}\strobe^j K_q$ satisfies $h_{\rm top}(\strobe|_{\widehat K_q})=(\log L_q)/M$, and the constant symbol sequences yield at least $L_q$ pairwise distinct hyperbolic periodic orbits of $\strobe$ with minimal period exactly $M$, all remaining in $\{\rho>D_0\}$ for all time.
\end{proposition}

\begin{proof}
Fix $q\ge 1$ and let $\mathcal B_q$ be the set of all $n$-tuples $(N+a_1,\ldots,N+a_n)$ with $a_i\in\Z_{\ge 0}$ and $\sum_{i=1}^n a_i=q$; then $|\mathcal B_q|=L_q\ge n$. Every entry lies in $A_q=\{N,\ldots,N+q\}\subset\mathcal A$, and the threshold $N_0$ of Lemma~\ref{lem:tail} is independent of the upper bound $N+q$, so $N$ is fixed independently of $q$.

Concatenating blocks from $\mathcal B_q$ embeds $\mathcal B_q^{\Z}$ continuously into $\mathcal A^{\Z}$, so $\Theta\circ\Phi_0$ maps $\mathcal B_q^{\Z}$ homeomorphically onto a compact subset $K_q\subset\Theta(X_0)$. Since every block has total waiting sum $M$, the first-return property above implies $\strobe^j(z)\notin\Theta(X_0)$ for all $z\in K_q$ and $1\le j<M$, while $\strobe^M|_{K_q}$ is conjugate to the shift on $\mathcal B_q^{\Z}$ (at $q=1$, $M=nN+1$ expands the two symbols of Figure~\ref{fig:blocks} to all $n$ positions for $N+1$). For fixed $q$, $A_q$ is finite; the bounded inverse in Lemma~\ref{lem:tail} and the proof of Lemma~\ref{lem:nokernel} exclude nonzero two-sided bounded variational orbits over $K_q$, so the symplectic argument in Section~\ref{subsec:equal} applies verbatim to $F=\strobe^M$ on $K_q$ (with hyperbolicity constants allowed to depend on $M$), and the power formula gives $h_{\rm top}(\strobe|_{\widehat K_q})=(\log L_q)/M$ as in Corollary~\ref{cor:entropy}.

Finally, each constant sequence $(\ldots,\mathbf b,\mathbf b,\ldots)\in\mathcal B_q^{\Z}$ yields a fixed point $z_{\mathbf b}\in K_q$ of $\strobe^M$, which is hyperbolic for $\strobe$. Because $K_q\subset\Theta(X_0)$ and $\strobe^j(z_{\mathbf b})\notin\Theta(X_0)$ for $1\le j<M$, no $z_{\mathbf b}$ returns to itself or to any other $z_{\mathbf b'}$ in fewer than $M$ iterates of $\strobe$. Hence these $L_q$ points have minimal $\strobe$-period $M$ and generate pairwise distinct hyperbolic periodic orbits of $\strobe$ in $\{\rho>D_0\}$.
\end{proof}

The freedom to prescribe $D_0$ applies to the entire orbit, including the segments between periapses. For trajectories in the circular problem that visit a neighborhood of a primary see~\cite{GLS,GLS2}, and for coorbital dynamics see~\cite{BGG}.

\section{Exponential dichotomy per periapsis return}\label{sec:dichotomy}

Because the compactness argument of Section~\ref{sec:coding} does not apply to the full countable shift, we instead use the bounded inverse of the matching equations to estimate the effect of a single jump in a variational orbit. This avoids any need for a uniform bound on the derivative of a single return map.

\subsection{The effect of a single jump in a variational orbit}

On the periapsis section use coordinates $(p,s,H)$ with $p=(x,P)$. By \eqref{eq:radial-monotone}, the coordinate change from $(p,s,\rho)$ to $(p,s,H)$ and its inverse have uniformly bounded derivatives on the fixed boxes. On this section the Poincar\'e--Cartan form restricts to $P\dd x-H\dd s$. Because the differential of the action of a return arc equals the difference of its endpoint forms, taking exterior derivatives shows that $\mathcal R$ preserves $\dif P\wedge\dif x-\dif H\wedge\dif s$.

\begin{lemma}[Exponential decay away from the jump]\label{lem:jump}
Write $A_j=D\mathcal R$ at the $j$th node of a coded orbit. For every $i\in\Z$ and every vector $v$ tangent to the periapsis section at node $i$, the system
\begin{equation}\label{eq:jump}
 w_{j+1}-A_j w_j=f_{j+1},\qquad f_i=v,\quad f_j=0\quad(j\ne i)
\end{equation}
admits a unique bounded solution, which satisfies $|w_j|\le C\ee^{-\gamma|j-i|}|v|$ with constants $C,\gamma>0$ independent of the orbit and of $i$.
\end{lemma}

\begin{proof}
First allow an arbitrary bounded sequence $f_j=(f_j^p,f_j^s,f_j^H)$ and write $w_j=(a_j,\tau_j,c_j)$ in the $(p,s,H)$ coordinates. Because a jump at the terminal node shifts the terminal phase, the variation of the input data for the flight \emph{before} the jump is
\[
 d_j=(a_j,\tau_j,\tau_{j+1}-f_{j+1}^s).
\]
With the edge functions evaluated as in \eqref{eq:H5}, the recurrence is equivalent to
\begin{equation}\label{eq:jumpedge}
 a_{j+1}-f_{j+1}^p=DB_j d_j,\quad
 c_j=DU_j d_j,\quad c_{j+1}-f_{j+1}^H=DV_j d_j.
\end{equation}
Indeed, differentiating the family of flights produces a return variation by transversality, while conversely the two-endpoint uniqueness of Proposition~\ref{prop:edge} identifies every return variation with this derivative on each finite edge separately.

Setting $d_j^0=(a_j,\tau_j,\tau_{j+1})$ and collecting the unknowns on the left-hand side of \eqref{eq:jumpedge} gives
\[
 (Qw)_j=
 \begin{pmatrix} DB_jd_j^0-a_{j+1}\\ DU_jd_j^0-c_j\\ c_{j+1}-DV_jd_j^0\end{pmatrix}
 =
 \begin{pmatrix}
 B_{j,S}f_{j+1}^s-f_{j+1}^p\\
 U_{j,S}f_{j+1}^s\\ f_{j+1}^H-V_{j,S}f_{j+1}^s
 \end{pmatrix},
\]
where $S$ denotes the terminal phase. By \eqref{eq:tailnorm}, both sides have uniformly bounded coefficients, so in contrast to direct multiplication by $A_j$, this formula defines a bounded linear operator $Q$ on $\ell^\infty$.

To invert $Q$, let $(r_j^1,r_j^2,r_j^3)$ be an arbitrary bounded right-hand side, with $r_j^1$ a two-vector. Adding the second row at $j$ to the third row at $j-1$ eliminates $c_j$ and yields
\[
 DB_jd_j^0-a_{j+1}=r_j^1,\qquad
 DU_jd_j^0-DV_{j-1}d_{j-1}^0=r_j^2+r_{j-1}^3,
\]
which is precisely the linearization of \eqref{eq:H5} on $(a,\tau)$ and therefore admits a unique bounded solution by Lemma~\ref{lem:tail}. Setting $c_j=DU_jd_j^0-r_j^2$ then recovers the omitted third row via the second equation above, and the uniform bounds on $DU_j$ supply the required estimate on $c$. In particular, $\|Q^{-1}\|\le C$ uniformly.

For the single jump at node $i$, the right-hand side is supported on edge $i-1$ and has norm at most $C|v|$. Applying the diagonal weights $W_j=\exp(\gamma\min\{|j-i|,b\})$ ($b\ge1$) on both rows and columns, and noting that each row of $Q$ involves only its own node and the next, we obtain
\[
 \|WQW^{-1}-Q\|\le C(\ee^\gamma-1).
\]
Choosing $\gamma>0$ so that $C(\ee^\gamma-1)\|Q^{-1}\|<1/2$ ensures that the conjugated operator $WQW^{-1}$ has inverse norm at most $2\|Q^{-1}\|$. Since the weight at $i-1$ is at most $\ee^\gamma$, letting $b\to\infty$ establishes the asserted estimate.
\end{proof}

\subsection{Stable and unstable planes}

\begin{proof}[Proof of Theorem~\ref{thm:dichotomy}]
At node $i$, let $E^s$ and $E^u$ consist of the vectors whose forward and backward homogeneous orbits, respectively, remain bounded. Their intersection is zero by uniqueness for the zero jump. Given any tangent vector $v$ at node $i$, let $w$ be the unique bounded solution of \eqref{eq:jump} from Lemma~\ref{lem:jump} and decompose
\[
 v=w_i+(v-w_i).
\]
Under the homogeneous linearized dynamics, the first summand propagates forward as $w_j$ ($j\ge i$), whereas the second propagates backward to $-w_{i-1}$ and thereafter to $-w_j$ for all $j<i$. Both components therefore decay exponentially in their respective time directions, and the decomposition defines uniformly bounded projections onto $E^s$ and $E^u$. Applying this estimate to vectors already lying in either space yields the two exponential bounds, while invertibility on each edge ensures invariance.

Because $\mathcal R$ is symplectic, exponential decay forces both $E^s$ and $E^u$ to be isotropic. Since their direct sum has dimension four, each subbundle has dimension two. Finally, for any sequence of periapsis states converging in the coded set, the derivatives and inverse derivatives along every fixed finite itinerary converge by transversality, so every subsequential limit plane inherits the corresponding exponential estimate at every finite time and must therefore coincide with the appropriate bounded plane at the limit. This proves continuity on the coded set.
\end{proof}

\subsection*{Declaration on the use of generative AI}
The authors used generative AI tools to assist with technical analysis, proof
checking, and manuscript preparation. All mathematical arguments, proofs, and
statements were independently verified and finalized by the authors, who take
full responsibility for the content of this work.

\end{document}